%% file: main.tex
\documentclass{article}
\usepackage{tikz}
\usepackage{graphicx} %

\usepackage{algorithm,amsmath,amssymb,url,xcolor}
\usepackage{algpseudocode}
\usepackage{amsmath,amssymb,bm}
\usepackage{xcolor}
\usepackage{bbm}

\newcommand{\ip}[2]{\left(#1,#2\right)_{L^2(\Omega)}}
\usepackage[dvipsnames,svgnames]{xcolor}
\usepackage{booktabs,longtable,array}

\definecolor{kwcolor}{HTML}{006666}
\usepackage[normalem]{ulem}

\title{A Two-Level Domain Decomposition \\ 
Reduced Order Model} %

\author{Md Rezwan Bin Mizan,\thanks{Department of Mathematics, Virginia Tech, Blacksburg, VA 24061, USA.}\hspace{0.3em} 
Kaiwen Fu,\footnotemark[1]\hspace{0.3em} %
Raffaella De Vita,\thanks{Department of Mechanical Engineering, Virginia Tech, Blacksburg, VA 24061, USA.}\hspace{0.3em} 
and Traian Iliescu\footnotemark[1]}

\date{\today}

\begin{document}

\maketitle

\input{notation}

\begin{abstract}
We propose a novel two-level domain decomposition reduced order model (2L-DD-ROM). 
In the first step of the 2L-DD-ROM, we use a coarse ROM space to solve the given problem on the entire spatial domain. %
In the second step of the 2L-DD-ROM, we use a fine ROM space and leverage the approximation obtained in the first step to increase the accuracy of the %
overlapping Schwarz DD-ROM. %
We investigate the new 2L-DD-ROM in the numerical simulation of two test problems: the 1D and 2D Poisson equation with a moving Gaussian source.
Our numerical results show that, for a fixed accuracy level, the new 2L-DD-ROM takes %
dramatically fewer (e.g., by a factor of $\cO(10^2)$ and even $\cO(10^3)$) iterations to converge (and, thus, is significantly more efficient) than the standard %
(one-level) %
DD-ROM, without degrading its numerical accuracy. %
\end{abstract}

\section{Introduction}

In this section, we aim to put the proposed 2L-DD-ROM into context.
To this end, in Section~\ref{sec:intro-dd-fom}, we first provide a brief overview of two-level methods for domain decomposition in full order models (FOMs), which are computational models obtained by using classical numerical discretizations (e.g., finite element, finite difference, or finite volume methods).
Then, in Section~\ref{sec:intro-dd-rom}, we provide a short summary of domain decomposition for %
ROMs, which are computational models that reduced the FOM number of degrees of freedom by orders of magnitude. 
We also outline the main steps in the construction of the new 2L-DD-ROM, and emphasize its advantages over standard (one-level) %
DD-ROMs.
Finally, in Section~\ref{sec:intro-previous-work}, we discuss previous relevant literature, and highlight the 2L-DD-ROM's novelty.

\subsection{Domain decomposition in full order models}
    \label{sec:intro-dd-fom}

In challenging applications, when the FOM's number of degrees of freedom (DOF) is too large (e.g., $\mathcal{O}(10^6)-\mathcal{O}(10^9)$), computational strategies that aim at reducing the FOM's number of DOF are generally used.
One classical example in this class of strategies is the domain decomposition (DD) method~\cite{dolean2015introduction,quarteroni1999domain,smith2004domain,toselli2005domain}, in which the spatial domain is decomposed in subdomains, the given problem is efficiently solved on each subdomain (with much fewer DOF than the standard monolithic numerical discretization), and the global solution is assembled from the local solutions.

We emphasize that, 
in the classical (FOM) literature, it is well known (see, e.g., \cite[Section 1.4]{smith2004domain} and \cite{dolean2015introduction}) that {\it the convergence rate of %
one-level %
DD methods} (i.e., the standard DD methods outlined above) %
{\it can significantly degrade as we increase the number of subdomains}.
The main idea is that, for elliptic PDEs, ``the solution at one point is influenced by all of the boundary values, no matter how distant''~\cite{smith2004domain}. 
We emphasize that this is a mathematical/physical property of the underlying PDE and has nothing to do with the numerical discretization. 
This mathematical/physical property of the underlying PDE has the following critical effect on the given discretization: 
{\it ``The iterative method cannot converge until there has been a chance for data from all the boundary points to affect all of the interior points."} 
However, as explained in \cite[Section 1.4]{smith2004domain}, in the classical (one-level) %
DD algorithm information is transferred only between adjacent subdomains.
Since the boundary information needs to be transmitted to all the interior points, it often takes a lot of iterations for the %
DD approximation to converge to the exact solution when a lot of subdomains are used \cite[Section 2.1]{smith2004domain}.  
Thus, using a large number of subdomains in the classical one-level %
DD algorithm (in order to decrease the computational cost of the DD method) can in fact significantly slow down the convergence rate.

The solution to this problem is well known in the DD literature:
{\it In addition to the local DD solvers, use an (efficient) \underline{coarse global solver} that helps transfer information across the domain.}
This is the main idea behind one of the most successful strategies in DD: {\it the \underline{two-level} domain decomposition (2L-DD)} method~\cite{dolean2015introduction,quarteroni1999domain,smith2004domain,toselli2005domain}.
The 2L-DD strategy %
is summarized in Algorithm~\ref{alg:2l-dd}.

\begin{algorithm}[H]
\caption{Two-Level Domain Decomposition (2L-DD) Algorithm}
\label{alg:2l-dd}

\vspace*{0.3cm}

Step 1. On the {\it coarse} mesh, solve the problem with the standard, monolithic method (i.e., {\it without DD}), and then interpolate the solution on the fine mesh. 

\vspace*{0.3cm}

Step 2. On the {\it fine mesh}, use the approximation obtained in Step 1 to solve the problem {\it with a DD} method.

\vspace*{0.3cm}

\end{algorithm}

  We note that, although in Step 1 of Algorithm~\ref{alg:2l-dd} we %
  solve the given PDE on the entire domain, we use a %
  {\it coarse} mesh, %
  which is {\it computationally efficient}. 

 \medskip

We emphasize that 
the 2L-DD strategy has been very successful in a FOM setting.
In fact, for elliptic problems, {\it adding a coarse mesh correction %
is standard practice in %
domain decomposition} %
(see, e.g., the textbooks \cite{dolean2015introduction,quarteroni1999domain,smith2004domain,toselli2005domain}).

\subsection{Domain decomposition in reduced order models}
    \label{sec:intro-dd-rom}

ROMs are computational models that reduce the FOM dimensions by orders of magnitude to dramatically decrease the FOM computational cost without significantly reducing the FOM numerical accuracy.
Galerkin ROMs are built by first constructing a data-driven basis, and then using it in a classical Galerkin framework~\cite{ballarin2027galerkin,brunton2019data,hesthaven2015certified,holmes2012turbulence,quarteroni2015reduced,volkwein2013proper}.
These ROMs have been successfully used in efficient and relatively accurate simulations of a wide variety of %
applications.  
For example, in the numerical simulation of a 2D laminar flow past a cylinder at Reynolds number $Re=100$, a FOM based on a finite element discretization can require $\mathcal{O}(10^5)$ DOF, whereas a ROM generally requires $\mathcal{O}(10)$ DOF.
Thus, the ROM reduces the FOM dimension by %
four orders of magnitude.

We emphasize, however, that %
\underline{\it ROMs are not always low-dimensional models}.
In fact, there are many challenging engineering and scientific 
applications that require a large (e.g., $\mathcal{O}(10^3)$ or even more) ROM basis functions to accurately represent the underlying dynamics.
In Table~\ref{tab:high-dim-roms} in Appendix~\ref{app:high-dim-roms}, we list several such examples for convection-dominated and turbulent flows (see also \cite[Table II]{ahmed2021closures}). 
As can be clearly seen from these engineering and geophysical applications, the analysis and reconstruction of the underlying flows can require tens and even hundreds of thousands of POD modes, and the ROMs used in these applications can require hundreds and even thousands of POD modes.

The applications in Table~\ref{tab:high-dim-roms} illustrate the famous {\it Kolmogorov $n$-width %
barrier}, which is apparent in, e.g., transport and transport-dominated systems (see, e.g., \cite{arbes2025kolmogorov,romor2025rom}):
{\it To approximate the underlying complex dynamics, many industrial and scientific applications can require a relatively large number of ROM basis functions, $r$}.
In these cases, the numerical discretization of the resulting ROMs becomes challenging.
To illustrate this, we first note that the ROM basis functions generally have a global spatial support and, thus, the resulting ROM operators (e.g., matrices and tensors) are not sparse.
(This is in contrast with classical numerical discretizations, e.g., the finite element method, for which the basis functions have local support and the corresponding matrices are sparse, which can be leveraged to develop efficient algorithms.)
Furthermore, we note that for nonlinear PDE (e.g., the Navier-Stokes equations used in CFD), the computational cost of tackling the nonlinear terms can scale as $\mathcal{O}(r^3)$ or higher.
Thus, {\it devising computationally efficient algorithms for ROMs in applications that require a large number of ROM basis functions is critical for the ROMs' success in industrial and scientific applications.}

This need for computationally efficient and accurate ROMs has been recognized early on.
Several classes of strategies to address this needs have been developed over the last decade, which can be tentatively grouped as follows:
\begin{enumerate}
    \item {\it Domain decomposition ROMs (DD-ROMs)}, which are built by using the classical DD strategy:
        The spatial domain is divided into subdomains, {\it local} ROMs are built in each subdomains, the given problem is {\it efficiently} solved by using these local ROMs, and the global ROM solution is then assembled from the local ROM solutions. 
    \item {\it Adaptive ROMs}, in which the ROM basis is enriched (and/or coarsened) in time to adjust to the changing spatial features of the underlying system and, thus, ensure that a relatively low-dimensional ROM can yield accurate approximations.
    \item {\it Nonlinear manifold ROMs}, which are constructed by bypassing the linear space approximation used in classical Galerkin methods, and leverage instead nonlinear manifolds (based on, e.g., neural networks) to reduce the ROM dimension.
    \item {\it ROM closures and stabilizations}, which {\it correct} the standard low-dimensional ROMs to ensure accurate approximations.
\end{enumerate}

In this paper, we focus on the first class of strategies, DD-ROMs, which have had a long and rich history in reduced order modeling.
Here we mention, for example, the exciting DD-ROM work that has recently been performed in Tezaur's group~\cite{barnett2022schwarz,de2023explicit,moore2024domain,snyder2023domain,wentland2025role}, Rozza's group~\cite{iapichino2016reduced,prusak2023optimisation,prusak2024optimisation,ruan2026structured}, and Iollo and Taddei's group~\cite{iollo2023one}.
We also note that earlier DD-ROM work was carried out, for example, in Patera's group~\cite{huynh2013static,smetana2016optimal}, Maday's group~\cite{maday2002reduced}, and  Codina's group~\cite{baiges2013domain}.
A comprehensive review of these and other DD-ROMs has recently been performed by Ruan, Class and Rozza in  \cite{ruan2026introduction} (see also \cite{klawonn2024machine} for a recent survey of DD work in machine learning).

Just as their DD-FOM counterparts~\cite{dolean2015introduction,quarteroni1999domain,smith2004domain,toselli2005domain}, DD-ROMs have been successfully applied to a wide range of engineering, scientific, and biomedical applications.
We emphasize, however, that, to the best of our knowledge, {\it in contrast to DD-FOMs, %
the current %
DD-ROMs are one-level methods:
They do not leverage a global coarse ROM to transfer the information among the local ROMs.}
We emphasize that, %
in DD-FOMs, %
using two-level methods is standard practice (see, e.g., \cite{dolean2015introduction,smith2004domain}).
We also note that two-level strategies have also been recently used for neural networks (see, e.g., \cite{dolean2024multilevel} and the references therein).

In this paper, we %
propose a novel {\it two-level DD-ROM (2L-DD-ROM)}.

To build the new 2L-DD-ROM, we first construct \underline{\it two ROM spaces}:
(i) a {\it coarse} (i.e., relatively low-dimensional) ROM space defined by {\it global} ROM basis functions (i.e., basis functions that are defined on the entire spatial domain); and
(ii) a {\it fine} (i.e., relatively high-dimensional) ROM space defined by {\it local} ROM basis functions (i.e., basis functions that are nonzero only on the corresponding spatial subdomain).
We first solve the given problem in the coarse ROM space, and then leverage this approximation to correct a classical DD strategy (e.g., the overlapping Schwarz method) in the fine ROM space.

\subsection{Previous relevant work}
\label{sec:intro-previous-work}

We note that, although the new 2L-DD-ROM uses two different
ROM spaces, the basis functions corresponding to these two
ROM spaces are constructed by using FOM data generated only
on one FOM (finite element) mesh.
Thus, 2L-DD-ROM is a two-space-one-grid method, which is
different from the two-grid methods used in reduced order
modeling.
(For more details on the differences between the two-space
ROMs and two-grid ROMs, see the thorough discussion in
\cite[Section 1]{park2026two}).
We also note that a two-level ROM strategy
{\it without domain decomposition} has been recently proposed
in \cite{park2026two} for the efficient solution of ROMs
for nonlinear problems. 
Other relevant work includes domain decomposition and localized ROM strategies
\cite{ohlberger2015error,baiges2013domain,he2026domain,
pandey2023domain,buffoni2009iterative,moore2024domain,
farcas2024domain,ruan2026structured},
two-level and multilevel model reduction techniques
\cite{li2025multilevel,bhouri2021two,lee2017interpolation,
zahr2017multilevel,blomeling2012multi},
multifidelity ROMs \cite{khamlich2026multi},
and reduced-space techniques for accelerating iterative
solvers \cite{bao2026learning,fan2026additive}.

The main difference between the %
proposed 2L-DD-ROM and the aforementioned
approaches is that it applies a two-level overlapping domain decomposition
strategy {\it entirely at the ROM level} (i.e., without accessing FOM information): 
The fine level is a fine ROM space assembled from local ROM spaces on the
subdomains, and the coarse level is a low-dimensional global ROM space.
In the online phase, each iteration combines a global coarse ROM correction
with a sweep of local ROM corrections, and {\it no %
FOM solves are needed}.
The coarse correction transfers information across the entire spatial domain
and, thus, keeps the number of iterations small as the number of subdomains
increases, which is not the case for one-level DD-ROMs.
To the best of our knowledge, {\it the 2L-DD-ROM is the first two-level
overlapping domain decomposition method in which both the coarse and the
local corrections are effected at the ROM level}.
\bigskip

The rest of the paper is organized as follows:
In Section~\ref{sec:numerical-results}, we compare the
2L-DD-ROM with the standard 1L-DD-ROM and the FE method
in the numerical simulation of the Poisson problem with a
moving Gaussian source in one and two dimensions.
Finally, in Section~\ref{sec:conclusions}, we draw conclusions
and outline future research directions in the further
investigation of the new 2L-DD-ROM.

\section{Two-Level Domain Decomposition Reduced Order Model (2L-DD-ROM)}
    \label{sec:2l-dd-rom}

In this section, we present the new 2L-DD-ROM.
In Section~\ref{sec:2l-dd-rom-settings}, we present the mathematical problem and the numerical methods used to illustrate the new 2L-DD-ROM. 
In Section~\ref{sec:2l-dd-rom-spaces}, we outline the construction of the coarse and fine ROM spaces used in the 2L-DD-ROM's development.
In Section~\ref{sec:2l-dd-rom-algorithm}, we summarize the main steps in the %
construction of the 2L-DD-ROM. %
Finally, in Section~\ref{sec:offline-online-implementation}, we %
discuss the details of the offline and online implementations of the 2L-DD-ROM.

\subsection{Mathematical and Computational Settings}
    \label{sec:2l-dd-rom-settings}

In this section, we present the mathematical problem and the numerical methods used %
construction and numerical investigation of the new 2L-DD-ROM. 

Although the 2L-DD-ROM can be applied to general problems, for simplicity, as a mathematical model we consider a linear, {\it elliptic} problem, the parameterized Poisson equation:
\begin{eqnarray}
    - \Delta u
    = f(\mu),
    \qquad
    \text{in } \Omega,
    \label{eqn:poisson}
\end{eqnarray}
where $u$ is the unknown variable,
$f(\mu)$ is the forcing function that depends on a parameter, $\mu$, and 
$\Omega$ is the spatial domain in $\R^d$, where $d = 1, 2, 3$.
We note that only the forcing function in the Poisson equation is parameterized. 

To discretize the Poisson equation~\eqref{eqn:poisson}, we use the finite element method (FEM)~\cite{johnson2012numerical}.
Specifically, we consider a relatively fine resolution mesh of size $h$ of the spatial domain, $\Omega$, and a FE space %
defined on this mesh.
The FE discretization of\eqref{eqn:poisson} yields the following linear system: 

\begin{equation}
    A_h \mathbf{u}_h(\mu) 
    = \mathbf{f}_h(\mu),
    \label{eqn:linear-system}
\end{equation}
where $A_h$ is the FE stiffness matrix,$\mathbf{f}_h(\mu)$ is the FE load vector, and  $\mathbf{u}_h(\mu)$ is the vector of coefficients in the Galerkin expansion of %
the FE approximation in terms of the FE basis functions. %
We note that the parameter changes the forcing vector, $\mathbf{f}_h$, while the stiffness matrix, $A_h$, %
remains fixed.

There are many methods that can be used to solve the linear system \eqref{eqn:linear-system} \cite{elman2005finite}.
For simplicity, and for consistency with the classical domain decomposition presentation in \cite{smith2004domain}, we consider 
Richardson's method \cite[Appendix A1.2]{smith2004domain}:
\begin{equation}
    \mathbf{u}^{new}(\mu)
    := \mathbf{u}^{old}(\mu)
    + \tau B \biggl(\mathbf{f}_h(\mu) - A_h \, \mathbf{u}^{old}(\mu) \biggr),
    \label{eqn:richardson}
\end{equation}
where $B$ is a matrix that needs to be specified, and $\tau$ is a scalar.
In our illustration, for simplicity, we follow the presentation in \cite{smith2004domain} and take $\tau = 1$.
Thus, to solve the linear system \eqref{eqn:linear-system}, we use the following iteration:
\begin{equation}
    \mathbf{u}^{new}(\mu)
    := \mathbf{u}^{old}(\mu)
    + B \biggl(\mathbf{f}_h(\mu) - A_h \, \mathbf{u}^{old}(\mu) \biggr),
    \label{eqn:richardson-2}
\end{equation}
endowed with a user-chosen stopping criterion.
At the end of this iterative process, the current iteration, $\mathbf{u}^{new}(\mu)$, will approximate $\mathbf{u}_h(\mu)$ in \eqref{eqn:linear-system}. 

Finally, since the focus of this paper is on the development of efficient and accurate domain decomposition ROMs, 

we assume that the spatial domain $\Omega$ is decomposed into the overlapping subdomains $\Omega_1, \Omega_2, \ldots, \Omega_{N_s}$.
A schematic of this decomposition for two subdomains is included in Fig.~\ref{fig:2l-dd-rom-schematic}.

\subsection{Coarse and Fine ROM Spaces}
    \label{sec:2l-dd-rom-spaces}

In this section, we outline the construction of the coarse and fine ROM spaces used in the 2L-DD-ROM development. %
The computational implementation of these two ROM spaces %
is summarized in Section~\ref{sec:offline-online-implementation}.

To build the two ROM spaces, we first solve the FE linear system~\eqref{eqn:linear-system} for different parameter values in the forcing term (see Section~\ref{sec:offline-online-implementation}).
Then, for the purpose of applying a domain decomposition strategy at the ROM level, we divide the spatial domain, $\Omega$, into $N_s$ overlapping subdomains, $\Omega_1, \ldots, \Omega_{N_s}$.
Finally, we use the %
FE approximations to 
define two types of ROM spaces, which are illustrated in the schematic in Fig.~\ref{fig:2l-dd-rom-schematic}:
\begin{enumerate}
    \item \underline{\it Coarse ROM space}: \
        We define a coarse ROM space, $X^C$, which is $r_C$-dimensional, where $r_C$ is relatively small (e.g., $r_C = \mathcal{O}(10)$):
        \begin{equation}
            X^C
            = \text{span} \{ \varphi_1^C, \ldots, \varphi_{r_C}^C \}.
            \label{eqn:coarse-rom-basis}
        \end{equation}
        The basis functions in the coarse ROM space, $\varphi_i^C$, have {\it global support}, i.e., they are generally nonzero on the entire spatial domain, $\Omega$.
    \item \underline{\it Fine ROM space}: \
        We also define a fine ROM space, $X^F$, that is $r_F$-dimensional, where $r_F \gg r_C$ is relatively large (e.g., $r_F = \mathcal{O}(10^3)$):
        \begin{equation}
            X^F
            = \text{span} \{ \varphi_1^F, \ldots, \varphi_{r_F}^F \}. 
            \label{eqn:fine-rom-basis}
        \end{equation}
        The basis functions in the fine ROM space, $\varphi_i^F$, have {\it local support}, i.e., they are generally nonzero only on one of the spatial subdomains, $\Omega_i$.
\end{enumerate}

\providecolor{navy}{RGB}{0,0,128}
\usetikzlibrary{decorations.pathreplacing}
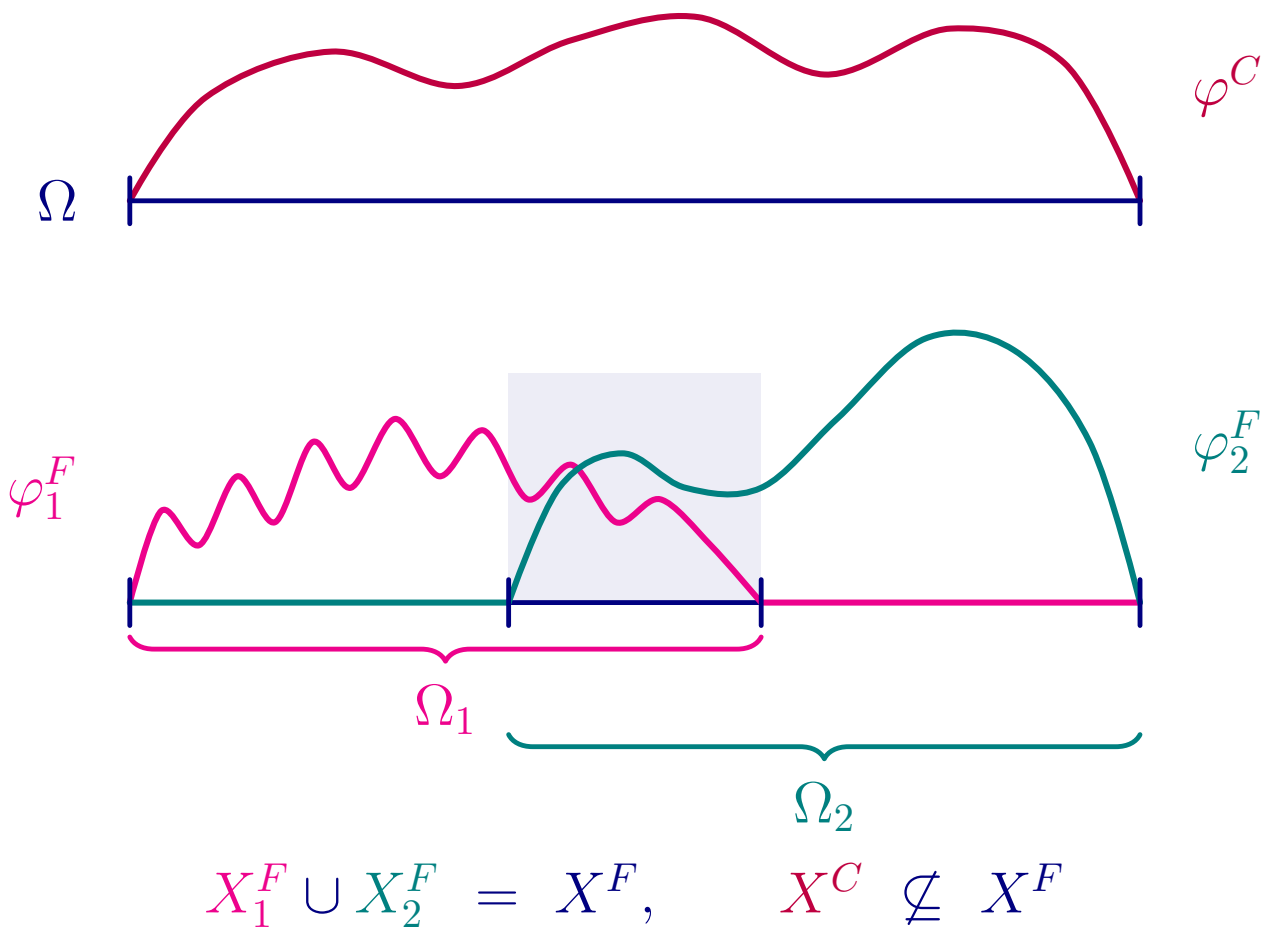
\begin{figure}[H]
\centering
\resizebox{0.7\linewidth}{!}{%
\begin{tikzpicture}[x=1.1cm, y=1cm, line cap=round, line join=round]

\draw[purple, line width=1.5pt] plot[smooth, tension=.6] coordinates {
    (0,5.5) (0.6,6.4) (1.6,6.8) (2.6,6.5) (3.5,6.9) (4.5,7.1) (5.5,6.6) (6.5,7) (7.4,6.7) (8,5.5)};
\draw[navy, line width=1.2pt] (0,5.5)--(8,5.5);
\draw[navy, line width=1.2pt] (0,5.3)--(0,5.7) (8,5.3)--(8,5.7);
\node[navy, font=\Large, anchor=east] at (-0.3,5.5) {$\Omega$};
\node[purple, font=\Large, anchor=west] at (8.3,6.5) {$\varphi^C$};

\fill[navy!7] (3,2) rectangle (5,4.0);

\draw[navy, line width=1.2pt] (0,2)--(8,2);

\draw[magenta, line width=1.5pt] plot[smooth, tension=.55] coordinates {
    (0,2) (0.25,2.8) (0.55,2.5) (0.85,3.1) (1.15,2.7) (1.45,3.4) (1.75,3.0)
    (2.1,3.6) (2.45,3.1) (2.8,3.5) (3.15,2.9) (3.5,3.2) (3.85,2.7) (4.2,2.9) (4.6,2.5) (5,2)};
\draw[magenta, line width=1.5pt] (5,2)--(8,2);
\draw[teal, line width=1.5pt] plot[smooth, tension=.6] coordinates {
    (3,2) (3.4,3.0) (3.9,3.3) (4.4,3.0) (5.0,3.0) (5.6,3.6) (6.3,4.3) (7.0,4.2) (7.6,3.4) (8,2)};
\draw[teal, line width=1.5pt] (0,2)--(3,2);
\node[magenta, font=\Large, anchor=east] at (-0.3,3.0) {$\varphi^F_1$};
\node[teal, font=\Large, anchor=west] at (8.3,3.4) {$\varphi^F_2$};

\draw[navy, line width=1.2pt] (0,1.8)--(0,2.2) (8,1.8)--(8,2.2);
\draw[navy, line width=1.2pt] (3,1.8)--(3,2.2) (5,1.8)--(5,2.2);

\draw[decorate, decoration={brace, amplitude=6pt, mirror}, magenta, line width=1.2pt]
(0,1.7)--(5,1.7) node[midway, below=8pt, font=\Large, text=magenta] {$\Omega_1$};
\draw[decorate, decoration={brace, amplitude=6pt, mirror}, teal, line width=1.2pt]
(3,0.85)--(8,0.85) node[midway, below=8pt, font=\Large, text=teal] {$\Omega_2$};

\node[font=\Large] at (4,-0.55)
{$\color{magenta}X^F_1 \color{navy}\cup\color{teal}X^F_2 \ \color{navy}=\ X^F, \qquad
  \color{purple}X^C \ \color{navy}\not\subseteq\ X^F$};

\end{tikzpicture}%
}
\caption[Schematic representation of the coarse and fine ROM spaces in the 2L-DD-ROM.]{Schematic representation of the coarse and fine ROM spaces in the 2L-DD-ROM for two overlapping subdomains, $\Omega_1$ and $\Omega_2$ (the overlap is shaded).
Top: a coarse ROM basis function, $\varphi^C\in X^C$, which has global support on $\Omega$.
Bottom: two fine ROM basis functions, $\varphi^F_1\in X^F_1$ and $\varphi^F_2\in X^F_2$, which have local support on $\Omega_1$ and $\Omega_2$, respectively, and are extended by zero to the rest of $\Omega$; the fine ROM space is $X^F=X^F_1 %
\cup X^F_2$. We note that the coarse and fine ROM spaces are non-nested: $X^C\not\subseteq X^F$.

}
\label{fig:2l-dd-rom-schematic}
\end{figure}

We emphasize that the two ROM spaces defined above are {\it fundamentally different}:
The coarse ROM space, $X^C$, is relatively {\it low-dimensional}, but its basis functions have {\it global} support.
In contrast, the fine ROM space, $X^F$, is relatively {\it high-dimensional}, but its basis functions have {\it local} support.

Furthermore, we note that the coarse ROM space, $X^C$, and the fine ROM space, $X^F$, are {\it non-nested} ROM spaces:
\begin{equation}
    X^C
    \not\subseteq X^F.
    \label{eqn:non-nested}
\end{equation}
Indeed, although the {\it basis functions for %
$X^C$ and $X^F$ are constructed by using data %
generated in the %
\underline{same %
FE space}}, they are {\it completely different} (see schematic in Fig.~\ref{fig:2l-dd-rom-schematic}):
The coarse ROM basis functions, $\{ \varphi_1^C, \ldots, \varphi_{r_C}^C \}$, have {\it global} spatial support since they are constructed from the {\it global} FE solutions, i.e., the FE solutions on the entire spatial domain, $\Omega$.
In contrast, the fine ROM basis functions, $\{ \varphi_1^F, \ldots, \varphi_{r_F}^F \}$, have {\it local} spatial support since they are constructed from the {\it local} FE solutions, i.e., the FE solutions %
restricted to only one spatial subdomain, $\Omega_i$.
(See Section~\ref{sec:offline} and Appendix~\ref{app:offline} for details regarding the use of FE data to construct the coarse and fine ROM basis functions.)
We also note that the fact that the coarse and fine ROM spaces are non-nested has significant implications in the construction of the restriction and interpolation operators, as well as the coarse space correction (see Section~\ref{sec:2l-dd-rom-algorithm} and Section~\ref{sec:offline-online-implementation}).

\subsection{Algorithm}
    \label{sec:2l-dd-rom-algorithm}

We are now ready to introduce the new %
2L-DD-ROM, which we summarize in Algorithm~\ref{alg:2l-dd-rom}.
Here, $A_F$ and $\mathbf f_F$ denote the fine ROM matrix and load vector, and $\mathbf u_F$ denotes the vector of fine ROM coefficients (see Section~\ref{sec:offline-online-implementation} for details).

\begin{algorithm}[H]
\caption{Two-Level Domain Decomposition Reduced Order Model (2L-DD-ROM) Algorithm}
\label{alg:2l-dd-rom}

\vspace*{0.3cm}

Step 1: \underline{\it Coarse} ROM space: 
\begin{equation}
    \mathbf{u}_F^{n+1/2}
    \gets \mathbf{u}_F^{n}
    + B_C \, \bigl(\mathbf f_F - A_F \, \mathbf{u}_F^{n} \bigr).
    \label{eqn:alg-2l-dd-rom-1}
\end{equation}

\vspace*{0.5cm}

Step 2: \underline{\it Fine} ROM space: 
\begin{equation}
    \mathbf{u}_F^{n+1}
    \gets \mathbf{u}_F^{n+1/2}
    + B_F \, \bigl(\mathbf f_F - A_F \, \mathbf{u}_F^{n+1/2} \bigr).
    \label{eqn:alg-2l-dd-rom-2}
\end{equation}

\vspace*{0.3cm}

\end{algorithm}

Next, we explain each of the two steps of Algorithm~\ref{alg:2l-dd-rom}.

\paragraph{Step 1: \underline{Coarse} ROM space.}
In Step 1, we %
use the iterative solver \eqref{eqn:richardson-2} to find an approximation of the given problem (i.e., %
the linear system \eqref{eqn:linear-system}) in the {\it global, coarse} ROM space, $X^C$.
Of course, the final result of the 2L-DD-ROM lives in the fine ROM space.
Thus, it is no surprise that the variables in the 2L-DD-ROM algorithm live in the fine ROM space.
We emphasize, however, that, to ensure the computational efficiency of the 2L-DD-ROM algorithm, the computations in Step 1 are carried out in the {\it coarse} ROM space.
Specifically, given the current iterate, $\mathbf u_F^{n}$, we use the %
iterative scheme~\eqref{eqn:richardson-2} to find an intermediate iterate, $\mathbf{u}_F^{n+1/2}$, which is defined as the current iterate plus a {\it coarse space correction}, $B_C \, \bigl(\mathbf f_F - A_F \, \mathbf{u}_F^{n} \bigr)$. Here, $B_C$ is the coarse correction matrix, which is the result of the following three operations: 
(i) %
We restrict the fine ROM residual to the coarse ROM space; 
(ii) We solve the small coarse ROM problem; and 
(iii) We interpolate the result back onto the fine ROM space.
We note that this coarse space correction involves the current iterate's residual on the fine space, $\bigl(\mathbf f_F - A_F \, \mathbf{u}_F^{n} \bigr)$, which can be evaluated.
However, although the final iterate lives in the fine space, in Step 1 we want to solve the given problem efficiently, i.e., in the coarse ROM space.
Thus, we need to first {\it restrict} the fine space residual to the coarse space, then solve the problem in the coarse space (for efficiency), and finally {\it interpolate} the result back onto the fine space.

The restriction and interpolation operations are central in two-level algorithms.
To define them, we define the two corresponding operators:
$\mathcal{I}$ is an {\it interpolation} operator from the coarse ROM space, $X^C$, to the fine ROM space, $X^F$, and $\mathcal{R}$ is a {\it restriction} operator from the fine ROM space, $X^F$, to the coarse ROM space, $X^C$.
These operators are discussed in detail in Section~\ref{sec:offline-online-implementation}.
For now, we mention that, as noted in \cite[Notes and References for Section 2.2]{smith2004domain}, there is a wide variety of choices for $\mathcal{I}$ and $\mathcal{R}$.
We emphasize, however, that, for theoretical reasons, it is often best for the interpolation matrix to be the transpose of the restriction matrix.
This is carefully explained in \cite[Section 2.8.2]{smith2004domain}.
Specifically, if $R$ denotes the matrix corresponding to the restriction operator, one generally defines the interpolation operator such that its matrix is the transpose of the restriction matrix, i.e., $R^{\top}$.
In \cite[Section 2.8.2]{smith2004domain}, it is shown that this choice ensures that the coarse space correction in the two-level algorithm is actually a projection of the error onto the coarse space.
This, in turn, %
allows one to prove the {\it convergence} of the two-level algorithm (see \cite[Chapter 5]{smith2004domain} for details).
Thus, in Section~\ref{sec:offline-online-implementation}, to construct the restriction and interpolation operators for the 2L-DD-ROM algorithm, we will follow the strategy in \cite[Section 2.8.2]{smith2004domain}.

\paragraph{Step 2: \underline{Fine} ROM space.}
In Step 2 of Algorithm~\ref{alg:2l-dd-rom}, we solve the given problem %
(i.e., the linear system \eqref{eqn:linear-system}) 
in the fine ROM space.
Specifically, given the intermediate iterate, $\mathbf u_F^{n+1/2}$, obtained in Step 1, we use the %
iterative scheme~\eqref{eqn:richardson-2} to find %
the next iterate, $\mathbf u_F^{n+1}$, which is defined as the intermediate iterate plus a {\it fine space correction}, $B_F \, \bigl(\mathbf f_F - A_F \, \mathbf{u}_F^{n+1/2} \bigr)$.
We note that this fine space correction involves the intermediate iterate's residual on the fine ROM space, $\bigl(\mathbf f_F - A_F \, \mathbf{u}_F^{n+1/2} \bigr)$, which can be evaluated since the intermediate iterate, $\mathbf{u}_F^{n+1/2}$, lives in the fine ROM space.
The only thing that still needs to be defined is the matrix $B_F$ in \eqref{eqn:alg-2l-dd-rom-2}.
We define the matrix $B_F$ as the solution operator of the classical (i.e., one-level) {\it overlapping Schwarz} DD method \cite[Chapter 1]{smith2004domain} on the fine ROM space, $X^F$, which we outline below.

\paragraph{The one-level DD-ROM (1L-DD-ROM).}
The 1L-DD-ROM is the ROM counterpart of the classical (one-level) overlapping Schwarz method \cite{smith2004domain}.
In the classical method, the given problem is solved on each spatial subdomain with the FE method, and the subdomain solutions are combined into a global approximation.
In the 1L-DD-ROM, we follow the same strategy, but on each subdomain we use a {\it local ROM} instead of the FE method.

Specifically, on each spatial subdomain, $\Omega_i$, we construct a local ROM space from the (global) FE snapshots restricted to $\Omega_i$.
These local ROM spaces are low-dimensional and their basis functions have {\it local} support, i.e., they are nonzero only on $\Omega_i$ (see the schematic in Fig.~\ref{fig:2l-dd-rom-schematic}). 
Together, they form the fine ROM space, $X^F$.

Given the current iterate, $\mathbf{u}_F^{n+1/2}$, we visit the subdomains %
sequentially.
On each subdomain, we evaluate the current residual, solve the given problem in the local ROM space for a correction, and add this correction to the current iterate.
The next subdomain then uses the updated iterate.
We note that, since the subdomains overlap, each local correction changes the residual seen by the neighboring subdomains; this is how information is transferred between subdomains.
One sweep over all the subdomains yields the fine space correction, $B_F \, \bigl(\mathbf f_F - A_F \, \mathbf{u}_F^{n+1/2} \bigr)$, in \eqref{eqn:alg-2l-dd-rom-2}, and the 1L-DD-ROM repeats these sweeps until convergence. %
Thus, the 1L-DD-ROM is Algorithm~\ref{alg:2l-dd-rom} without Step 1.

We emphasize that, just as in the classical FOM one-level Schwarz method, information is transferred only between {\it adjacent} subdomains.
Thus, for elliptic problems (like the Poisson equation~\eqref{eqn:poisson}), the number of 1L-DD-ROM iterations is expected to increase as the number of subdomains increases.
This is precisely why we add the coarse space correction in Step 1 of the new 2L-DD-ROM, which transfers information across the entire spatial domain.
The details of the 1L-DD-ROM implementation are given in Section~\ref{sec:offline-online-implementation}.

\medskip

Regarding the computational cost of the new 2L-DD-ROM, we first note that, 
allthough in Step 1 of Algorithm~\ref{alg:2l-dd-rom} (i.e., in \eqref{eqn:alg-2l-dd-rom-1}) we use a global ROM solver, this solver uses relatively few (e.g., $\mathcal{O}(10)$) ROM basis functions.
Thus, the computational cost of Step 1 is low.
Furthermore, although in Step 2 of Algorithm~\ref{alg:2l-dd-rom} (i.e., in \eqref{eqn:alg-2l-dd-rom-2}) we use a relatively large total number of fine ROM basis functions, we leverage a domain decomposition strategy in which the problem is solved on each subdomain %
by using only a few %
(e.g., $\mathcal{O}(10)$ fine ROM basis functions. %
Thus, the computational cost of Step 2 is also low.
In conclusion, Algorithm~\ref{alg:2l-dd-rom} is computationally efficient.

\subsection{Offline and Online Implementation}
    \label{sec:offline-online-implementation}

In this section, we %
summarize the computational implementation of the 2L-DD-ROM.
First, in Section~\ref{sec:offline}, we present the main steps in the offline phase of the 2L-DD-ROM, and 
we discuss the restriction and interpolation operators, which are critical to the 2L-DD-ROM construction and deployment.
Then, in Section~\ref{sec:online}, we present the main steps in the online phase of the 2L-DD-ROM.

\subsubsection{Offline phase}
    \label{sec:offline}

In this section, we briefly outline the %
eight main steps in the computational implementation of the offline phase of the 2L-DD-ROM.
We also define the interpolation and restriction operators.  
The details of the implementation of the offline phase are given in Appendix~\ref{app:offline}. %

In Step 1, we use the FEM on the entire spatial domain, $\Omega$, to generate the training dataset, which consists of $M$ vectors obtained by solving the FE linear system~\eqref{eqn:linear-system} for the training parameters $\{\mu_m\}_{m=1}^{M}$.

In Step 2, we use the FE snapshots created in Step 1 and the classical POD method~\cite{ballarin2027galerkin,volkwein2013proper} to construct the basis in the coarse ROM space.

In Step 3, we first restrict the FE snapshots created in Step 1 to each spatial subdomain, and then use the resulting local vectors to construct a set of local POD vectors.

In Step 4, we first extend the local POD vectors obtained in Step 3 to the entire spatial domain, and then use a partition-of-unity strategy (which is standard in domain decomposition methods~\cite{dolean2015introduction,dolean2024multilevel}) to construct the basis in the fine ROM space. 

In Step 5, we leverage the basis for the coarse ROM space built in Step 2, and the basis for the fine ROM space built in Step 4 to %
construct the fine local and fine global ROM operators.
Specifically, we assemble the global fine ROM stiffness matrix, the local fine ROM stiffness matrices corresponding to each subdomain, and the global fine ROM load vector.

In Step 6, we first define the {\it interpolation(like) operator} as the $L^2$ projection of the coarse ROM space onto the fine ROM space:
\begin{align}
    & \mathcal{I} : X^C \longrightarrow X^F,
    \label{eqn:interpolation-operator-definition-1b} \\[0.1cm]
    & \boxed{ \ip{u_C - \mathcal{I}(u_C)}{v_F}
    = 0 }
    \qquad
    \forall \, v_F \in X^F.
    \label{eqn:interpolation-operator-definition-2b}
\end{align}
We also follow \cite{smith2004domain} and leverage the interpolation operator, $\mathcal{I}$, to define the {\it interpolation matrix} $R\in\mathbb R^{r_C\times r_F}$.

In Step 7, we assemble the coarse ROM stiffness matrix, and store the factorizations of this matrix and of the local ROM matrices.

Finally, in Step 8, we define the restriction operator, which is used in the coarse ROM space correction. 
To this end, we follow \cite{smith2004domain} and define the restriction operator from the fine ROM space to the coarse ROM space as the following ``projectionlike'' operator:
\begin{align}
    & \mathcal{R} : X^F \longrightarrow X^C,
    \label{eqn:restriction-operator-definition-1a} \\[0.1cm]
    & \boxed{ a \bigl( \mathcal{R}(u_F) , v_C \bigr)
    = a \bigl( u_F , \mathcal{I}(v_C) \bigr) }
    \qquad
    \forall \, v_C \in X^C.
    \label{eqn:restriction-operator-definition-2a}
\end{align}
In Appendix~\ref{app:offline}, we derive the matrix representation of the restriction operator.
We note that this matrix representation is different from the matrix $R$.
In Appendix~\ref{app:offline}, we also show that the coarse space correction is equivalent to applying the restriction and interpolation operators (in this order) to the error.
We note that this has an important theoretical consequence since it %
could be used to prove the convergence of the 2L-DD-ROM algorithm (just as in the FOM case~\cite{smith2004domain}).

\subsubsection{Online phase}
    \label{sec:online}

In this section, we %
summarize the computational implementation of the online phase of the new 2L-DD-ROM.
More details are included in Appendix \ref{app:online}.

First, for a new parameter, we evaluate the forcing term vector in the fine ROM space.
Then, in the fine ROM space, we %
set the first iteration in the iterative scheme~\eqref{eqn:richardson-2} to the zero vector.

In Step 1, we apply the coarse space correction (which was outlined in Section~\ref{sec:%
offline}) %
to the fine ROM space residual of the current iteration.

In Step 2, we perform a full multiplicative local Schwarz sweep to carry out the iteration~\eqref{eqn:richardson-2} in the fine ROM space.
That is, we visit the overlapping subdomains one after another: on each subdomain, we solve the local ROM problem for the current residual and immediately add this correction to the current iterate, so that the next subdomain uses the updated iterate.
This is the ROM counterpart of the classical multiplicative (i.e., Gauss--Seidel type) overlapping Schwarz method~\cite{smith2004domain,toselli2005domain}, in which information is transferred between subdomains through their overlaps.

Finally, in Step 3, to decide when to stop %
iteration~\eqref{eqn:richardson-2}, we use a stopping criterion based on the size of the relative residual of the current iteration in the fine ROM space.

\section{Numerical Results}
    \label{sec:numerical-results}

In this section, we present a numerical investigation of the new 2L-DD-ROM algorithm.
In particular, we will investigate whether, for a preset accuracy, the new 2L-DD-ROM algorithm converges in fewer iterations (and, thus, is more efficient) than the standard 1L-DD-ROM (i.e., the overlapping Schwarz method on the fine ROM space).
We also compare the online time of both DD-ROMs with the time of the FE solution computed with the conjugate gradient method.

To this end, we consider two test problems:
(i) the Poisson equation in one dimension (Section~\ref{sec:numerical-1d}); and
(ii) the Poisson equation in two dimensions (Section~\ref{sec:numerical-2d}).
For both problems, we use a moving Gaussian source.
We first study the effect of the number of subdomains, and then the sensitivity of the results with respect to the overlap, the local POD tolerance, the mesh size, and the dimension of the coarse ROM space.
The verification of the implementation (convergence with respect to the FE mesh size) is presented in Appendix~\ref{app:verification}.

\subsection{1D Poisson equation}
\label{sec:numerical-1d}

\subsubsection{Setup}
\label{sec:numerical-1d-setup}

\paragraph{Problem and discretization.}
We solve the Poisson equation \eqref{eqn:poisson} on $\Omega=(0,1)$ with homogeneous Dirichlet boundary conditions:
\begin{equation}
    -u''(x;\mu)=f(x;\mu),\qquad x\in(0,1),\qquad u(0;\mu)=u(1;\mu)=0.
    \label{eq:poisson-1d}
\end{equation}
We use P1 finite elements on a uniform mesh with $n_h$ elements.
The mesh size is $h=1/n_h$ and the number of FE degrees of freedom is $N_h=n_h-1$.
The stiffness matrix $A_h$ does not depend on the parameter $\mu$; only the load vector $\mathbf f_h(\mu)$ does.

\paragraph{Forcing term.}
We use a moving Gaussian source:
\begin{equation}
    f(x;\mu)=\frac{1}{\sqrt{2\pi}\,w}\exp\!\Big(-\frac{(x-c)^2}{2w^2}\Big),\qquad \mu=(c,w),
    \label{eq:gaussian-problem}
\end{equation}
where $c$ is the position and $w$ is the width of the source.
The load vector is assembled by integrating the nodal interpolant of the source.
The training set consists of $M=68$ parameters: $17$ uniformly spaced positions in $[0.1,0.9]$ and $4$ uniformly spaced widths in $[0.03,0.1]$.
To compare the new 2L-DD-ROM with the standard 1L-DD-ROM, 
we use %
$3$ test parameters, $\mu_1=(0.276,0.043)$, $\mu_2=(0.646,0.034)$, and $\mu_3=(0.839,0.049)$, which are not in the training set.
Thus, our numerical investigation is carried out in the predictive regime. 
We use FE reference solutions for accuracy assessment.

\paragraph{Subdomains and ROM settings.}
The spatial domain is divided into $N_s$ overlapping intervals of equal size.
Neighboring subdomains overlap by a fraction $\delta$ of the subdomain size, and each subdomain boundary is moved to the nearest mesh node, so that every subdomain is a union of mesh elements.
The partition-of-unity weights $\boldsymbol\chi_i$ blend the overlaps.
We use the mesh size $h=1/1024$ ($N_h=1{,}023$), $N_s=8$ subdomains, and $\delta=0.3$, unless stated otherwise.
The coarse POD tolerance is $\varepsilon_C=0.03$, which gives $r_C=11$ coarse ROM basis functions. %
The fine (local) POD tolerance is $\varepsilon_F=10^{-6}$, which 
gives $8$ local POD modes in each of the two boundary subdomains, and $10$ in each interior subdomain, that is, $r_F=76$ fine ROM basis functions in total.
We use the coarse matrix $\widetilde A_C=C_C^\top A_hC_C$. %

\paragraph{Error measure and stopping criterion.}
To evaluate the DD-ROMs, we report the number of iterations $n$ needed to reach the accuracy target quantified by the relative $L^2$ error with respect to the FE solution: 
\begin{equation}
    \frac{\|C_F\mathbf u_F^n-\mathbf u_h\|_{M_h}}{\|\mathbf u_h\|_{M_h}}\le10^{-3},
    \qquad \text{where} \quad  
    \|\mathbf v\|_{M_h}=(\mathbf v^\top M_h\mathbf v)^{1/2},
    \label{eq:gaussian-unseen-stopping}
\end{equation}
and $\mathbf u_F^n$ is the vector of fine ROM coefficients after $n$ iterations, $C_F\mathbf u_F^n$ is the corresponding FE coefficient vector, and $M_h$ is the FE mass matrix. %
We use the same accuracy target in 1D and 2D (Section~\ref{sec:numerical-2d}); in 1D, it is larger than the FE discretization error on all meshes considered here (e.g., $3.6\times10^{-6}$ for $\mu_2$ on the mesh $h=1/1024$, see Appendix~\ref{app:verification}).
Since the iteration counts can differ slightly among the test parameters, we report the mean over the $3$ test parameters, rounded up to an integer.
The online time is the wall-clock time of one online solve: It includes the projection of the load vector onto the fine ROM space, the iterations, and the reconstruction of the FE coefficient vector.
It is the median of $5$ repetitions, averaged over the $3$ test parameters.
The iteration counts are determined first, using the FE solution as reference; the timed runs then perform exactly these numbers of iterations, without error evaluations.
We use this two-step procedure so that the online time does not include the error evaluations, which require the FE solution and are therefore not part of a practical online solve.

As a reference, we solve the FE system \eqref{eqn:linear-system} with the conjugate gradient method , stopped with the same rule, and with $A_h$ assembled once and reused.
As for the DD-ROMs, the FEM time is the median of $5$ repetitions, averaged over the $3$ test parameters.
On the mesh $h=1/1024$, FEM needs $791$ iterations on average and $26.3$\,ms per solve.
The DD-ROM speedup is the FEM time divided by the online time of the DD-ROM.

\subsubsection{Numerical results}
\label{sec:numerical-1d-gauss}
\label{sec:gaussian-poisson}

\begin{figure}[H]
    \centering
    \includegraphics[width=\linewidth]{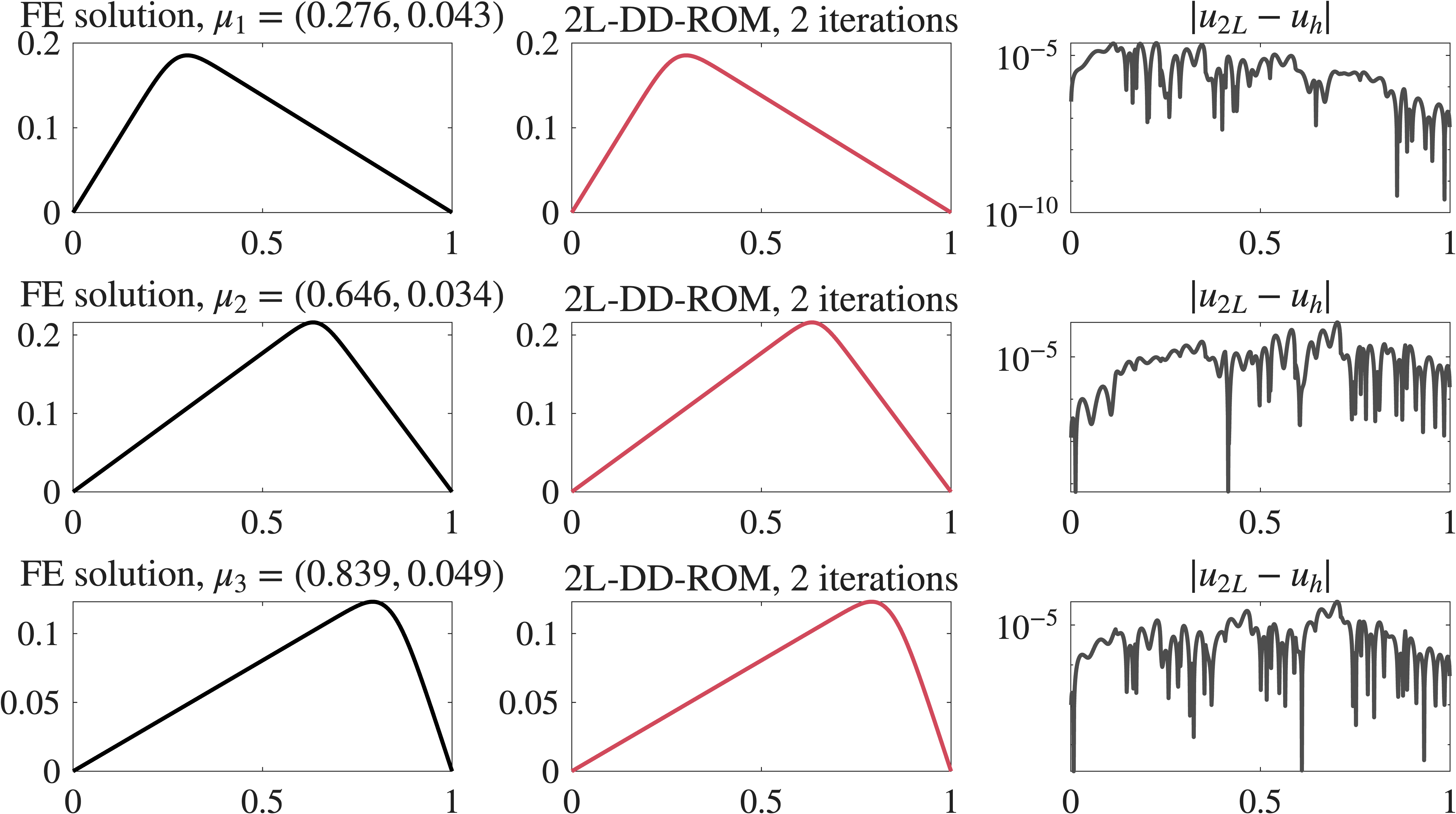}
    \caption{1D Poisson equation, $8$ subdomains.
    Rows: test parameters $\mu_1=(0.276,0.043)$, $\mu_2=(0.646,0.034)$, $\mu_3=(0.839,0.049)$.
    Columns: FE solution, 2L-DD-ROM solution at the accuracy target ($2$ iterations), and pointwise error $|u_{2L}-u_h|$.}
    \label{fig:gaussian-baseline}
\end{figure}

\paragraph{Solutions and errors.}
Figure~\ref{fig:gaussian-baseline} shows, for the $3$ test parameters, the FE solution, the 2L-DD-ROM solution after the iterations needed to reach the accuracy target ($2$ iterations for each parameter), and the pointwise error $|u_{2L}-u_h|$ at the mesh nodes.
The FE and 2L-DD-ROM solutions cannot be distinguished.
The relative $L^2$ errors are $6.9\times10^{-5}$, $1.1\times10^{-4}$, and $1.2\times10^{-4}$. %
These results show that the new 2L-DD-ROM yields accurate results in the predictive regime.

\begin{figure}[H]
    \centering
    \includegraphics[width=0.50\linewidth]{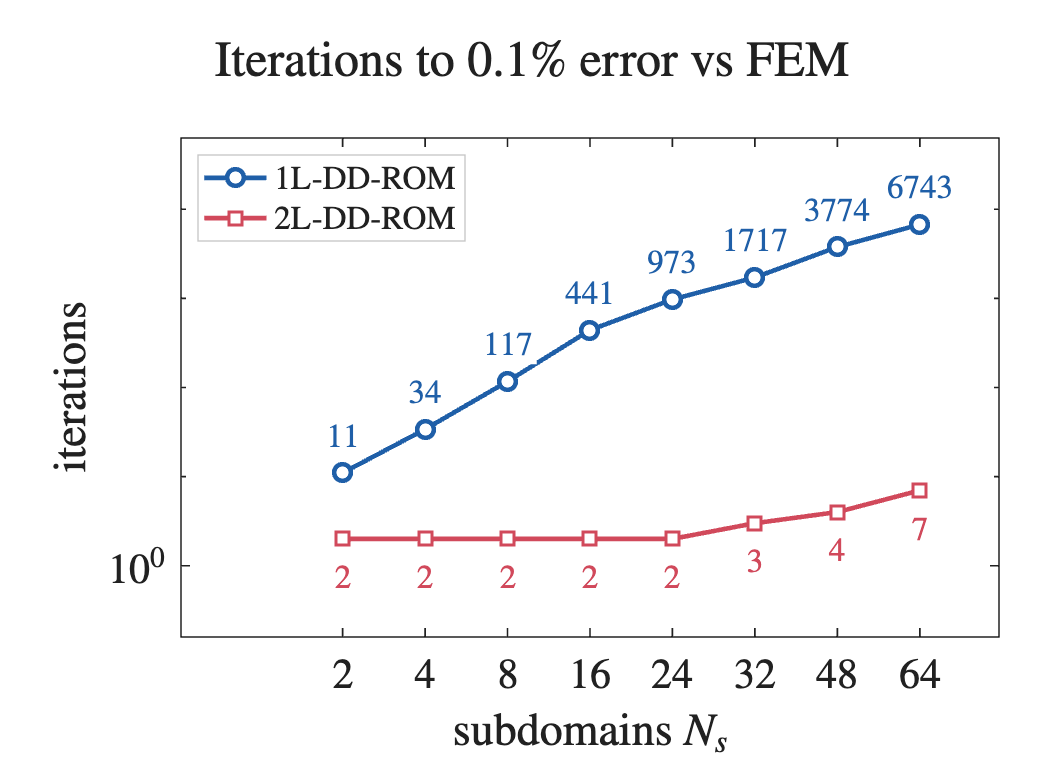}\hfill
    \includegraphics[width=0.50\linewidth]{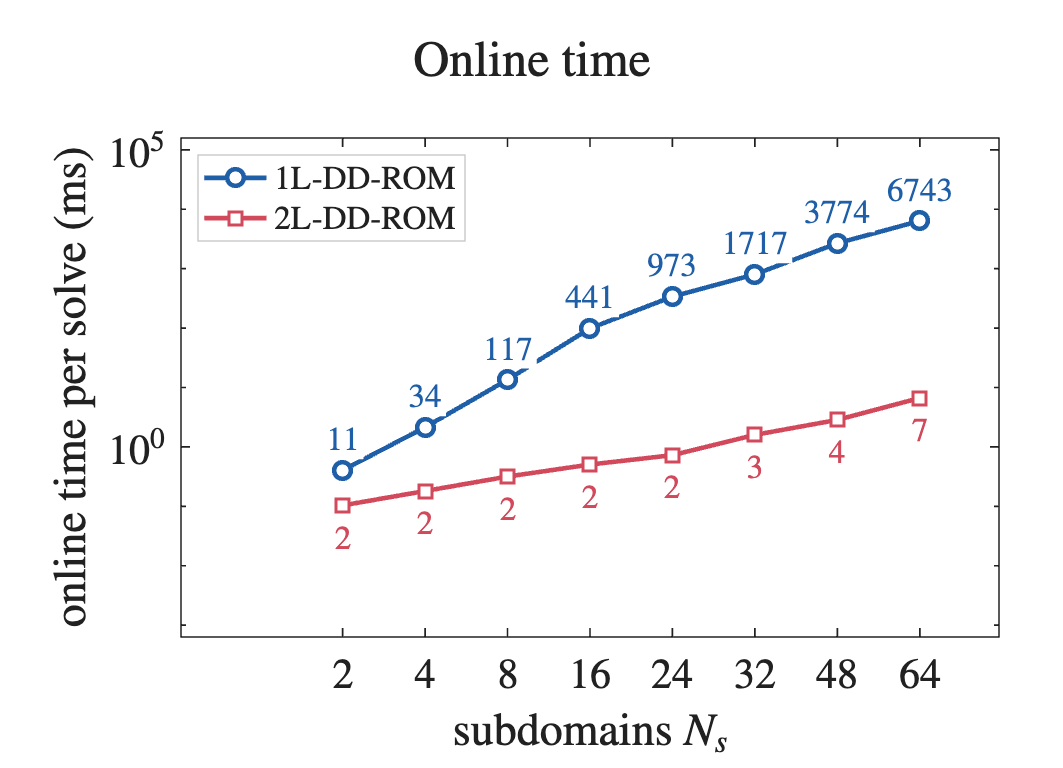}
    \caption{1D Poisson equation.
    Left: DD-ROM number of iterations to reach $0.1\%$ error with respect to the FE solution versus the number of subdomains.
    Right: DD-ROM online time per solve; the numbers next to the markers are the iteration counts.}
    \label{fig:1d-subdomains}
\end{figure}

\begin{figure}[H]
    \centering
    \includegraphics[width=0.8\linewidth]{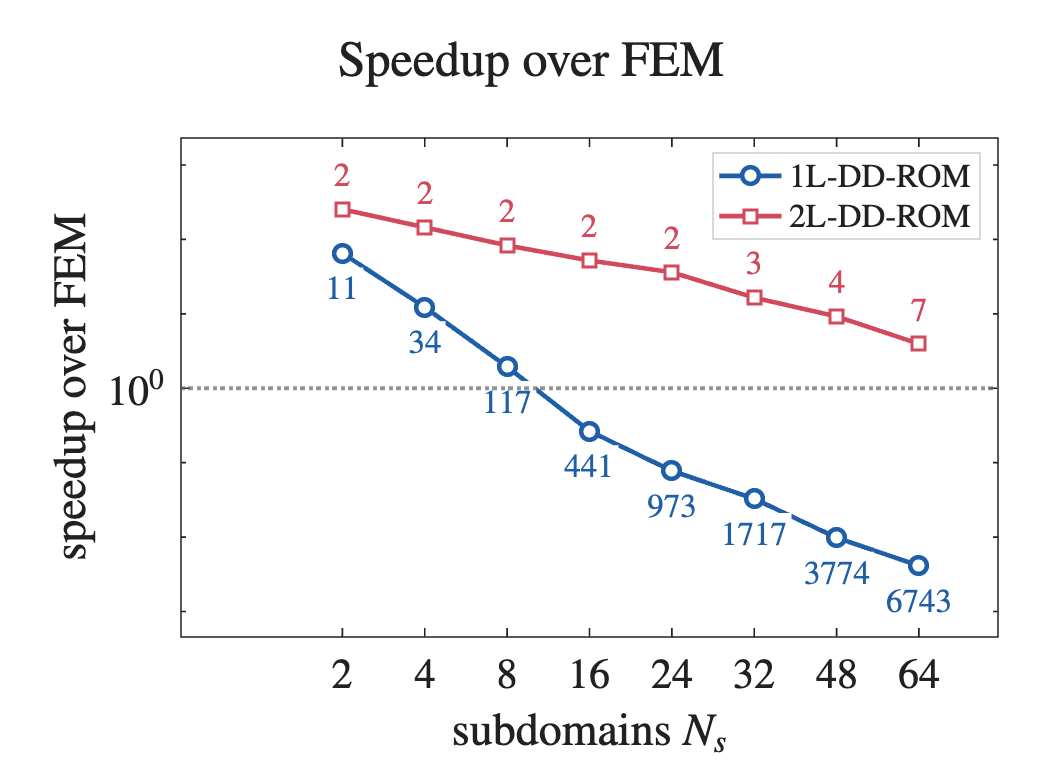}
    \caption{1D Poisson equation: DD-ROM speedup with respect to the FEM versus the number of subdomains. The numbers next to the markers are the iteration counts.}
    \label{fig:one-dimensional-subdomain-speedup}
\end{figure}

\paragraph{Effect of the number of subdomains.}
Table~\ref{tab:1d-subdomains} and Figures~\ref{fig:1d-subdomains} and \ref{fig:one-dimensional-subdomain-speedup} show the DD-ROMs' number of iterations, the online time, and the speedup with respect to FEM for $N_s=2,4,8,16,24,32,48,64$ subdomains.
The number of iterations of the 1L-DD-ROM grows with the number of subdomains, from $11$ for $2$ subdomains to $6{,}743$ for $64$ subdomains.
This is the expected behavior of the one-level Schwarz method: the information travels only between neighboring subdomains in each iteration, so more subdomains require more iterations.
In contrast, the 2L-DD-ROM needs only $2$ iterations for up to $24$ subdomains, and $3$, $4$, and $7$ iterations for $32$, $48$, and $64$ subdomains.
The coarse ROM correction exchanges global information in each iteration and thus ensures that the number of iterations does not grow excessively, as in the 1L-DD-ROM case. %
We note that the mild increase in the number of iterations for the largest numbers of subdomains reflects that the dimension of the coarse ROM space is fixed ($r_C=11$), while the subdomains become smaller.

As expected, the DD-ROMs' online time follows the same trend (Figure~\ref{fig:1d-subdomains}, right).
The dimension $r_F$ of the fine ROM space grows with the number of subdomains (Table~\ref{tab:1d-subdomains}), so each iteration becomes more expensive.
For the 1L-DD-ROM, this adds to the growth of the number of iterations, and the online time increases from $0.40$\,ms ($2$ subdomains) to $6{,}379$\,ms ($64$ subdomains).
For the 2L-DD-ROM, the online time increases only from $0.10$\,ms to $6.7$\,ms.
Thus, the 2L-DD-ROM is about $3.9$ times faster than the 1L-DD-ROM for $2$ subdomains and about $960$ times faster for $64$ subdomains.
With respect to the FEM, the 2L-DD-ROM has speedups between $4.0$ ($64$ subdomains) and $254$ ($2$ subdomains), while the 1L-DD-ROM is slower than the FEM for $16$ or more subdomains.
Thus, these results show that the 2L-DD-ROM is significantly faster than the standard 1L-DD-ROM.

\begin{table}[H]
    \centering
    \caption{1D Poisson equation, $\varepsilon_F=10^{-6}$, $r_C=11$: dimension of the fine ROM space, number of iterations to reach $0.1\%$ error with respect to the FE solution, online time, and speedup with respect to the FEM ($26.3$\,ms per solve) for the new 2L-DD-ROM and the standard 1L-DD-ROM. \\[-0.1cm]}
    \label{tab:1d-subdomains}
    \small\setlength{\tabcolsep}{3pt}
    \begin{tabular}{lcccccccc}
        \hline
        subdomains $N_s$      & $2$    & $4$    & $8$    & $16$   & $24$   & $32$   & $48$    & $64$ \\
        \hline
        $r_F$                 & 48     & 58     & 76     & 106    & 134    & 160    & 228     & 260 \\
        1L-DD-ROM iterations  & 11     & 34     & 117    & 441    & 973    & 1717   & 3774    & 6743 \\
        2L-DD-ROM iterations  & 2      & 2      & 2      & 2      & 2      & 3      & 4       & 7 \\
        1L-DD-ROM time (ms)   & 0.40   & 2.14   & 13.5   & 99.0   & 339    & 803    & 2680    & 6379 \\
        2L-DD-ROM time (ms)   & 0.10   & 0.18   & 0.32   & 0.50   & 0.73   & 1.59   & 2.85    & 6.65 \\
        1L-DD-ROM speedup     & 65.2   & 12.3   & 1.9    & 0.27   & 0.078  & 0.033  & 0.0098  & 0.0041 \\
        2L-DD-ROM speedup     & 254    & 145    & 83.0   & 52.1   & 36.2   & 16.5   & 9.2     & 4.0 \\
        \hline
    \end{tabular}
\end{table}

\subsubsection{%
Sensitivity Study}
\label{sec:numerical-1d-sensitivity}

In this subsection, we study the sensitivity of the DD-ROM results in Section~\ref{sec:numerical-1d-gauss} with respect to the overlap, the mesh size, and the fine and coarse ROM spaces.

\begin{figure}[H]
    \centering
    \includegraphics[width=0.5\linewidth]{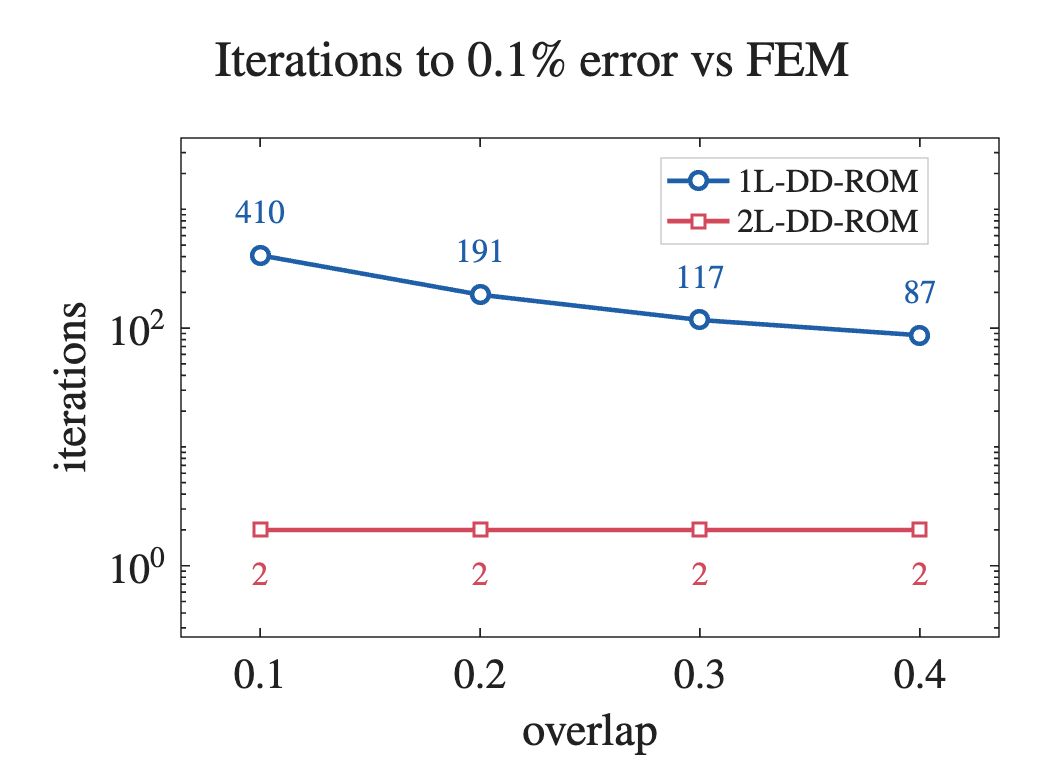}\hfill
    \includegraphics[width=0.5\linewidth]{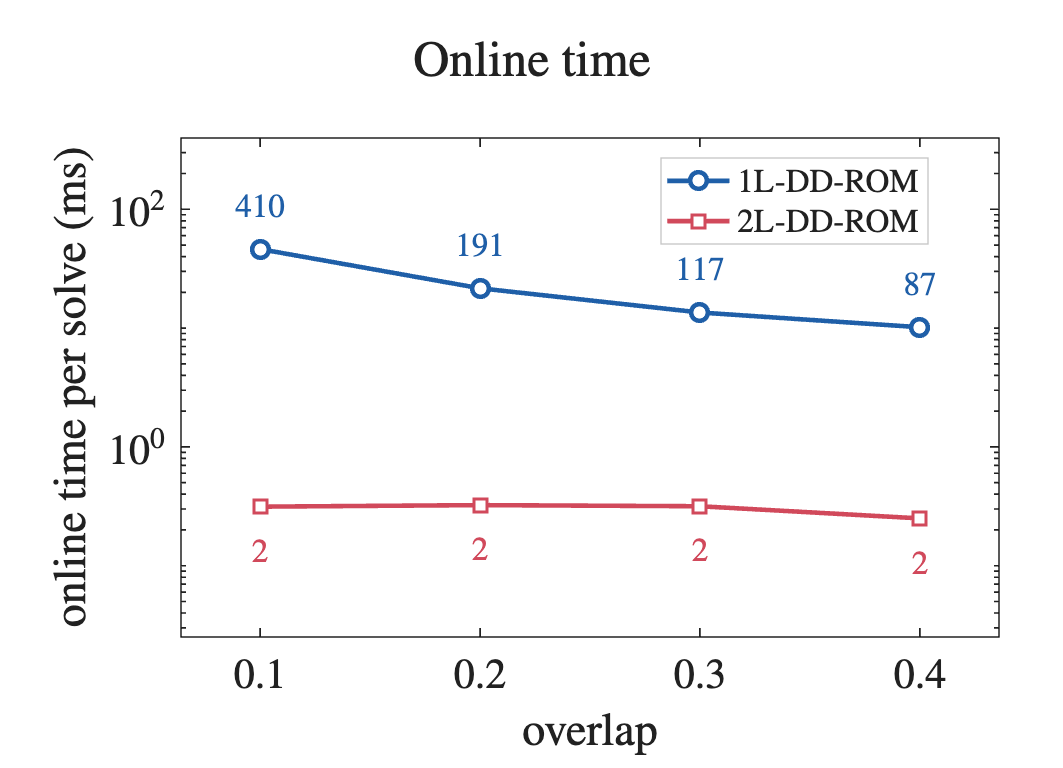}
    \caption{1D Poisson equation, $8$ subdomains.
    Left: DD-ROM number of iterations to reach $0.1\%$ error with respect to the FE solution versus the overlap $\delta$.
    Right: DD-ROM online time per solve; the numbers next to the markers are the iteration counts.}
    \label{fig:1d-gaussian-overlap}
\end{figure}

\paragraph{Effect of the overlap.}
Figure~\ref{fig:1d-gaussian-overlap} shows the number of iterations and the online time for the overlaps $\delta=0.1,0.2,0.3,0.4$ ($8$ subdomains).
The 1L-DD-ROM is sensitive to the overlap: it needs $410$ iterations for $\delta=0.1$, $191$ for $\delta=0.2$, $117$ for $\delta=0.3$, and $87$ for $\delta=0.4$.
Thus, these results suggest that, for small overlaps, the information exchange between neighboring subdomains is weak, which slows down the convergence.
At the same time, the dimension of the fine ROM space grows with the overlap ($r_F=68,70,76,84$ for $\delta=0.1,0.2,0.3,0.4$), so each iteration is also more expensive; for the 1L-DD-ROM, the reduction of the number of iterations dominates, and its online time decreases from $46.2$ to $10.2$\,ms as we increase the overlap.
The 2L-DD-ROM needs $2$ iterations for every overlap, and its online time stays between $0.25$ and $0.32$\,ms.
Thus, the number of iterations of the 2L-DD-ROM is insensitive to the overlap; the overlap affects only the cost of each iteration, through $r_F$.

\paragraph{Effect of the local POD tolerance.}
Table~\ref{tab:1d-gaussian-local-pod} compares the 1L-DD-ROM and the 2L-DD-ROM for the local POD tolerances $\varepsilon_F=10^{-3},10^{-4},10^{-6}$ with the FE Schwarz method, that is, the multiplicative Schwarz method applied to the FE system with FE local solves on the same subdomains.
We use the FE Schwarz method only as a reference for the number of iterations: It is the same Schwarz iteration as in the 1L-DD-ROM, but with FE local solves, so the difference between the two shows the effect of the local POD approximation.
We note, however, that, as in the rest of the paper, the accuracy in this sensitivity study is measured with respect to the (monolithic) FE solution.
For the FE Schwarz method, a larger overlap always reduces the number of iterations ($410$, $190$, $116$, $79$).
For $\delta=0.1,0.2,0.3$, the 1L-DD-ROM needs essentially the same number of iterations as the FE Schwarz method for all three tolerances ($410$ to $414$, $191$, and $116$ to $118$, respectively).
For $\delta=0.4$, it needs $81$, $82$, and $87$ iterations for $\varepsilon_F=10^{-3},10^{-4},10^{-6}$, compared with $79$ for the FE Schwarz method.
These small differences come from replacing the FE local solves by local ROM solves, which only approximate them.
We note that decreasing the local POD tolerance does not reduce these differences (e.g., for $\delta=0.4$).
Thus, in 1D, the 1L-DD-ROM is mainly sensitive to the overlap and only mildly sensitive to the local POD tolerance.
In contrast, the 2L-DD-ROM needs $2$ iterations for all overlaps and all tested local tolerances.
Thus, the 2L-DD-ROM is robust with respect to both the overlap and the local POD tolerance, and the overlap can be chosen to keep $r_F$ small.

\begin{table}[H]
    \centering
    \caption{1D Poisson equation, $8$ subdomains: number of iterations to reach $0.1\%$ error with respect to the FE solution for the FE Schwarz method (FE local solves) and for the 1L-DD-ROM and 2L-DD-ROM with local POD tolerances $\varepsilon_F=10^{-3},10^{-4},10^{-6}$. \\[-0.1cm]}
    \label{tab:1d-gaussian-local-pod}
    \begin{tabular}{c c ccc ccc}
        \hline
        & FE Schwarz & \multicolumn{3}{c}{1L-DD-ROM} & \multicolumn{3}{c}{2L-DD-ROM} \\
        $\delta$ & & $10^{-3}$ & $10^{-4}$ & $10^{-6}$ & $10^{-3}$ & $10^{-4}$ & $10^{-6}$ \\
        \hline
        $0.1$ & 410 & 414 & 410 & 410 & 2 & 2 & 2 \\
        $0.2$ & 190 & 191 & 191 & 191 & 2 & 2 & 2 \\
        $0.3$ & 116 & 118 & 116 & 117 & 2 & 2 & 2 \\
        $0.4$ & 79  & 81  & 82  & 87  & 2 & 2 & 2 \\
        \hline
    \end{tabular}
\end{table}

\begin{figure}[H]
    \centering
    \includegraphics[width=0.5\linewidth]{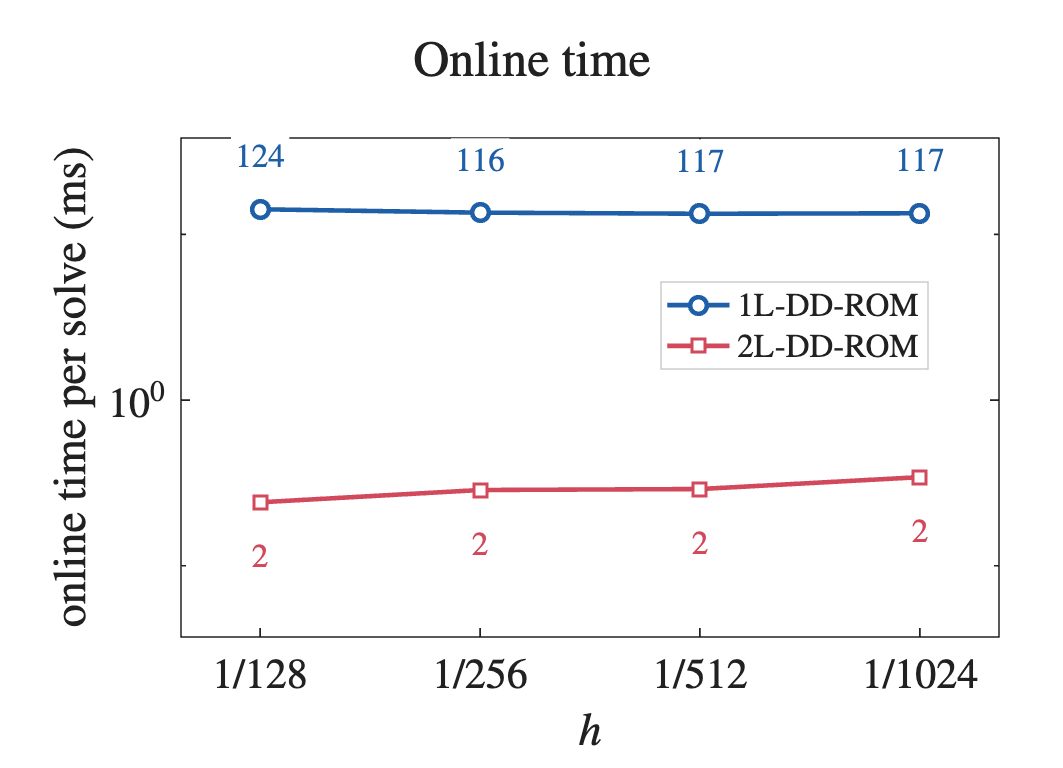}\hfill
    \includegraphics[width=0.5\linewidth]{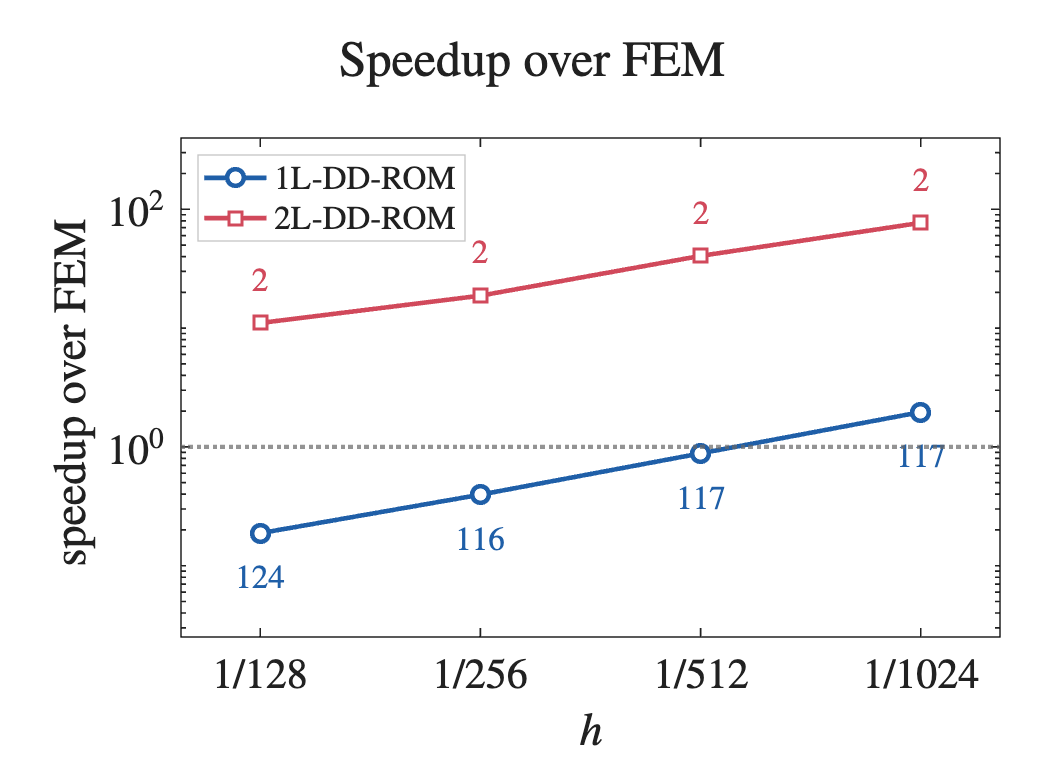}
    \caption{1D Poisson equation, $8$ subdomains.
    Left: DD-ROM online time per solve versus the mesh size $h$.
    Right: DD-ROM speedup with respect to FEM versus $h$.
    The numbers next to the markers are the iteration counts.}
    \label{fig:1d-gaussian-mesh-performance}
\end{figure}

\paragraph{Effect of the mesh size.}
Table~\ref{tab:1d-mesh-performance} and Figure~\ref{fig:1d-gaussian-mesh-performance} show the DD-ROM online time and the speedup with respect to FEM for the mesh sizes $h=1/128$, $1/256$, $1/512$, $1/1024$ ($8$ subdomains).
The DD-ROMs' number of iterations does not depend on the mesh size: the 1L-DD-ROM needs $116$ to $124$ iterations and the 2L-DD-ROM needs $2$ iterations on every mesh.
This is expected, since the ROM dimensions $r_C$ and $r_F$ are determined by the POD tolerances and do not grow when the mesh is refined ($r_C=11$, $r_F=78$ for $h=1/128$, and $r_F=76$ on the other meshes).
The 2L-DD-ROM is faster than the 1L-DD-ROM on every mesh.
Its online time increases only from $0.24$\,ms ($h=1/128$) to $0.34$\,ms ($h=1/1024$), since, in 1D, the projection of the load vector and the reconstruction of the FE coefficient vector, which cost $\mathcal O(N_h\,r_F)$ operations, remain inexpensive.
The number of FEM iterations doubles with each refinement, from $100.3$ ($h=1/128$) to $791$ ($h=1/1024$), and the FEM time grows from $2.7$ to $26.3$\,ms.
Since the FEM time grows faster than the 2L-DD-ROM time, the speedup of the 2L-DD-ROM grows from $11.0$ ($h=1/128$) to $18.7$ ($h=1/256$), $40.5$ ($h=1/512$), and $76.9$ ($h=1/1024$).
The 1L-DD-ROM is slower than FEM on the three coarsest meshes, and its speedup is $2.0$ for $h=1/1024$.

\begin{table}[H]
    \centering
    \caption{1D Poisson equation, $8$ subdomains, $\varepsilon_F=10^{-6}$, $r_C=11$: FEM iterations and time, online time of the DD-ROMs, and speedup with respect to FEM versus the mesh size. \\[-0.1cm]}
    \label{tab:1d-mesh-performance}
    \begin{tabular}{lcccc}
        \hline
        $h$                   & $1/128$ & $1/256$ & $1/512$ & $1/1024$ \\
        \hline
        FEM iterations        & 100.3   & 199     & 396     & 791 \\
        FEM time (ms)         & 2.67    & 5.37    & 11.76   & 26.35 \\
        1L-DD-ROM time (ms)   & 14.2    & 13.5    & 13.3    & 13.4 \\
        2L-DD-ROM time (ms)   & 0.241   & 0.286   & 0.290   & 0.343 \\
        1L-DD-ROM speedup     & 0.19    & 0.40    & 0.88    & 1.96 \\
        2L-DD-ROM speedup     & 11.0    & 18.7    & 40.5    & 76.9 \\
        \hline
    \end{tabular}
\end{table}

\begin{figure}[htbp]
    \centering
    \includegraphics[width=0.5\linewidth]{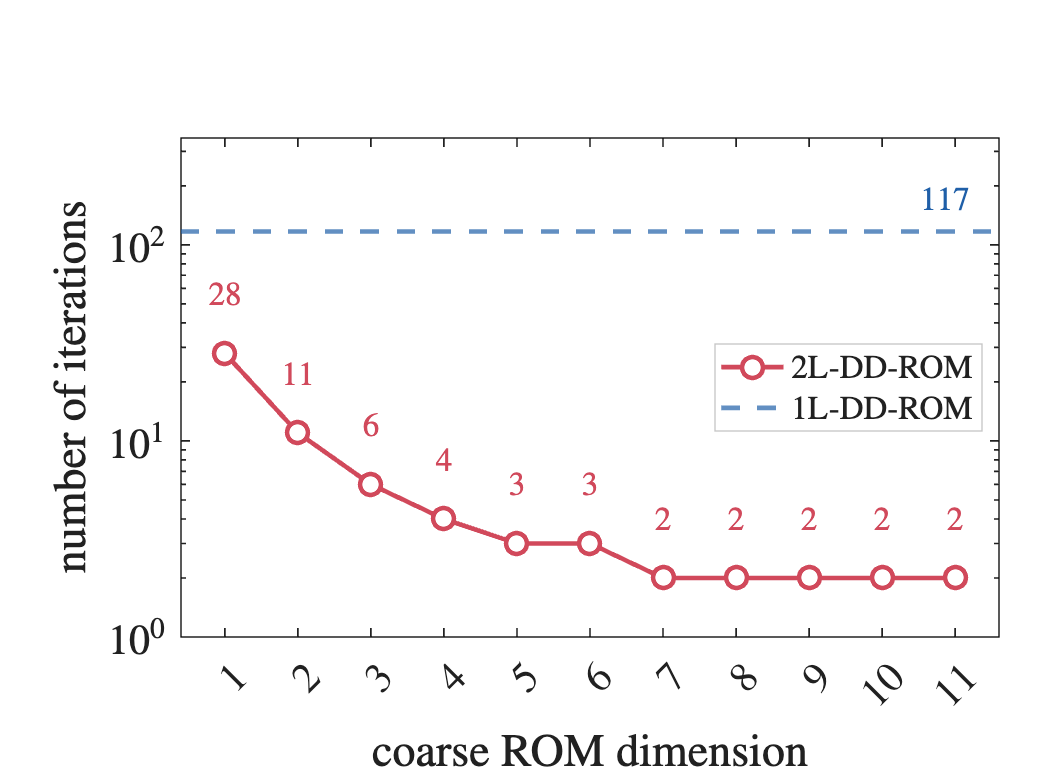}\hfill
    \includegraphics[width=0.5\linewidth]{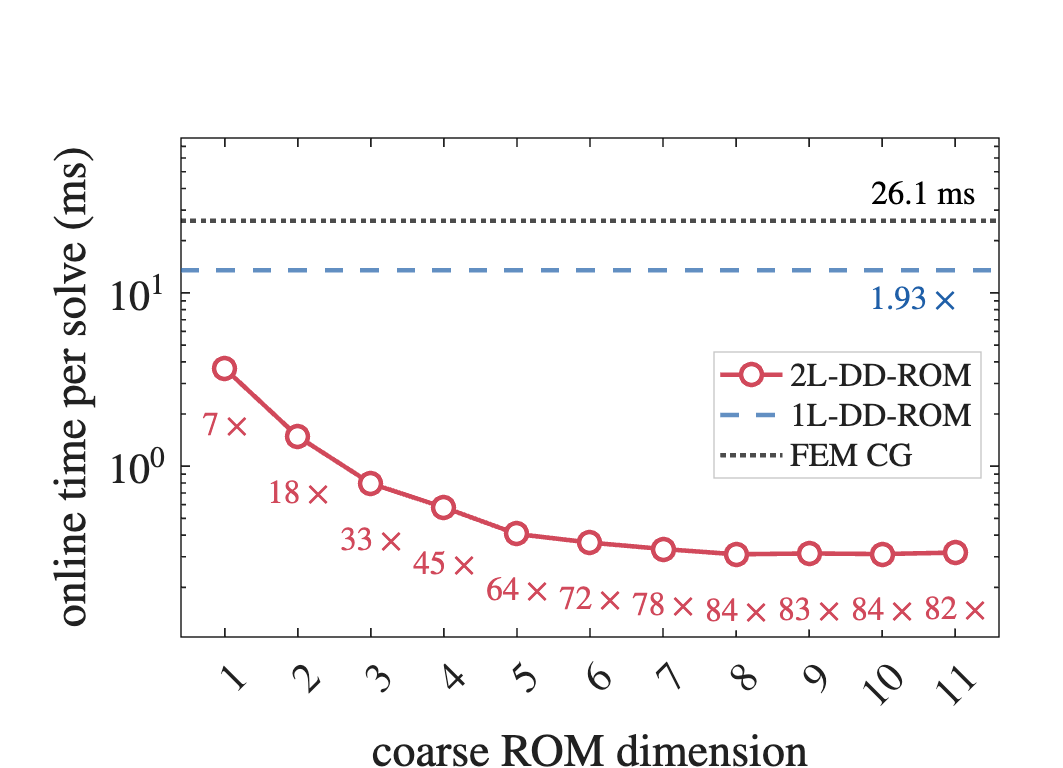}
    \caption{1D Poisson equation, $8$ subdomains, fixed $\varepsilon_F=10^{-6}$ ($r_F=76$): effect of the coarse ROM space.
    Left: DD-ROM number of iterations to reach $0.1\%$ error with respect to the FE solution versus the coarse ROM dimension $r_C$.
    Right: DD-ROM online time per solve versus $r_C$; the numbers next to the markers are the speedups with respect to the FEM.
    The dashed lines show the 1L-DD-ROM results, and the dotted line shows the FEM results.}
    \label{fig:1d-sens-coarse}
\end{figure}

\paragraph{Effect of the coarse ROM space.}
We study how the dimension $r_C$ of the coarse ROM space affects the accuracy, the number of iterations, and the online time of the 2L-DD-ROM for the fixed fine ROM space tolerance $\varepsilon_F=10^{-6}$ ($r_F=76$).
We consider $r_C=1,\ldots,11$, i.e., the first $r_C$ coarse POD basis functions.
As a reference, FEM needs $791$ iterations on average and $26.1$\,ms per solve.
Figure~\ref{fig:1d-sens-coarse} shows the number of iterations (left) and the online time (right) for the 2L-DD-ROMs corresponding to the $11$ coarse spaces, together with the 1L-DD-ROM.
The number of iterations for the 2L-DD-ROM decreases monotonically as the coarse space is enlarged: from $117$ for the 1L-DD-ROM to $28$ for $r_C=1$, $11$ for $r_C=2$, $6$ for $r_C=3$, $4$ for $r_C=4$, $3$ for $r_C=5,6$, and $2$ for $r_C\ge7$.
The 2L-DD-ROM online time decreases accordingly, from $13.5$\,ms for the 1L-DD-ROM to $3.7$\,ms for $r_C=1$ and about $0.32$\,ms for $r_C\ge7$, and the 2L-DD-ROM speedup with respect to FEM increases from $1.9$ to $7.1$ and to about $80$.

\begin{figure}[H]
    \centering
    \includegraphics[width=0.8\linewidth]{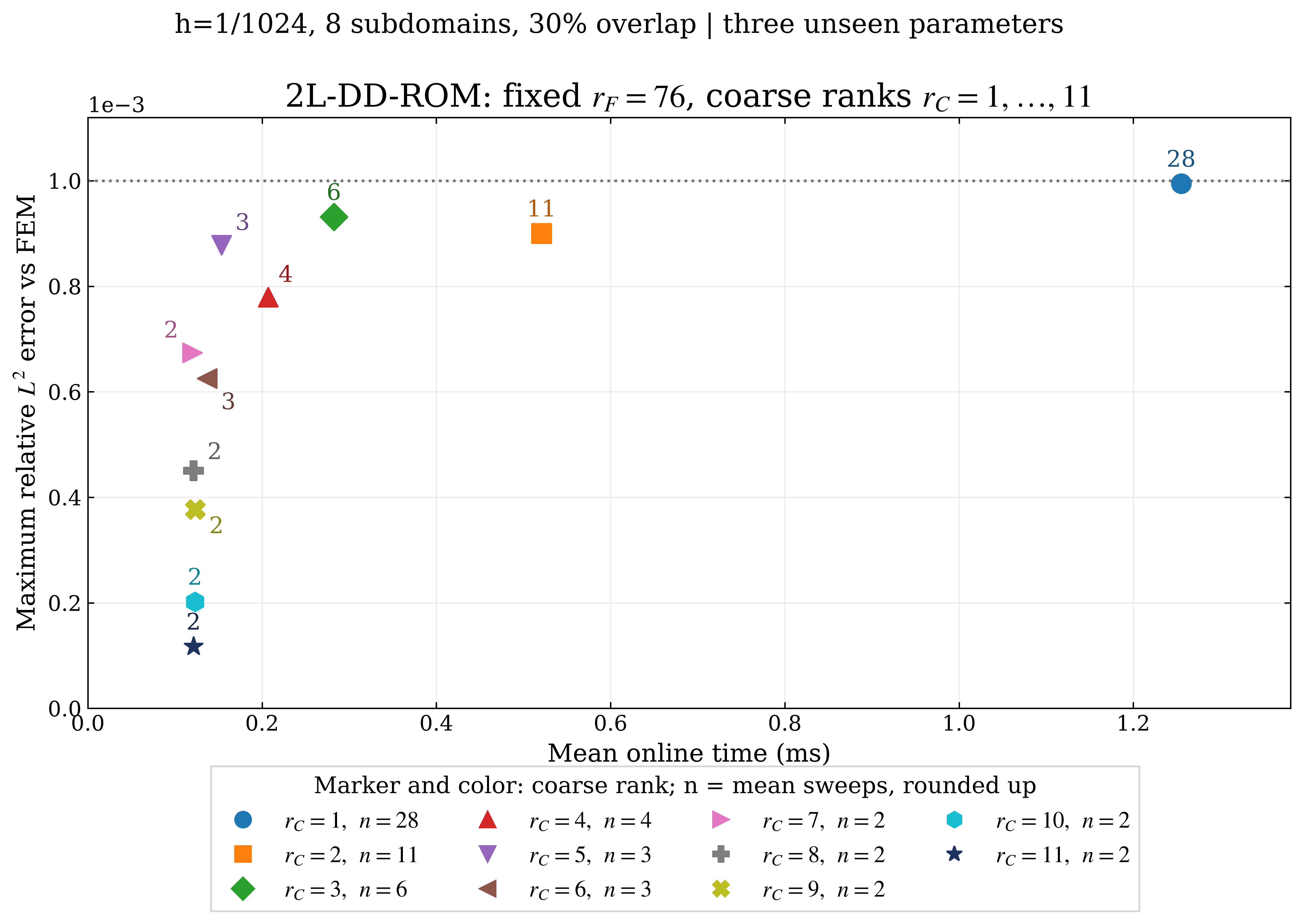}
    \caption{1D Poisson equation, $8$ subdomains, fixed $\varepsilon_F=10^{-6}$ ($r_F=76$): 2L-DD-ROM maximum relative $L^2$ error with respect to the FE solution versus the 2L-DD-ROM online time for the coarse ROM dimensions $r_C=1,\ldots,11$.
    The numbers next to the markers and $n$ in the legend are the numbers of iterations.
    The dotted line marks the accuracy target $10^{-3}$.}
    \label{fig:1d-gaussian-pareto}
\end{figure}

To summarize the general behavior of the 2L-DD-ROM with respect to the coarse ROM space dimension, we include a Pareto plot in Figure~\ref{fig:1d-gaussian-pareto}, which shows, for the fixed fine ROM space tolerance $\varepsilon_F=10^{-6}$ ($r_F=76$) and the coarse ROM dimensions $r_C=1,\ldots,11$, the maximum relative $L^2$ error with respect to the FE solution over the $3$ test parameters versus the online time of the 2L-DD-ROM.
All configurations reach the accuracy target.
As the coarse ROM space is enlarged, the maximum error decreases from $9.9\times10^{-4}$ for $r_C=1$ to $1.2\times10^{-4}$ for $r_C=11$.
In 1D, a single 2L-DD-ROM iteration reduces the error substantially, so the iterations can stop with an error well below the accuracy target.
The Pareto plot in Figure~\ref{fig:1d-gaussian-pareto} shows that, as we increase the coarse ROM space dimension, both the online time and the error of the 2L-DD-ROM generally decrease.

\subsection{2D Poisson equation}
\label{sec:numerical-2d}

\subsubsection{Setup}
\label{sec:numerical-2d-setup}

\paragraph{Problem and discretization.}
We solve the Poisson equation \eqref{eqn:poisson} on $\Omega=(0,1)^2$ with homogeneous Dirichlet boundary conditions.
We use P1 finite elements on a uniform triangular mesh with $n_h$ intervals in each direction.
The mesh size is $h=1/n_h$ and the number of FE degrees of freedom is $N_h=(n_h-1)^2$.

\paragraph{Forcing term.}
We use a moving Gaussian source:
\begin{equation}
    f(x,y;\mu)=\exp\!\Big(-\frac{(x-c_1)^2+(y-c_2)^2}{2\sigma^2}\Big),\qquad \mu=(c_1,c_2),
    \label{eqn:gauss-2d}
\end{equation}
where $(c_1,c_2)$ is the position of the source and $\sigma=0.05$ is its width.
The training set consists of $M=289$ parameters: $17\times17$ uniformly spaced positions in $[0.1,0.9]^2$.
To compare the new 2L-DD-ROM with the standard 1L-DD-ROM, 
we use $3$ test parameters, $\mu_1=(0.37,0.62)$, $\mu_2=(0.71,0.28)$, and $\mu_3=(0.24,0.83)$, which are not in the training set.
Thus, our numerical investigation is carried   out in the predictive regime.

\paragraph{Subdomains and ROM settings.}
The spatial domain is divided into $N_s=k\times k$ overlapping subdomains of equal size, which are tensor products of $k$ overlapping intervals.
Neighboring subdomains overlap by a fraction $\delta$ of the subdomain size, and each subdomain boundary is moved to the nearest mesh node, so that every subdomain is a union of mesh elements.
The partition-of-unity weights $\boldsymbol\chi_i$ blend the overlaps.
We use the mesh $h=1/128$ ($N_h=16{,}129$), $N_s=4\times4$ subdomains, and $\delta=0.3$, unless stated otherwise.
The coarse POD tolerance is $\varepsilon_C=0.1$, which gives $r_C=63$ coarse ROM basis functions, and the local POD tolerance is $\varepsilon_F=10^{-3}$.
This gives between $28$ and $46$ local POD modes per subdomain ($28$ in the corner subdomains, $36$ in the edge subdomains, and $46$ in the interior subdomains), that is, $r_F=584$ fine basis functions in total.
As in 1D, we use the coarse matrix $\widetilde A_C=C_C^\top A_hC_C$.

\paragraph{Error measure and stopping criterion.}
As in 1D, %
to evaluate the DD-ROMs, we report the number of iterations $n$ needed to reach the accuracy target \eqref{eq:gaussian-unseen-stopping}.
This target is of the order of the FE discretization error on the mesh $h=1/128$ (e.g., $7.6\times10^{-4}$ for the test parameter $\mu_1$, see Appendix~\ref{app:verification}), so iterating beyond it does not improve the accuracy with respect to the exact solution.
Since the iteration counts can differ slightly among the test parameters, we report the mean over the $3$ test parameters, rounded up to an integer.
The online time is the wall-clock time of one online solve: It includes the projection of the load vector onto the fine ROM space, the iterations, and the reconstruction of the FE coefficient vector.
It is the median of $5$ repetitions, averaged over the $3$ test parameters.
The iteration counts are determined first, using the FE solution as reference; the timed runs then perform exactly these numbers of iterations, without error evaluations.
We use this two-step procedure so that the online time does not include the error evaluations, which require the FE solution and are therefore not part of a practical online solve.

As a reference, we solve the FEM system \eqref{eqn:linear-system} with the conjugate gradient method, stopped with the same rule, and with $A_h$ assembled once and reused.
As for the DD-ROMs, the FEM time is the median of $5$ repetitions, averaged over the $3$ test parameters.

On the mesh $h=1/128$, FEM needs $181$ iterations on average and $47.6$\,ms per solve.
The DD-ROM speedup is the FEM time divided by the DD-ROM online time. %

\subsubsection{%
Numerical Results}
\label{sec:numerical-2d-gauss}

\begin{figure}[H]
    \centering
    \makebox[\textwidth][c]{%
        \includegraphics[width=0.45\textwidth]{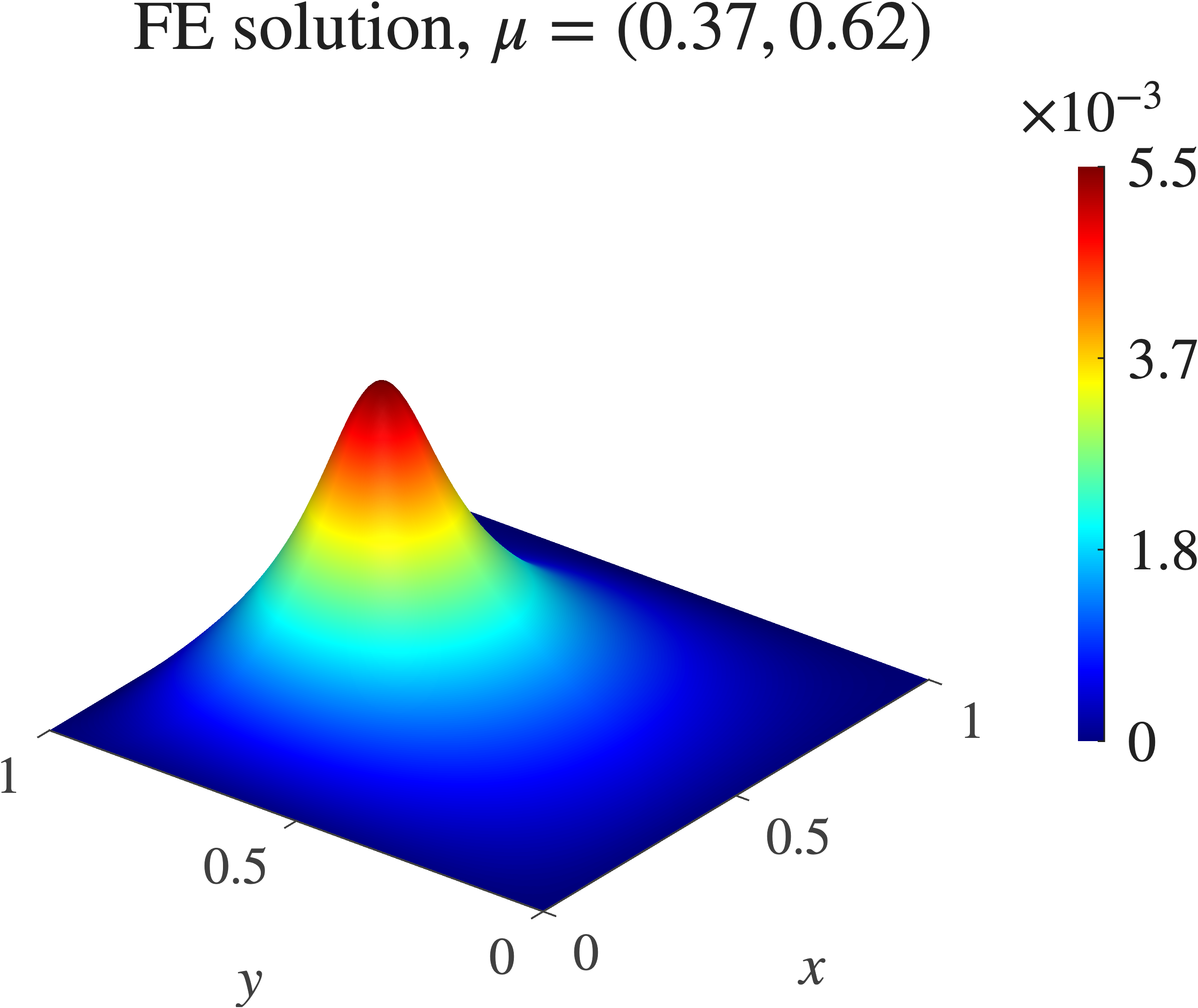}\hspace{0.5mm}%
        \includegraphics[width=0.45\textwidth]{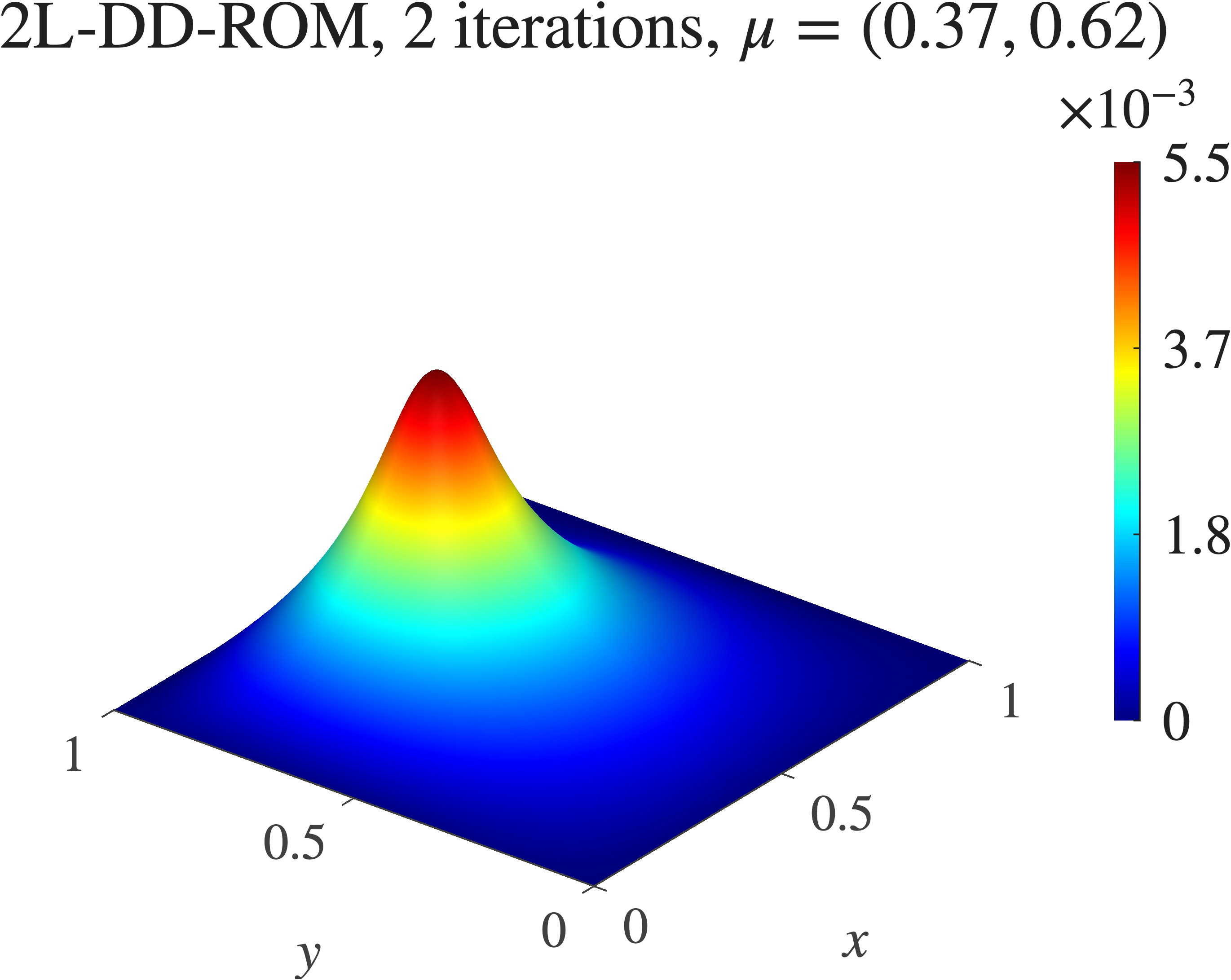}\hspace{0.5mm}%
        \includegraphics[width=0.45\textwidth]{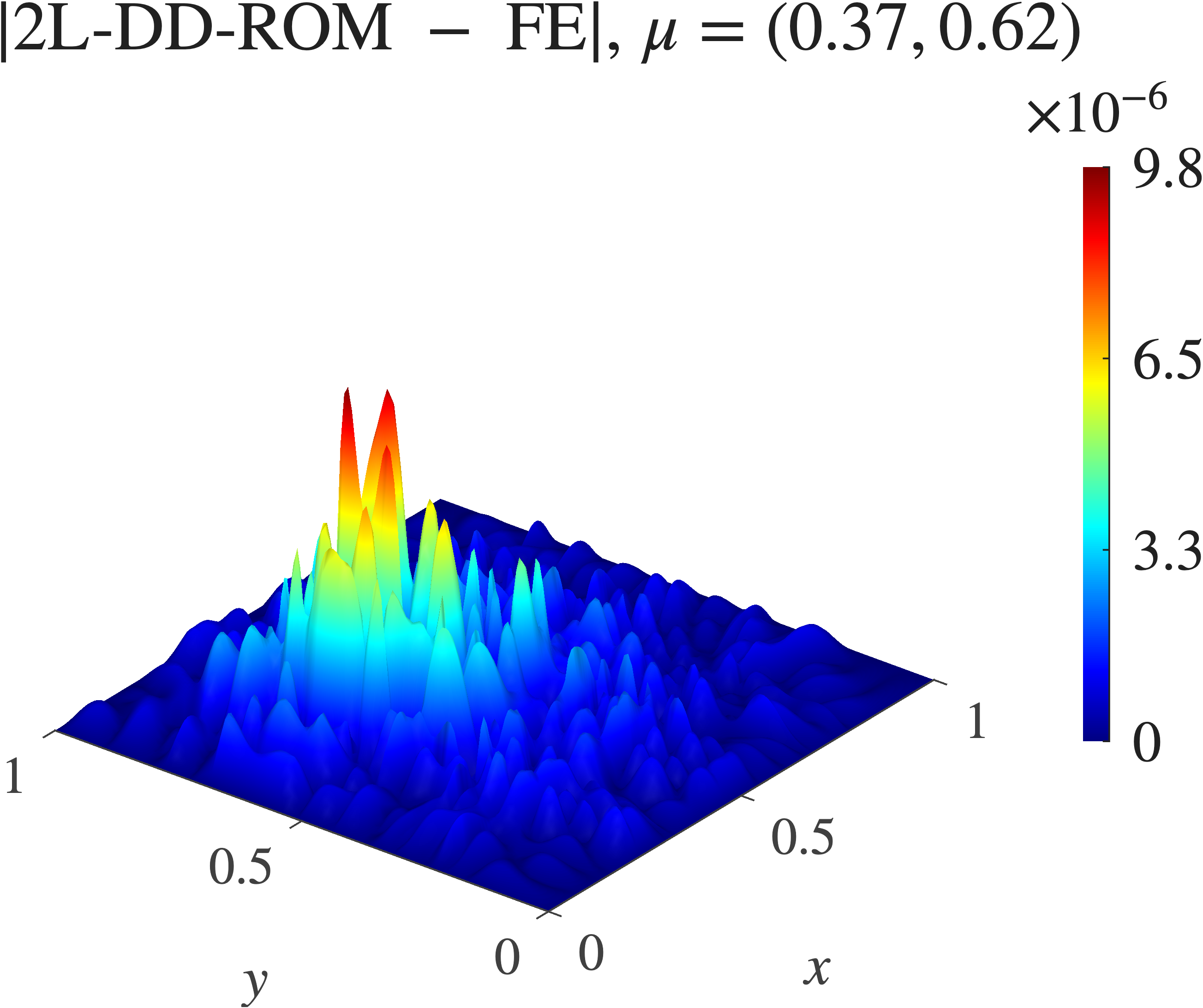}}\\[1.5ex]
    \makebox[\textwidth][c]{%
        \includegraphics[width=0.45\textwidth]{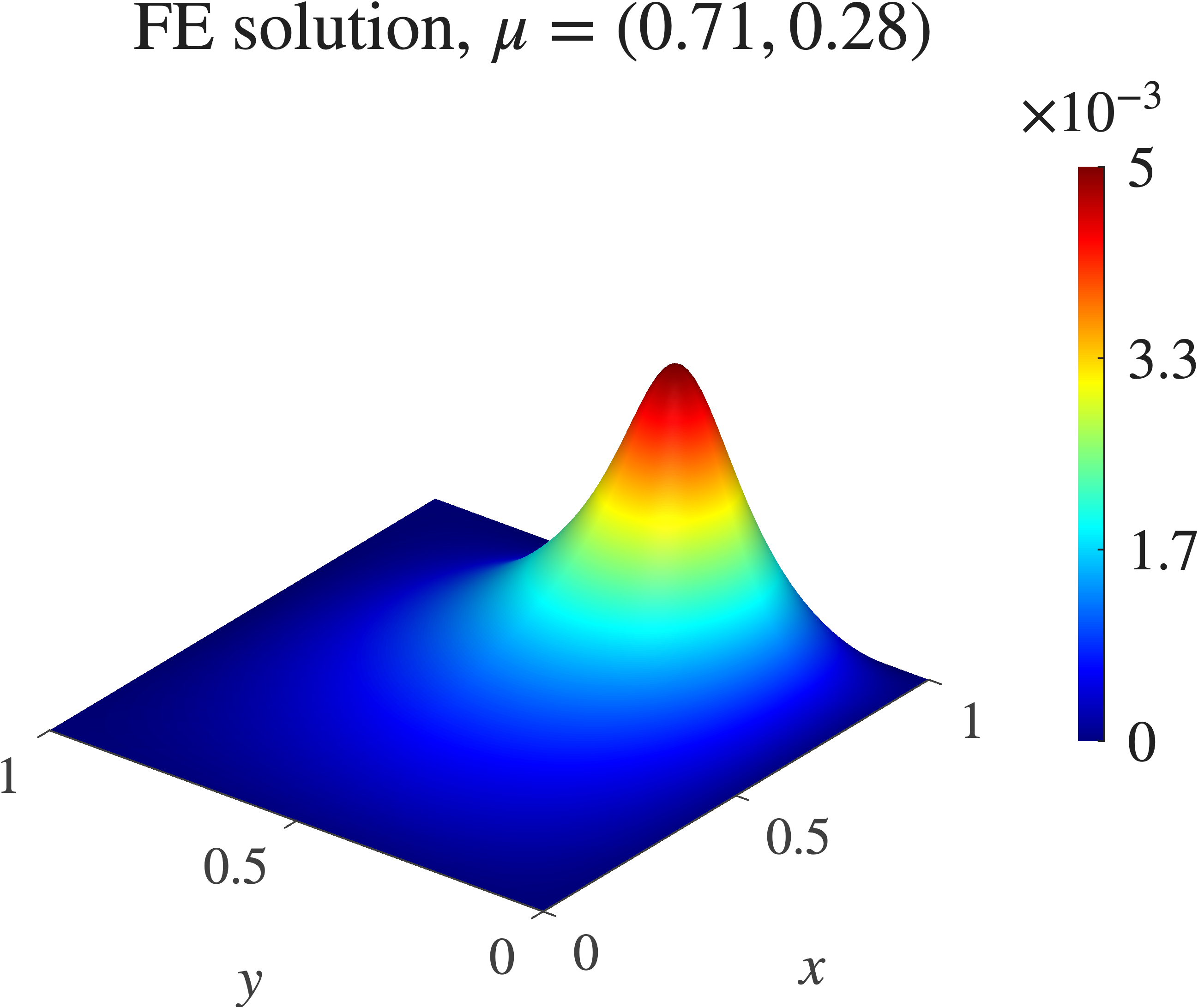}\hspace{0.5mm}%
        \includegraphics[width=0.45\textwidth]{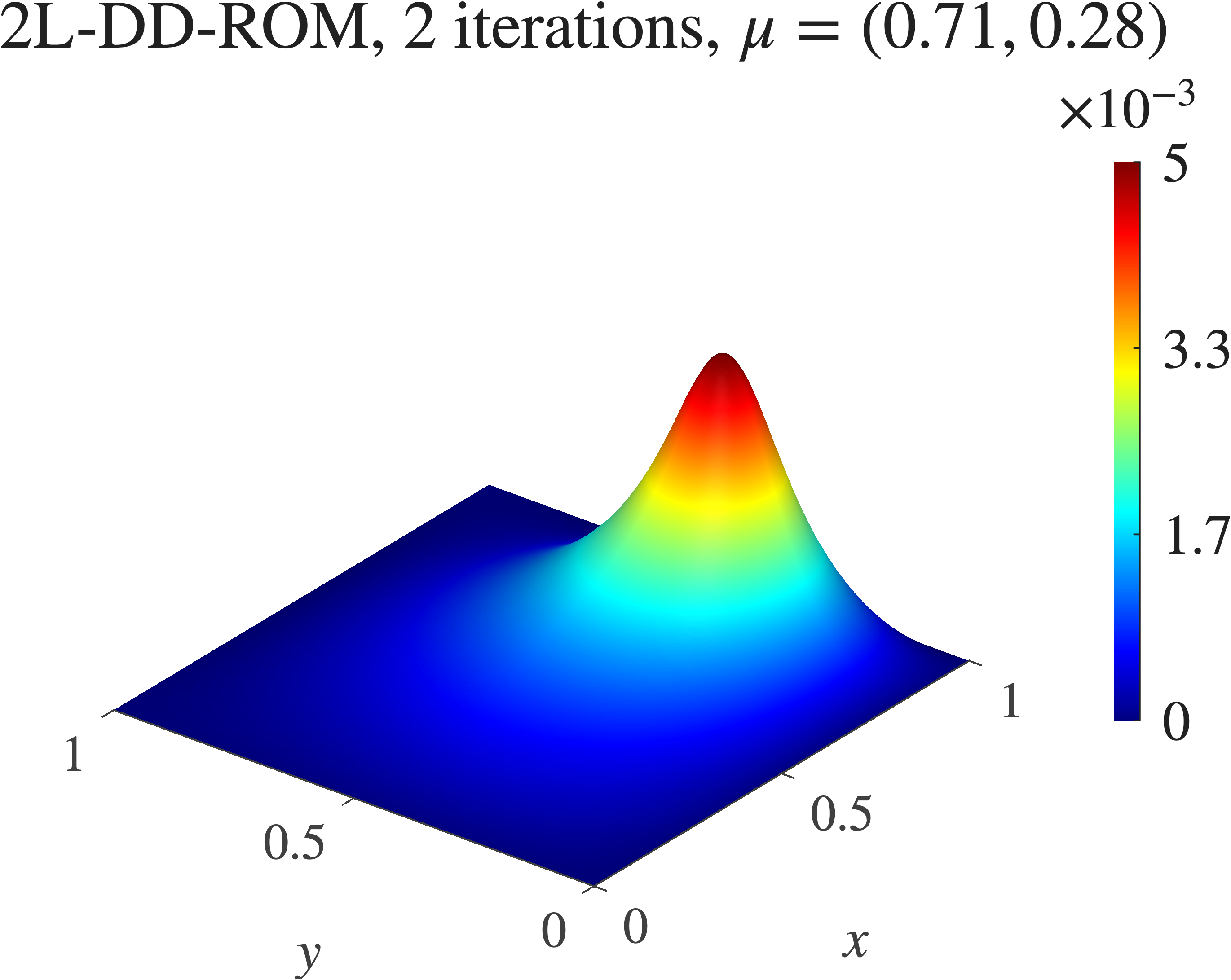}\hspace{0.5mm}%
        \includegraphics[width=0.45\textwidth]{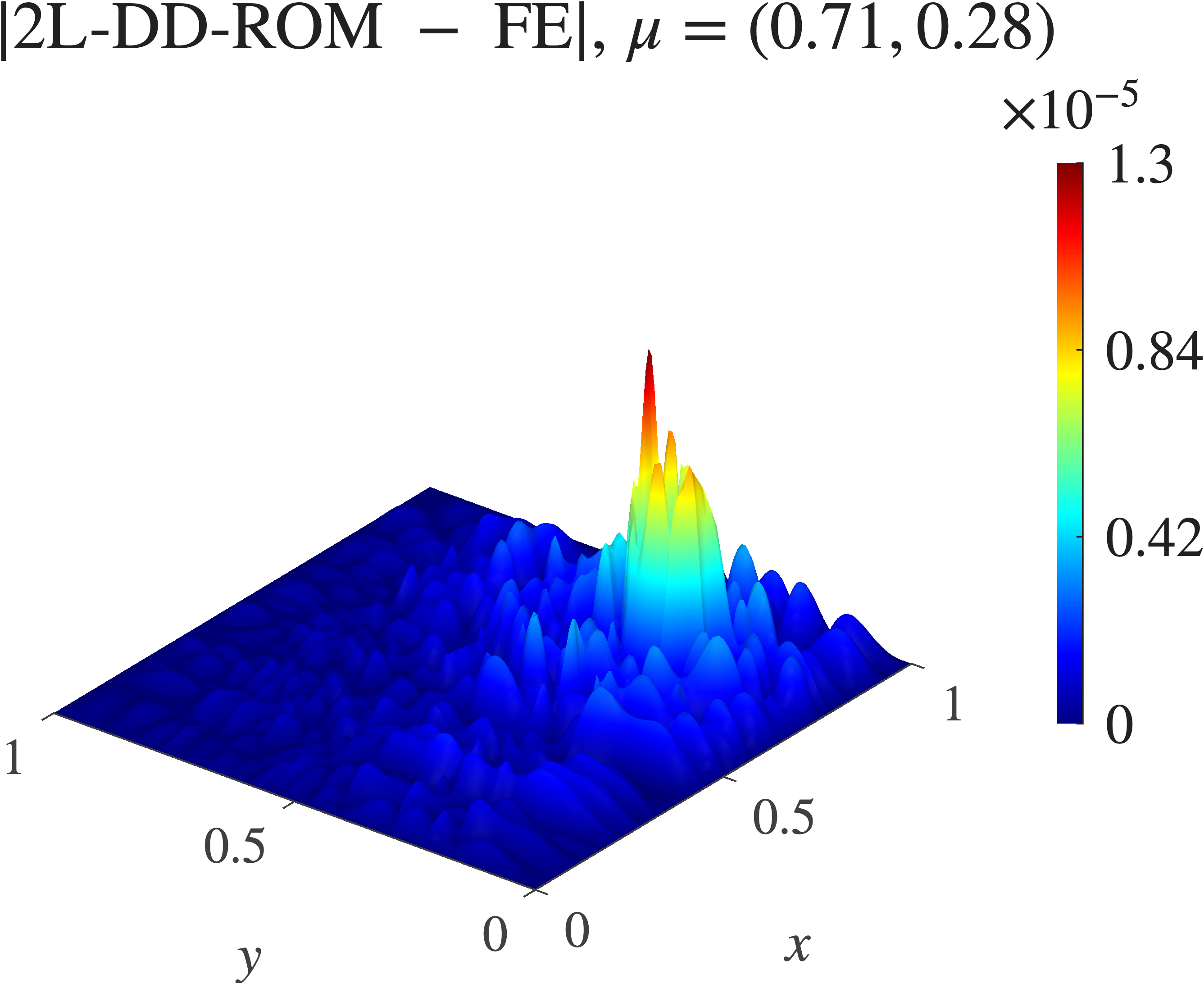}}\\[1.5ex]
    \makebox[\textwidth][c]{%
        \includegraphics[width=0.45\textwidth]{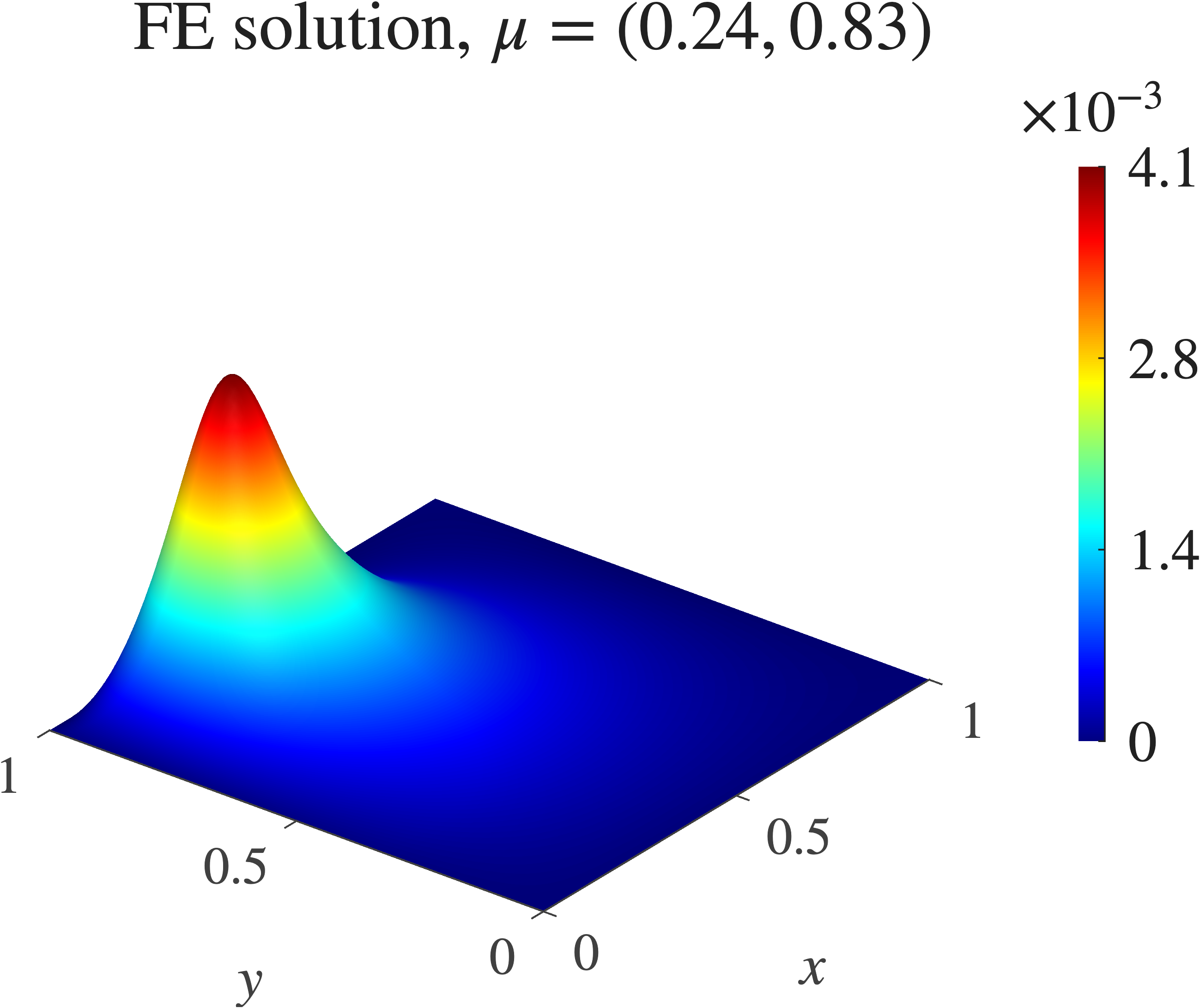}\hspace{0.5mm}%
        \includegraphics[width=0.45\textwidth]{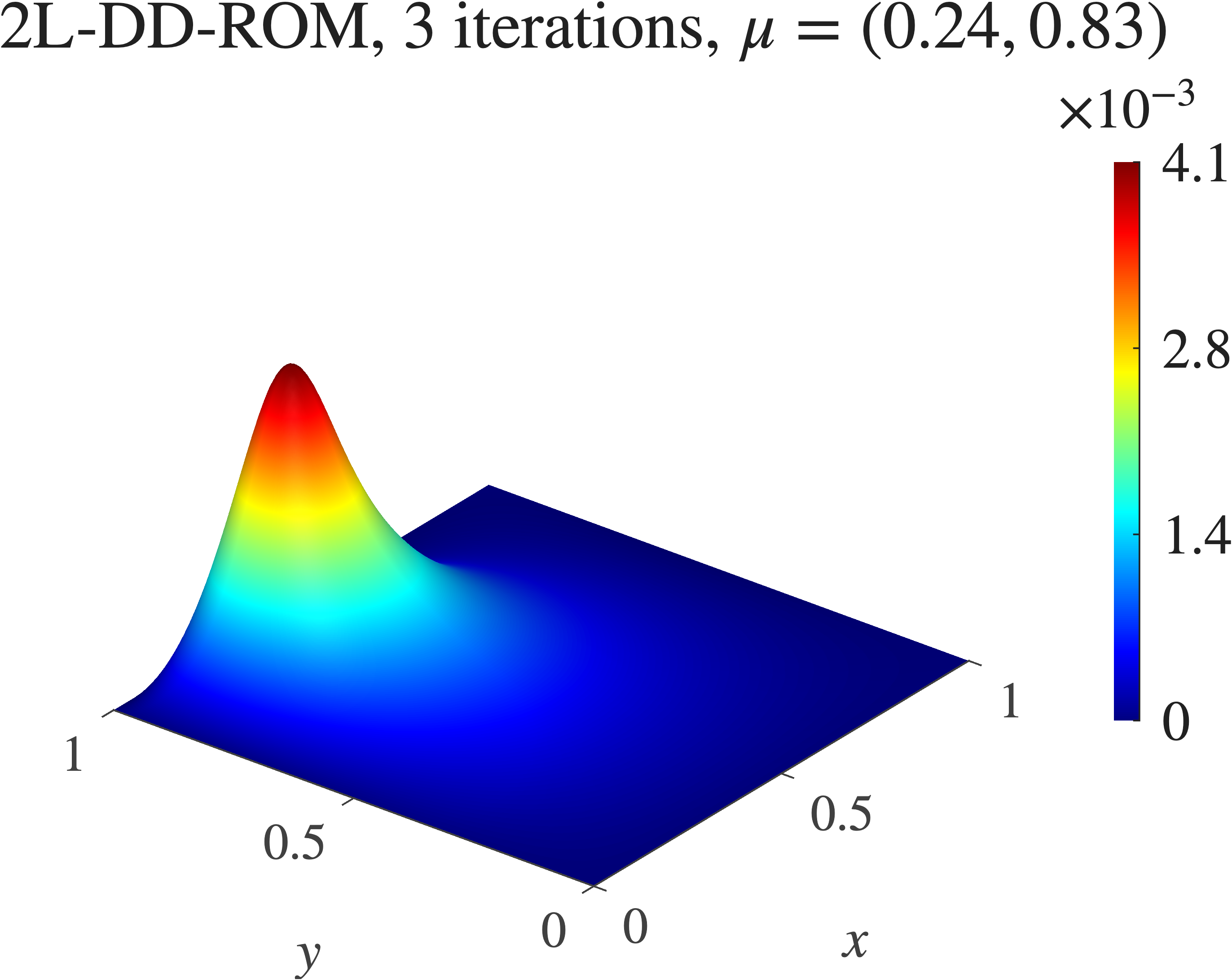}\hspace{0.5mm}%
        \includegraphics[width=0.45\textwidth]{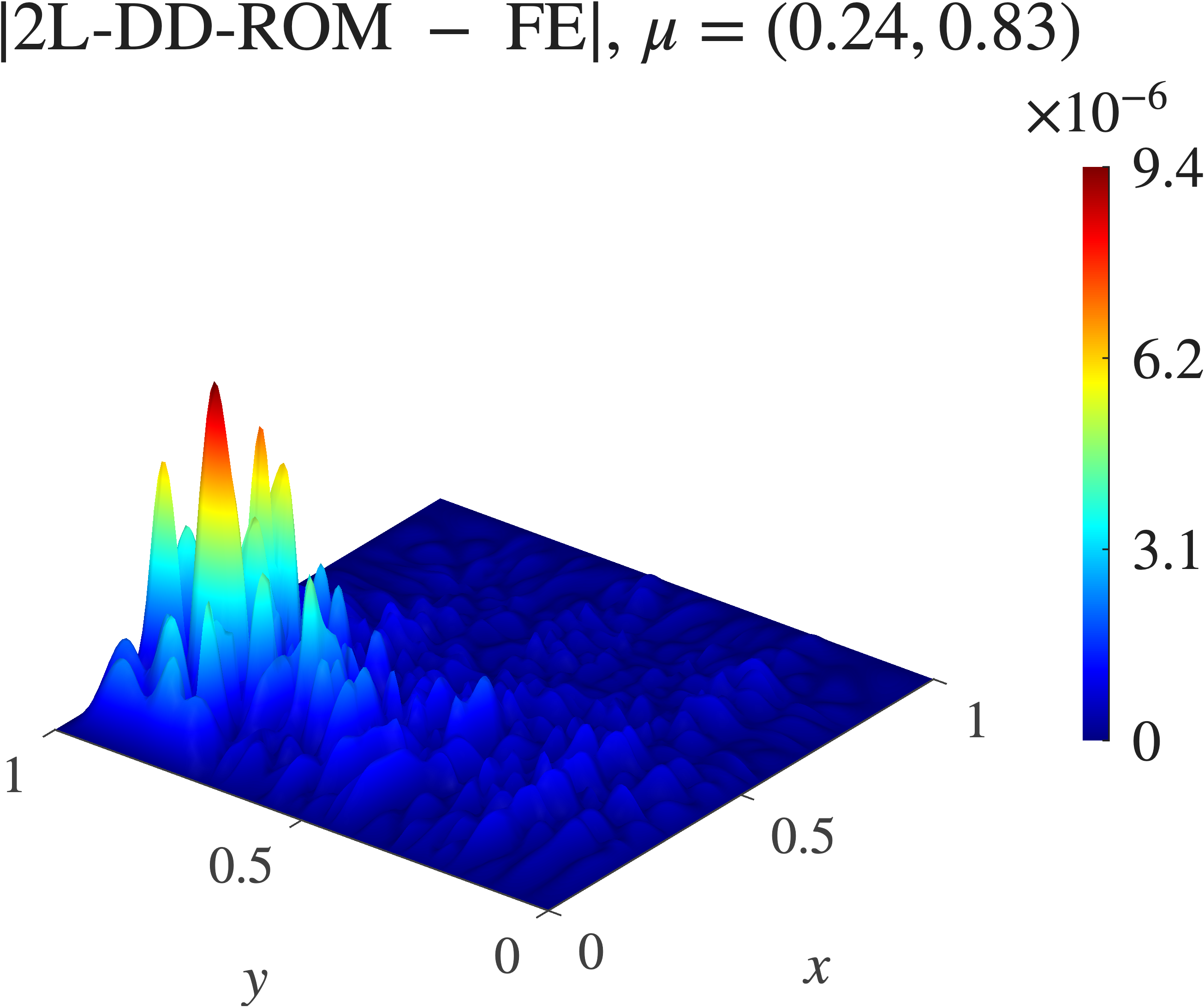}}
    \caption{2D Poisson equation, $4\times4$ subdomains.
    Rows: test parameters $\mu_1=(0.37,0.62)$, $\mu_2=(0.71,0.28)$, $\mu_3=(0.24,0.83)$.
    Columns: FE solution, 2L-DD-ROM solution at the accuracy target ($2$, $2$, and $3$ iterations), and pointwise error $|u_{2L}-u_h|$.
    The FE and 2L-DD-ROM solutions in each row use the same color scale.}
    \label{fig:2d-fields}
\end{figure}

\paragraph{Solutions and errors.}
Figure~\ref{fig:2d-fields} shows, for the $3$ test parameters, the FE solution, the 2L-DD-ROM solution after the iterations needed to reach the accuracy target ($2$, $2$, and $3$ iterations), and the pointwise error $|u_{2L}-u_h|$ at the mesh nodes.
The FE and 2L-DD-ROM solutions, which are plotted with the same color scale, %
cannot be distinguished.
The maximum pointwise error is about $10^{-5}$, compared with a maximum of the solution of about $5\times10^{-3}$.
The error is largest around the source, where the solution has the largest gradients, and it is small in the rest of the domain.
Thus, we conclude that the 2L-DD-ROM yields accurate approximations.  

\begin{figure}[H]
    \centering
    \includegraphics[width=0.5\linewidth]{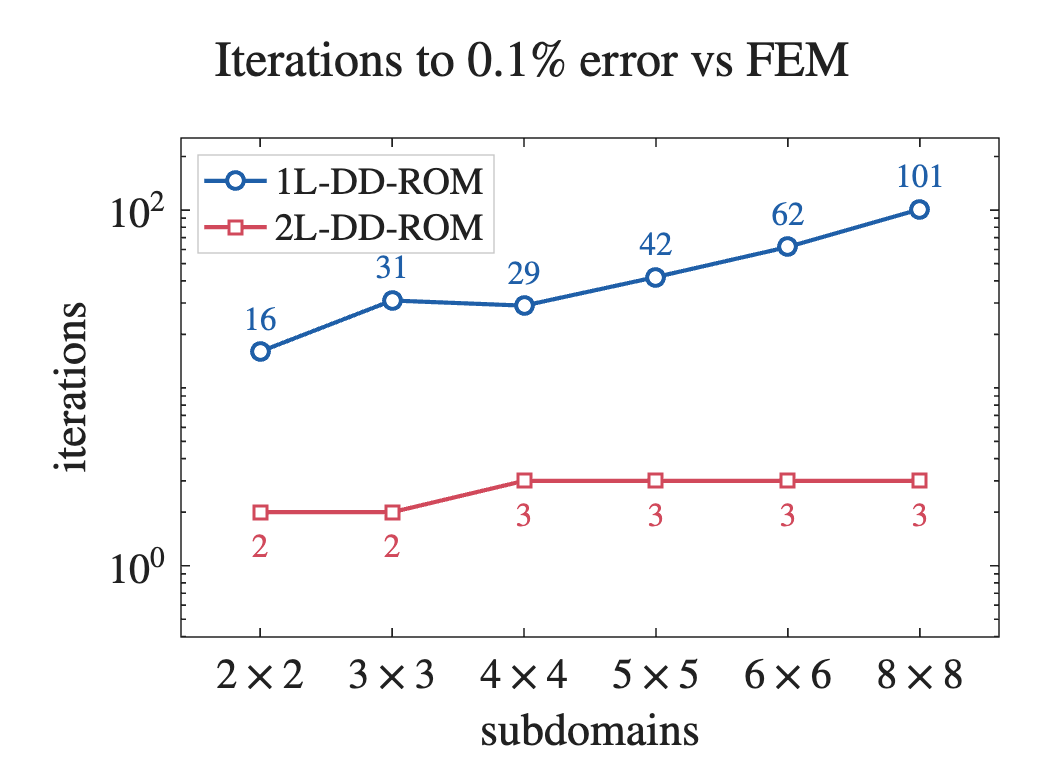}\hfill
    \includegraphics[width=0.5\linewidth]{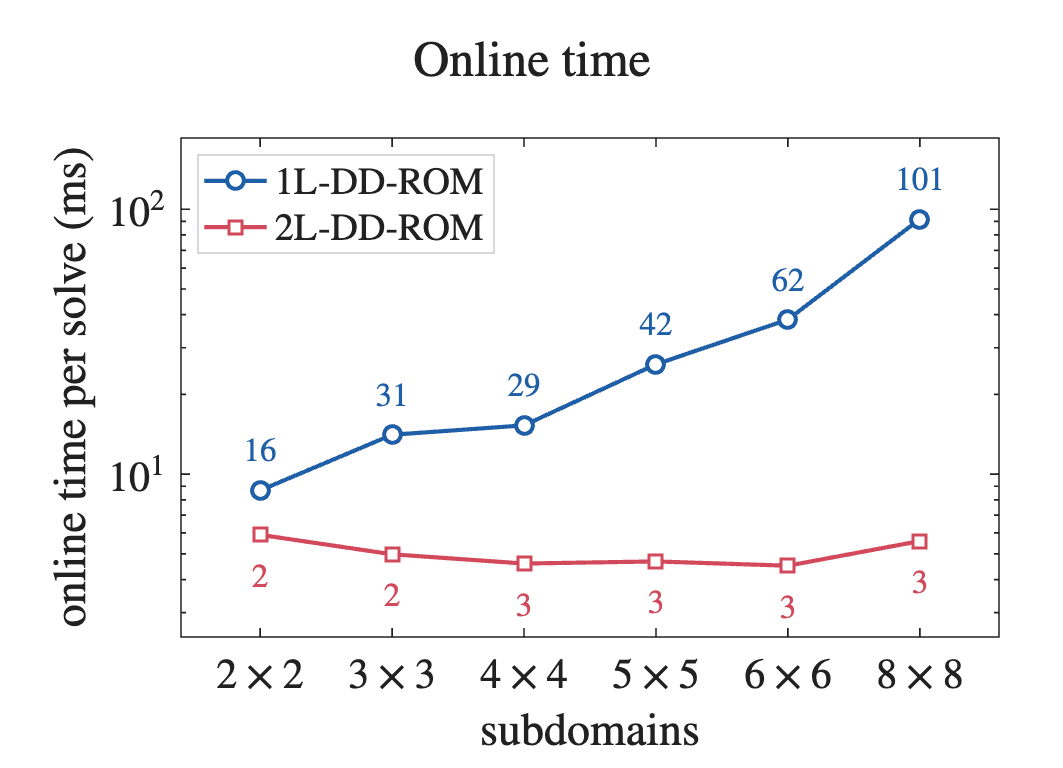}
    \caption{2D Poisson equation.
    Left: DD-ROM number of iterations to reach $0.1\%$ error with respect to the FE solution versus the number of subdomains.
    Right: DD-ROM online time per solve; the numbers next to the markers are the iteration counts.}
    \label{fig:2d-subdomains}
\end{figure}

\begin{figure}[H]
    \centering
    \includegraphics[width=0.8\linewidth]{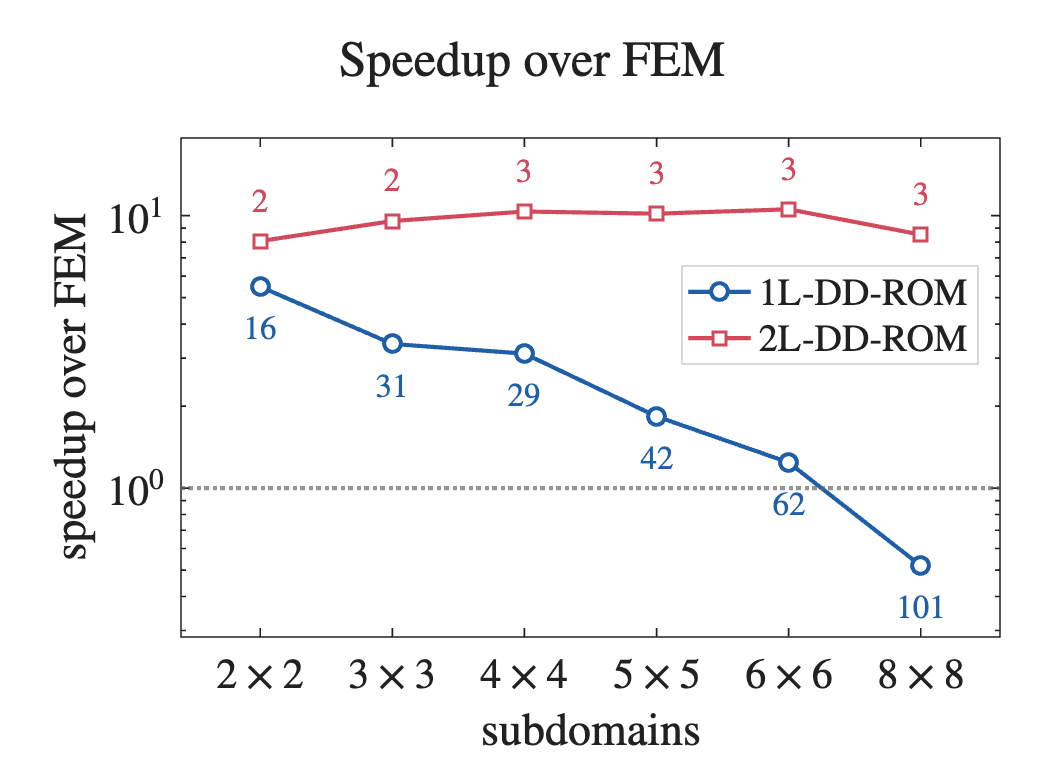}
    \caption{2D Poisson equation: DD-ROM speedup with respect to FEM versus the number of subdomains. The numbers next to the markers are the iteration counts.}
    \label{fig:2d-speedup-subdomains}
\end{figure}

\paragraph{Effect of the number of subdomains.}
Table~\ref{tab:2d-subdomains} and Figures~\ref{fig:2d-subdomains} and \ref{fig:2d-speedup-subdomains} show the DD-ROM number of iterations, the online time, and the speedup with respect to FEM for $N_s=2\times2,\ldots,8\times8$ subdomains.
The number of iterations of the 1L-DD-ROM grows with the number of subdomains, from $16$ for $2\times2$ to $101$ for $8\times8$ subdomains.
This is the expected behavior of the one-level Schwarz method: the information travels only between neighboring subdomains in each iteration, so more subdomains require more iterations.
In contrast, the 2L-DD-ROM needs only $2$ or $3$ iterations for every number of subdomains.
The coarse ROM correction exchanges global information in each iteration, which makes the convergence essentially independent of the number of subdomains.

As expected, the online time follows the same trend (Figure~\ref{fig:2d-subdomains}, right).
The dimension $r_F$ of the fine ROM space grows with the number of subdomains (Table~\ref{tab:2d-subdomains}), so each iteration becomes more expensive.
For the 1L-DD-ROM, this adds to the growth of the number of iterations, and the online time increases from $8.7$\,ms ($2\times2$) to $91.8$\,ms ($8\times8$).
For the 2L-DD-ROM, the online time stays between $4.5$ and $5.9$\,ms.
Thus, the 2L-DD-ROM is about $1.5$ times faster than the 1L-DD-ROM for $2\times2$ subdomains and about $16$ times faster for $8\times8$ subdomains.
With respect to FEM, the 2L-DD-ROM has speedups between $8.1$ ($2\times2$) and $10.6$ ($6\times6$), while the 1L-DD-ROM is slower than FEM for $8\times8$ subdomains.
Thus, these results show that the 2L-DD-ROM is significantly faster than the standard 1L-DD-ROM.

\begin{table}[H]
    \centering
    \caption{2D Poisson equation, $\varepsilon_F=10^{-3}$, $r_C=63$: dimension of the fine ROM space, number of iterations to reach $0.1\%$ error with respect to the FE solution, online time, and speedup with respect to FEM ($47.6$\,ms per solve) for the new 2L-DD-ROM and the standard 1L-DD-ROM. \\[-0.1cm]}
    \label{tab:2d-subdomains}
    \small\setlength{\tabcolsep}{4pt}
    \begin{tabular}{lcccccc}
        \hline
        subdomains $N_s$      & $2\times2$ & $3\times3$ & $4\times4$ & $5\times5$ & $6\times6$ & $8\times8$ \\
        \hline
        $r_F$                 & 360   & 482   & 584   & 702   & 800   & 1080 \\
        1L-DD-ROM iterations  & 16    & 31    & 29    & 42    & 62    & 101 \\
        2L-DD-ROM iterations  & 2     & 2     & 3     & 3     & 3     & 3 \\
        1L-DD-ROM time (ms)   & 8.7   & 14.1  & 15.3  & 26.0  & 38.3  & 91.8 \\
        2L-DD-ROM time (ms)   & 5.90  & 4.98  & 4.60  & 4.68  & 4.51  & 5.59 \\
        1L-DD-ROM speedup     & 5.5   & 3.4   & 3.1   & 1.8   & 1.2   & 0.52 \\
        2L-DD-ROM speedup     & 8.1   & 9.6   & 10.4  & 10.2  & 10.6  & 8.5 \\
        \hline
    \end{tabular}
\end{table}

\subsubsection{%
Sensitivity Study}
\label{sec:numerical-2d-sensitivity}

In this subsection, we study the sensitivity of the results in Section~\ref{sec:numerical-2d-gauss} with respect to the overlap, the mesh size, and the fine and coarse ROM spaces.

\begin{figure}[H]
    \centering
    \includegraphics[width=0.49\linewidth]{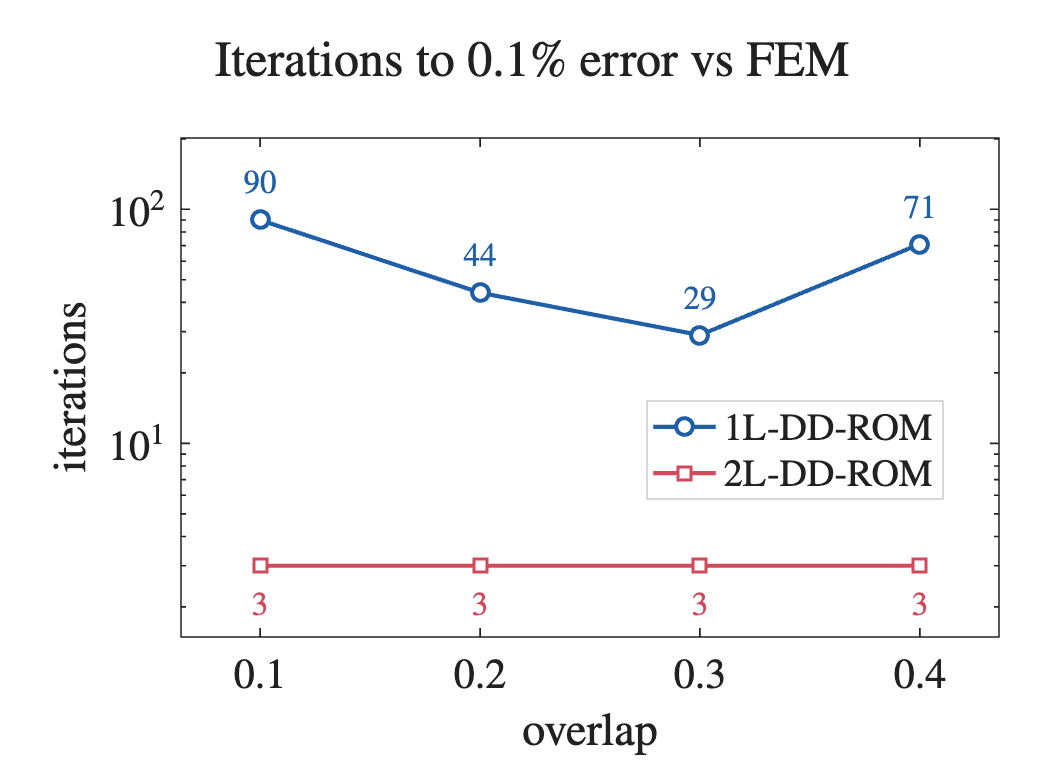}\hfill
    \includegraphics[width=0.49\linewidth]{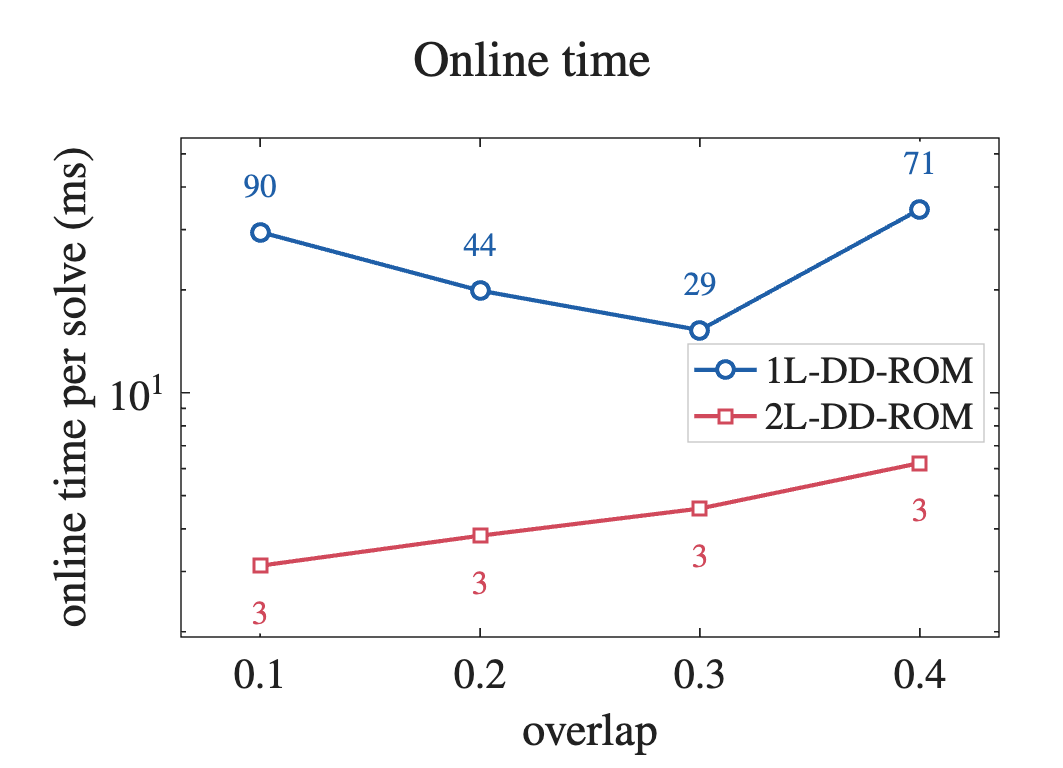}
    \caption{2D Poisson equation, $4\times4$ subdomains.
    Left: DD-ROM number of iterations to reach $0.1\%$ error with respect to the FE solution versus the overlap $\delta$.
    Right: DD-ROM online time per solve; the numbers next to the markers are the iteration counts.}
    \label{fig:2d-overlap}
\end{figure}

\paragraph{Effect of the overlap.}
Figure~\ref{fig:2d-overlap} shows the DD-ROM number of iterations and the DD-ROM online time for the overlaps $\delta=0.1,0.2,0.3,0.4$ ($4\times4$ subdomains).
The 1L-DD-ROM is sensitive to the overlap: it needs $90$ iterations for $\delta=0.1$, $44$ for $\delta=0.2$, $29$ for $\delta=0.3$, and $71$ for $\delta=0.4$.
Thus, these results suggest that, for small overlaps, the information exchange between neighboring subdomains is weak, which slows down the convergence.
At the same time, the dimension of the fine ROM space grows with the overlap ($r_F=452,520,584,712$ for $\delta=0.1,0.2,0.3,0.4$), so each iteration is also more expensive.
The 2L-DD-ROM needs $3$ iterations for every overlap, and its online time stays between $3.1$ and $6.2$\,ms, compared with $15$ to $34$\,ms for the 1L-DD-ROM.
Thus, the number of iterations of the 2L-DD-ROM is insensitive to the overlap; the overlap affects only the cost of each iteration, through $r_F$.

\paragraph{Effect of the local POD tolerance.}
To understand the increase of the number of 1L-DD-ROM iterations for $\delta=0.4$, Table~\ref{tab:2d-overlap-fe} compares the 1L-DD-ROM and the 2L-DD-ROM for the local POD tolerances $\varepsilon_F=10^{-3},10^{-4},10^{-6}$ with the FE Schwarz method, that is, the multiplicative Schwarz method applied to the FE system with FE local solves on the same subdomains.
As in 1D, we use the FE Schwarz method only as a reference for the number of iterations: It is the same Schwarz iteration as in the 1L-DD-ROM, but with FE local solves, so the difference between the two shows the effect of the local POD approximation.
We note, however, that, as in the rest of the paper, the accuracy in this sensitivity study is measured with respect to the (monolithic) FE solution.
For the FE Schwarz method, a larger overlap always reduces the number of iterations ($90$, $44$, $29$, $19$).
For the small overlaps $\delta=0.1$ and $\delta=0.2$, the 1L-DD-ROM needs essentially the same number of iterations as the FE Schwarz method for all three local POD tolerances: $90$, $89$, and $89$ iterations for $\delta=0.1$ (compared with $90$ for the FE Schwarz method), and $44$ iterations for all three tolerances for $\delta=0.2$ (compared with $44$).
For larger overlaps, the 1L-DD-ROM iteration count deviates from that of the FE Schwarz method, and the deviation depends on the local POD tolerance: for $\delta=0.4$, the 1L-DD-ROM needs $71$ and $72$ iterations for $\varepsilon_F=10^{-3}$ and $10^{-4}$, but only $21$ iterations for $\varepsilon_F=10^{-6}$; for $\delta=0.3$, it needs $40$ iterations for $\varepsilon_{F}=10^{-6}$, compared with $29$ for the FE Schwarz method.
These differences come from replacing the FE local solutions by local ROM solutions, which only approximate them.
We note that decreasing the local POD tolerance does not always reduce these differences: for $\delta=0.4$, the difference almost disappears for $\varepsilon_F=10^{-6}$, but for $\delta=0.3$, it appears only for $\varepsilon_F=10^{-6}$.
Thus, the 1L-DD-ROM is sensitive to both the overlap and the local POD tolerance.
In contrast, the 2L-DD-ROM needs $2$ or $3$ iterations for all overlaps and all tested local tolerances.
Thus, the 2L-DD-ROM is robust with respect to both the overlap and the local POD tolerance, and the overlap can be chosen to keep $r_F$ small.
\begin{table}[H]
    \centering
    \caption{2D Poisson equation, $4\times4$ subdomains: number of iterations to reach $0.1\%$ error with respect to the FE solution for the FE Schwarz method (FE local solves) and for the 1L-DD-ROM and 2L-DD-ROM with local POD tolerances $\varepsilon_F=10^{-3},10^{-4},10^{-6}$. \\[-0.1cm]}
    \label{tab:2d-overlap-fe}
    \begin{tabular}{c c ccc ccc}
        \hline
        & FE Schwarz & \multicolumn{3}{c}{1L-DD-ROM} & \multicolumn{3}{c}{2L-DD-ROM} \\
        $\delta$ & & $10^{-3}$ & $10^{-4}$ & $10^{-6}$ & $10^{-3}$ & $10^{-4}$ & $10^{-6}$ \\
        \hline
        $0.1$ & 90 & 90 & 89 & 89 & 3 & 3 & 3 \\
        $0.2$ & 44 & 44 & 44 & 44 & 3 & 2 & 2 \\
        $0.3$ & 29 & 29 & 29 & 40 & 3 & 2 & 2 \\
        $0.4$ & 19 & 71 & 72 & 21 & 3 & 2 & 2 \\
        \hline
    \end{tabular}
\end{table}

\begin{figure}[H]
    \centering
    \includegraphics[width=0.5\linewidth]{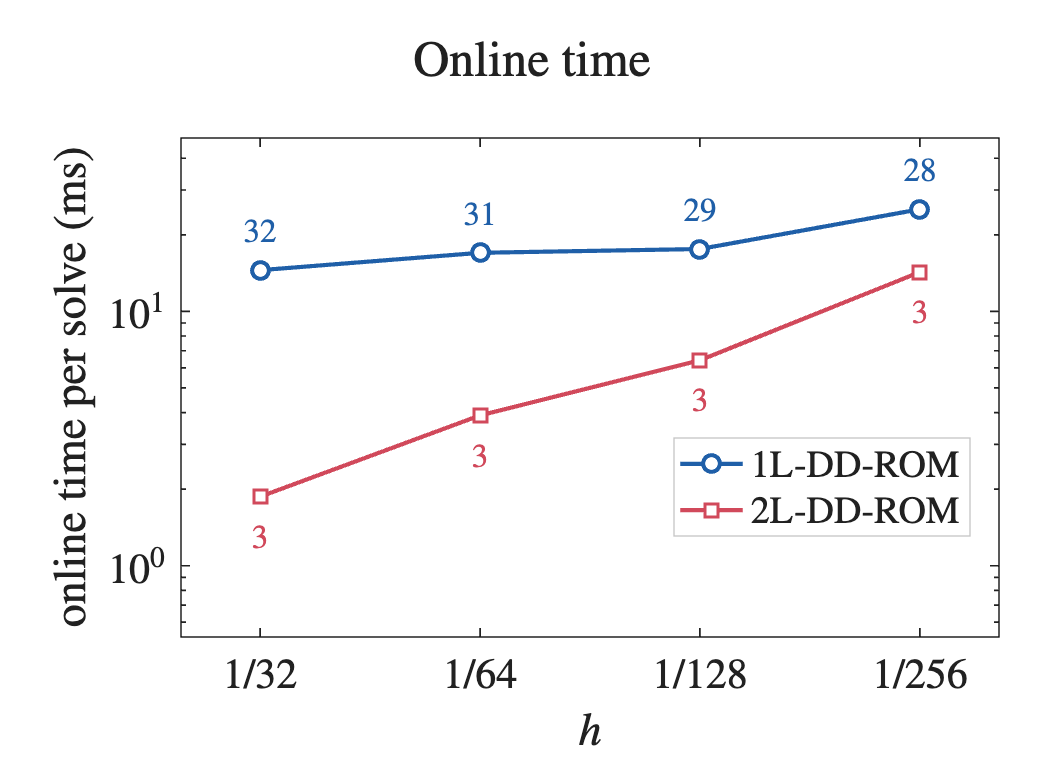}\hfill
    \includegraphics[width=0.5\linewidth]{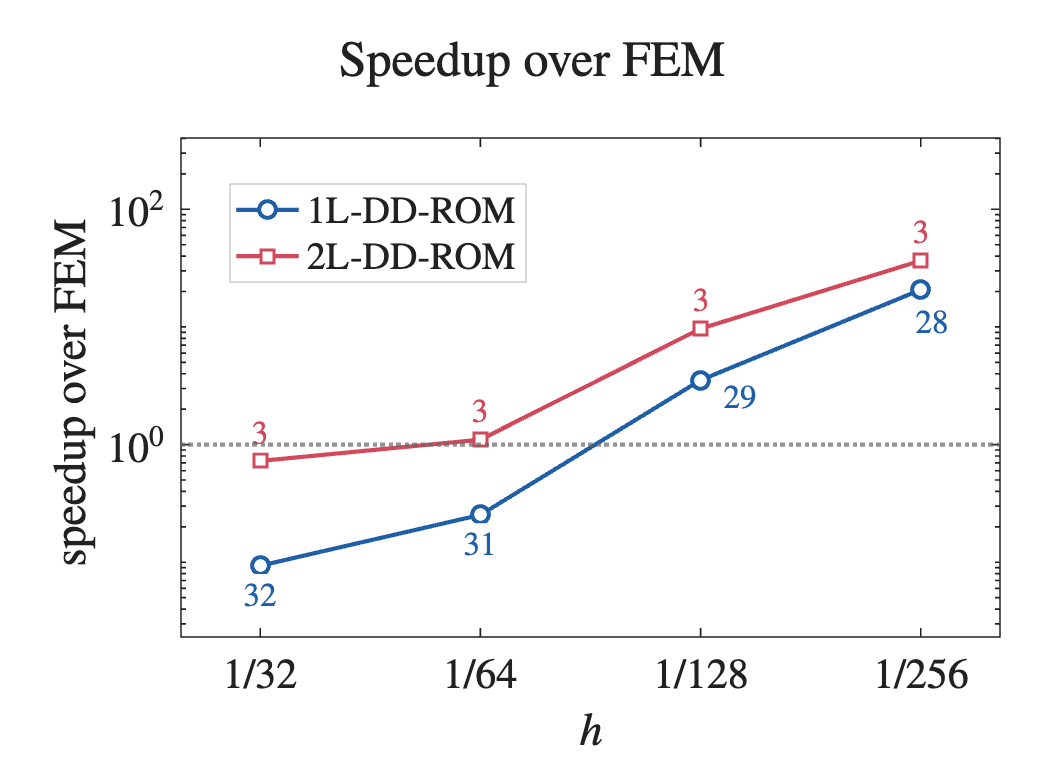}
    \caption{2D Poisson equation, $4\times4$ subdomains.
    Left: DD-ROM online time per solve versus the mesh size $h$.
    Right: DD-ROM speedup with respect to FEM versus $h$.
    The numbers next to the markers are the iteration counts.}
    \label{fig:2d-time-h}
\end{figure}

\paragraph{Effect of the mesh size.}
Table~\ref{tab:2d-speedup-h} and Figure~\ref{fig:2d-time-h} show the DD-ROM online time and the speedup with respect to the FEM for the mesh sizes $h=1/32, 1/64, 1/128, 1/256$ ($4\times4$ subdomains).
The number of iterations does not depend on the mesh size: the 1L-DD-ROM needs $28$ to $32$ iterations and the 2L-DD-ROM needs $3$ iterations on every mesh.
This is expected, since the ROM dimensions $r_C$ and $r_F$ are determined by the POD tolerances and do not grow when the mesh is refined ($r_C=63$, $r_F$ between $520$ and $596$).
The 2L-DD-ROM is faster than the 1L-DD-ROM on every mesh.
Its online time increases as the mesh is refined, from $1.9$\,ms ($h=1/32$) to $6.4$\,ms ($h=1/128$) and $14.3$\,ms ($h=1/256$), because the projection of the load vector and the reconstruction of the FE coefficient vector cost $\mathcal O(N_h\,r_F)$ operations, which grow with $N_h$; the iterations themselves do not depend on $N_h$.
The number of FEM iterations doubles with each refinement, from $47.3$ ($h=1/32$) to $364.7$ ($h=1/256$), and the FEM time grows from $1.4$ to $522$\,ms.
Since the FEM time grows faster than the 2L-DD-ROM time, the 2L-DD-ROM is slower than FEM on the coarsest mesh $h=1/32$, %
but its speedup grows from $1.1$ ($h=1/64$) to $9.7$ ($h=1/128$) and $36.6$ ($h=1/256$).

\begin{table}[H]
    \centering
    \caption{2D Poisson equation, $4\times4$ subdomains, $\varepsilon_F=10^{-3}$, $r_C=63$: FEM iterations and time, online time of the DD-ROMs, and speedup with respect to FEM versus the mesh size. \\[-0.1cm]}
    \label{tab:2d-speedup-h}
    \begin{tabular}{lcccc}
        \hline
        $h$                   & $1/32$ & $1/64$ & $1/128$ & $1/256$ \\
        \hline
        FEM iterations        & 47.3   & 89.7   & 181     & 364.7 \\
        FEM time (ms)         & 1.36   & 4.30   & 62.1    & 521.8 \\
        1L-DD-ROM time (ms)   & 14.5   & 17.0   & 17.6    & 25.2 \\
        2L-DD-ROM time (ms)   & 1.87   & 3.90   & 6.42    & 14.27 \\
        1L-DD-ROM speedup     & 0.09   & 0.25   & 3.53    & 20.7 \\
        2L-DD-ROM speedup     & 0.73   & 1.10   & 9.67    & 36.6 \\
        \hline
    \end{tabular}
\end{table}

\begin{figure}[H]
    \centering
    \includegraphics[width=0.5\linewidth]{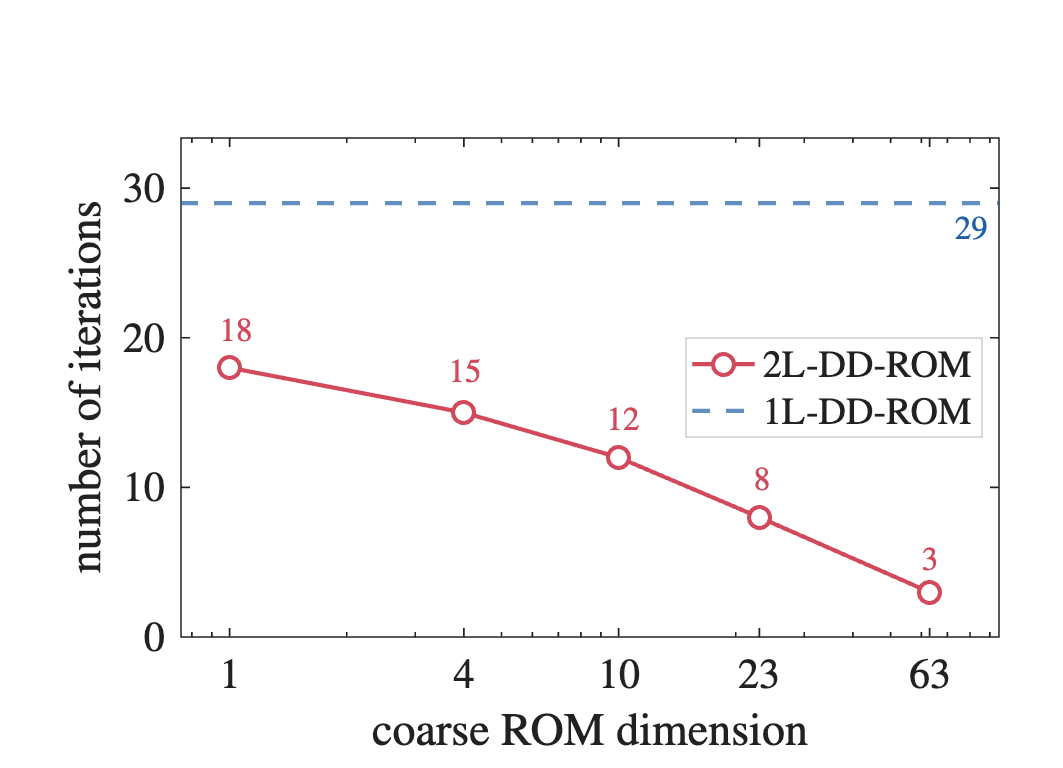}\hfill
    \includegraphics[width=0.5\linewidth]{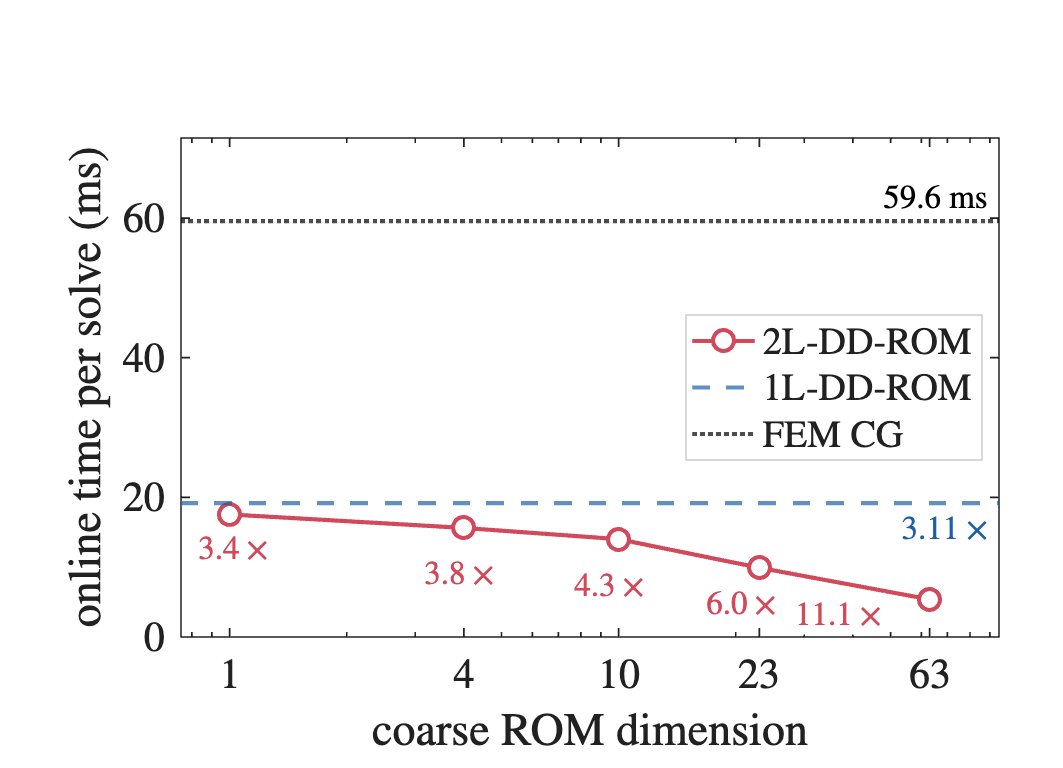}
    \caption{2D Poisson equation, $4\times4$ subdomains, $30$ test parameters, fixed $\varepsilon_F=10^{-3}$ ($r_F=584$): effect of the coarse ROM space.
    Left: DD-ROM number of iterations to reach $0.1\%$ error with respect to the FE solution versus the coarse ROM dimension $r_C$.
    Right: DD-ROM online time per solve versus $r_C$; the numbers next to the markers are the speedups with respect to FEM.
    The dashed lines show the 1L-DD-ROM results, and the dotted line shows the FEM results.}
    \label{fig:2d-sens-coarse}
\end{figure}

\paragraph{Effect of the coarse ROM space.}
As in 1D, we study how the dimension $r_C$ of the coarse ROM space affects the accuracy, the number of iterations, and the online time of the 2L-DD-ROM for the fixed fine ROM space tolerance $\varepsilon_F=10^{-3}$ ($r_F=584$).
We consider the coarse POD tolerances $\varepsilon_C=0.1,0.3,0.5,0.7,0.9$, which give $r_C=63,23,10,4,1$.
To obtain more robust statistics, in this study we use $30$ test parameters drawn uniformly at random, none of which belongs to the training set; the iteration counts and online times are averaged over these $30$ test parameters.
As a reference, FEM needs $176.7$ iterations on average and $59.6$\,ms per solve.
Figure~\ref{fig:2d-sens-coarse} shows the number of iterations (left) and the online time (right) for the 2L-DD-ROMs corresponding to the five coarse spaces, together with the 1L-DD-ROM.
The number of iterations for the 2L-DD-ROM decreases monotonically as the coarse space is enlarged: from $29$ for the 1L-DD-ROM to $18$ for $r_C=1$, $15$ for $r_C=4$, $12$ for $r_C=10$, $8$ for $r_C=23$, and $3$ for $r_C=63$.
The 2L-DD-ROM online time decreases accordingly, from $19.2$\,ms for the 1L-DD-ROM to $5.4$\,ms for $r_C=63$, and the 2L-DD-ROM speedup with respect to FEM increases from $3.1$ to $11.1$.
All methods stop at the same accuracy target $10^{-3}$, so the maximum relative $L^2$ errors over the $30$ test parameters are all at most $10^{-3}$ (between $9.53\times10^{-4}$ and $9.99\times10^{-4}$).

\begin{figure}[H]
    \centering
    \includegraphics[width=0.8\linewidth]{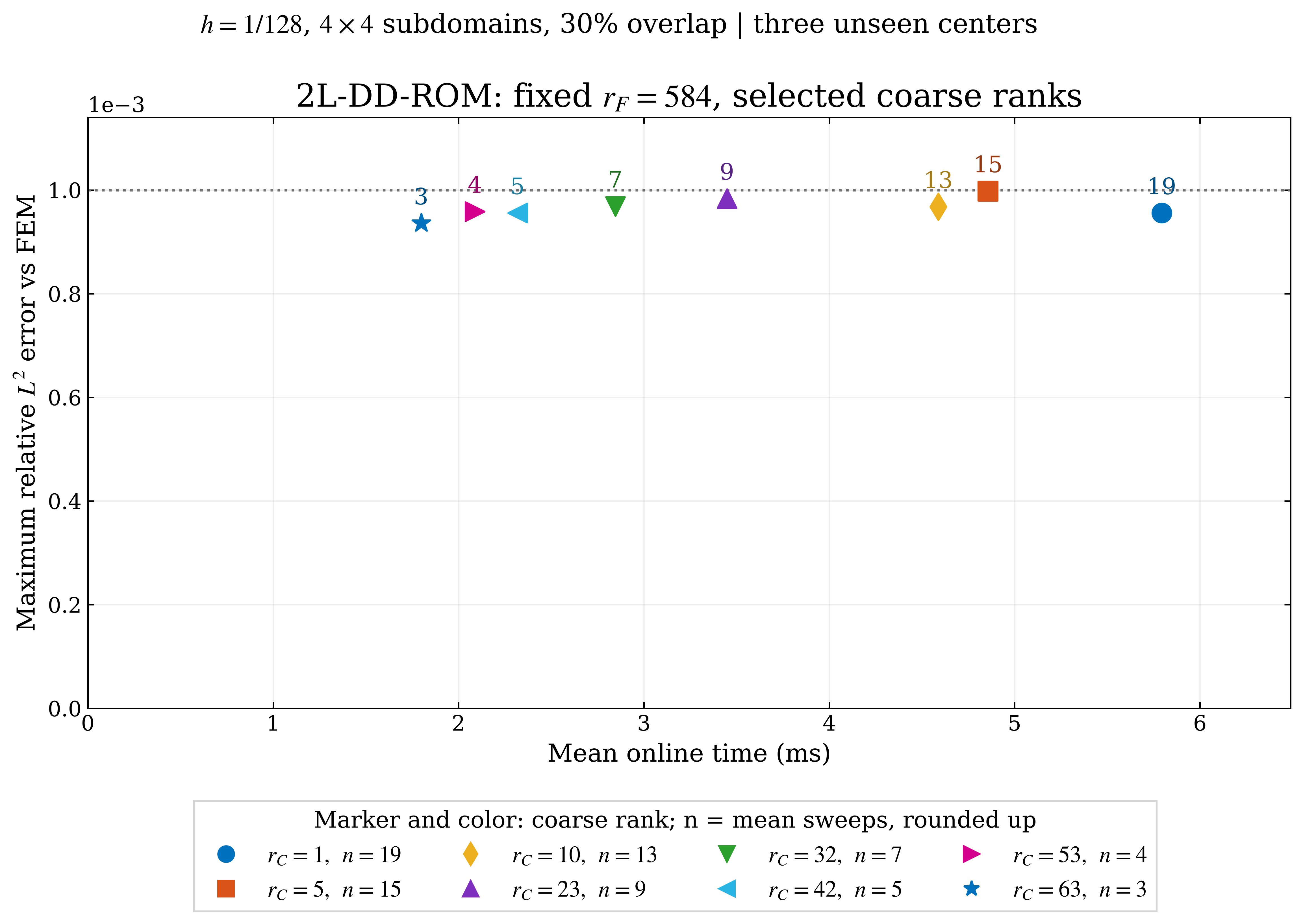}
    \caption{2D Poisson equation, $4\times4$ subdomains, fixed $\varepsilon_F=10^{-3}$ ($r_F=584$): 2L-DD-ROM maximum relative $L^2$ error with respect to the FE solution versus the 2L-DD-ROM online time for the coarse ROM dimensions $r_C=1,5,10,23,32,42,53,63$.
    The numbers next to the markers and $n$ in the legend are the numbers of iterations.
    The dotted line marks the accuracy target $10^{-3}$.}
    \label{fig:2d-pareto}
\end{figure}

To summarize the general behavior of the 2L-DD-ROM with respect to the coarse ROM space dimension, we include a Pareto plot in Figure~\ref{fig:2d-pareto}, which shows, for the fixed fine ROM space tolerance $\varepsilon_F=10^{-3}$ ($r_F=584$) and the coarse ROM dimensions $r_C=1,5,10,23,32,42,53,63$, the maximum 2L-DD-ROM relative $L^2$ error with respect to the FE solution over the $3$ test parameters versus the online time. %
Here, the online time is the median of $15$ repetitions, averaged over the $3$ test parameters.
As the coarse ROM space is enlarged, the 2L-DD-ROM number of iterations decreases from $19$ for $r_C=1$ to $3$ for $r_C=63$, and the online time decreases from $13.3$ to $5.3$\,ms.
All configurations reach the accuracy target, with maximum errors between $9.31\times10^{-4}$ and $9.94\times10^{-4}$.
This differs from 1D (Figure~\ref{fig:1d-gaussian-pareto}), where the error at the stopping iterate also decreases as the coarse ROM space is enlarged.
The Pareto plot in Figure~\ref{fig:2d-pareto} shows that, in 2D, as we increase the coarse ROM space dimension, the online time of the 2L-DD-ROM decreases, while its error stays just below the accuracy target.

\section{Conclusions}
    \label{sec:conclusions}

In this paper, we proposed a new domain decomposition ROM, the 2L-DD-ROM.
The novelty of the 2L-DD-ROM lies in in the two ROM spaces it is built on:
(i) a coarse (i.e., relatively low-dimensional) global ROM, in which the ROM basis functions are generally nonzero on the entire spatial domain; and 
(ii) a fine (i.e., relatively high-dimensional) local ROM, in which the ROM basis functions are generally nonzero only on the corresponding spatial subdomain.
The new 2L-DD-ROM leverages the coarse global ROM space to dramatically reduce the number of iterations (and, thus, the computational time) of a standard (i.e., one-level) domain decomposition ROM that solves the given PDE only in the fine local ROM space.
Specifically, the new 2L-DD-ROM uses the coarse global ROM space to provide a global correction to the standard domain decomposition ROM solution in the fine ROM space.
In our numerical investigation, we show that this global coarse ROM space correction has a dramatic effect on the number of iterations of the standard 1L-DD-ROM.
Specifically, we investigate the new 2L-DD-ROM in the numerical discretization of a simple elliptic PDE (i.e., the parametrized Poisson equation in 1D and 2D  with a moving Gaussian source) with %
a classical iterative solver (i.e., the Richardson iteration). 
Our numerical results show that, for a fixed accuracy level, the new 2L-DD-ROM takes orders-of-magnitude (e.g., $\cO(10^2)$ and even $\cO(10^3)$) fewer iterations to converge (and, thus, is significantly more efficient) than the standard one-level overlapping Schwarz DD-ROM, without %
degrading its numerical accuracy.

These first steps in the investigation of the new 2L-DD-ROM are very encouraging:
We have extended the classical two-level principle from standard FOMs to the realm of reduced order modeling, and have shown that, just as for FOMs, adding a coarse ROM space correction can %
tremendously reduce the computational cost of the standard domain decomposition ROM. 
There are, however, many research directions that should be investigated for a thorough assesment of the new 2L-DD-ROM.
Probably the first step should be the 2L-DD-ROM's testing in more challenging settings, e.g., for nonlinear problems.
For example, the new 2L-DD-ROM could be used to reduce the computational cost in domain decomposition ROMs for women's health applications %
\cite{snyder2023numerical,snyder2023data,snyder2025deep}.
Another interesting research direction %
is the study of the influence of the FOM dataset on the numerical results.
Indeed, the 2L-DD-ROM implementation presented in this paper uses data (i.e., FOM snapshots) generated by using the FEM on the global %
spatial domain.  
Specifically, both the coarse ROM and the fine ROM use the same FEM snapshots, which are generated on the given FE mesh (grid).
Thus, the new 2L-DD-ROM is a two-space method and, at the same time, a one-grid method.
This is advantageous in many practical situations, when the available data is often available only on one mesh.
That being said, if the given application allows the generation of data on two different FOM meshes (e.g., a coarse FOM mesh and a fine FOM mesh), then one could extend the 2L-DD-ROM to this setting by using the coarse mesh FOM data to build the coarse ROM space, and the fine mesh FOM data to build the fine ROM space.
This approach could reduce even further the 2L-DD-ROM's computational cost.

\section*{Acknowledgments}
This work is supported by the National Institutes of Health (NIH) Office of Research on Women’s Health (ORWH)/DPCPSI/Office of the NIH Director pursuant to Research Opportunity Announcement OTA-26-004, Computational Modeling of Hormone Homeostasis, under Award No. 1OT2OD042813-01. The views and conclusions contained in this document are those of the authors and should not be interpreted as representing official policies, either expressed or implied, of the NIH.

\newpage

\appendix

\section{High-dimensional POD representations and ROMs}
    \label{app:high-dim-roms}

In Table~\ref{tab:high-dim-roms}, we list several examples of important engineering and geophysical applications. 
The analysis and reconstruction of these flows can require tens and even hundreds of thousands of POD modes, and the ROMs used in these applications can require hundreds and even thousands of POD modes.

\begingroup

\small
\renewcommand{\arraystretch}{1.30}
\setlength{\tabcolsep}{3pt}
\setlength{\LTcapwidth}{\linewidth}
\setlength{\LTleft}{0pt}
\setlength{\LTright}{0pt}

\newlength{\romtablewidth}
\setlength{\romtablewidth}{%
    \dimexpr\linewidth-12\tabcolsep\relax}

\newcolumntype{L}[1]{%
    >{\raggedright\arraybackslash}p{#1}}
\newcolumntype{C}[1]{%
    >{\centering\arraybackslash}p{#1}}

\newcommand{\grp}[1]{%
    \addlinespace[6pt]
    \multicolumn{7}{@{}l}{\normalfont\bfseries #1}\\*
    \addlinespace[3pt]}

\begin{longtable}{
    @{}
    C{0.03\romtablewidth}
    L{0.15\romtablewidth}
    L{0.18\romtablewidth}
    C{0.09\romtablewidth}
    C{0.12\romtablewidth}
    L{0.28\romtablewidth}
    L{0.15\romtablewidth}
    @{}
}

\caption{Examples of high-dimensional POD representations
and %
ROMs for turbulent and convection-dominated
flows. %
POD: POD analysis or reconstruction;
ROM: projection-based ROM; %
TROM: nonintrusive tensorial ROM. %
For the TROM, $m$ denotes the number of snapshots per field
variable. Basis dimensions and truncation criteria are reported
according to the definitions in the respective studies.
TKE denotes turbulent kinetic energy.}
\label{tab:high-dim-roms}\\

\toprule
\textbf{\#} &
\textbf{Study} &
\textbf{Problem} &
\textbf{Type} &
\textbf{%
$\#$ Snapshots} &
\textbf{Basis dimension and truncation criterion} &
\textbf{Location} \\
\midrule
\endfirsthead

\multicolumn{7}{@{}l}{%
    \textit{Table~\thetable\ (continued)}}\\

\toprule
\textbf{\#} &
\textbf{Study} &
\textbf{Problem} &
\textbf{Type} &
\textbf{%
$\#$ Snapshots} &
\textbf{Basis dimension and truncation criterion} &
\textbf{Location} \\
\midrule
\endhead

\midrule
\multicolumn{7}{r@{}}{%
    \textit{Continued on next page}}\\
\endfoot

\bottomrule
\endlastfoot

\grp{Wind farms and atmospheric boundary layer}

1 &
VerHulst and Meneveau
\cite{verhulst2014large} &
Wind farm (LES) &
POD &
7200 &
430 modes for 80\% of the energy. &
\cite{ahmed2021closures}, Tab.~II
\\

\addlinespace[3pt]

2 &
Shah and Bou-Zeid
\cite{shah2014very} &
Neutral atmospheric boundary layer (LES) &
POD &
2500 &
About 500 modes for 80\% of the TKE. &
Tab.~1;
Sec.~6.1, Fig.~5
\\

\addlinespace[3pt]

3 &
Zhang and Stevens
\cite{zhang2019characterizing} &
Wind farms and neutral atmospheric
boundary layer (LES) &
POD &
5000 &
About 2000 modes for 80\% of the TKE
(neutral ABL); 2000 modes to reconstruct
the main features of the Reynolds stress. &
Sec.~3.2.1, Fig.~4(b);
Sec.~3.3, Fig.~13(a)
\\

\addlinespace[3pt]

4 &
Wang et al.\
\cite{wang2021effects} &
Wind turbine wake (LES),
seven sampling frequencies &
POD &
2572--\newline 17998 &
1738--7483 modes for 95\% of the TKE. &
Tabs.~1--2;
Sec.~3.3
\\

\grp{Jets}

5 &
Berger
\cite{berger2014effects} &
Subsonic jet with flow control,
Mach 0.6 (time-resolved PIV) &
POD &
-- &
5000 modes analyzed;
25 modes capture 41--52\% of the energy;
about 500--2000 modes for 90\%
(estimated from Fig.~6.48). &
Sec.~6.6;
Figs.~6.48--6.49
\\

\addlinespace[3pt]

6 &
R\"{o}nnberg and Duwig
\cite{ronnberg2021heat} &
Impinging jet heat transfer,
$Re=5000$ (LES) &
POD &
9000 &
1000 modes for about 80\%
of the heat-transfer fluctuations. &
Secs.~5--5.1;
Eq.~(14);
Fig.~9(a)
\\

\addlinespace[3pt]

7 &
Schlegel et al.\ \cite{schlegel2009reduced}
& Three-dimensional turbulent jet,
$Re=3600$ (LES)
& ROM
& 1000
& POD energy analysis with up to 1000 modes;
284 modes for 90\% of the TKE;
Galerkin ROM with 30 modes.
& Secs.~3.2, 6; Figs.~6--7 \\
\grp{Bluff bodies}

8 &
\"{O}sth et al.\
\cite{osth2014need} &
Ahmed body,
$Re_H=3\times10^5$ (LES) &
ROM &
$2\times1000$ &
500 modes for 60\% of the TKE;
ROMs with 10, 20, 50, and 100 modes. &
Secs.~3.1, 4.1, 4.3;
Figs.~4, 8
\\

\addlinespace[3pt]

9 &
Carlberg et al.\
\cite{carlberg2013gnat} &
Ahmed body,
$Re=4.29\times10^{6}$ (DES);
FOM: $1.7\times10^{7}$ unknowns &
ROM &
1252\newline (state) &
283 state modes for 99.99\% of the
normalized snapshot energy;
1514 residual and Jacobian basis modes
for 99.99\% of the normalized
residual snapshot energy. &
Secs.~6.2.1--6.2.2,
6.2.5
\\

\grp{Canonical and wall-bounded flows}

10 &
Tsai et al.\
\cite{tsai2023accelerating} &
3D lid-driven cavity,
$Re=10^{4}$;
minimal flow unit,
$Re=5000$ &
ROM &
4000 &
ROMs with 400 POD modes for both problems;
more than 400 modes needed to improve
the prediction of fluctuating velocity
energy in the minimal flow unit. &
Secs.~4.1.3--4.1.4;
Fig.~4.7
\\

\addlinespace[3pt]

11 &
Bauweraerts and Meyers
\cite{bauweraerts2020study} &
High-$Re$ pressure-driven boundary layer
(wall-modeled LES) &
POD &
8200 &
Estimated $2.4\times10^{5}|\Omega|/H^{3}$
modes for 90\% of the total TKE. %
&
Secs.~II, III~C, IV
\\

\addlinespace[3pt]

12 &
Smith et al.\
\cite{smith2005low} &
Turbulent plane Couette flow,
$Re=400$ (DNS) &
ROM &
$4\times4000$ &
POD--Galerkin ROM with 600 modes;
approximately 1000 modes eliminate
spurious near-relaminarization. &
Secs.~2.1, 3.1;
Fig.~8
\\

\addlinespace[3pt]

13 &
Juttijudata et al.\
\cite{juttijudata2005proper} &
Turbulent channel flow (LES) &
ROM &
-- &
POD- and PODS-based dynamical models
with approximately 3000--6000 coupled
complex ordinary differential equations. &
Secs.~1, 5--6;
Tab.~3
\\

\grp{Airfoil flows}

14 &
Carter et al.\
\cite{carter2021data} &
Stalled NACA 0012 airfoil,
$Re_c=75000$
(time-resolved PIV) &
POD &
9000 &
Data-driven flow reconstructions
using up to 500 POD modes. &
Secs.~2--3;
Conclusions
\\

\grp{Free-surface and multiphase flows}

15 &
Bin Mizan et al.\
\cite{mizan2026reduced} &
Visco-plastic (Herschel--Bulkley)
shallow flow; dam break,
four parameters &
TROM &
$134{,}200$ &
5589 global spatial modes for
99.9\% of the sum of singular values
($10^{4}$ spatial cells);
parameter-specific rank $\ell_\phi\leq66$. &
Secs.~2.2.3, 2.3.1,
3.1--3.2;
Eqs.~(34), (38)--(39)
\\

\addlinespace[3pt]

16 &
Duan et al.\
\cite{duan2023feasibility} &
Fluidized and spouted beds
(CFD--DEM) &
POD &
560,\newline
1400,\newline
$3\times500$ &
Up to 244, 439, and 1027 modes
for 90\% of the energy of particle
velocity fluctuations in Cases 1--3;
POD reconstructions with up to
1400 modes. &
Eq.~(10);
Tabs.~4--6;
Secs.~6.1--6.3
\\
\grp{Plasma turbulence}

17 & Makwana \cite{makwana2013damped}
& Gyrokinetic plasma microturbulence
& POD
& --
& 1000 POD modes analyzed for energy
partitioning and dissipation.
& Figs.~4.4, 4.6, 5.3 \\
\end{longtable}

\endgroup

\section{Offline phase: implementation details}
    \label{app:offline}

In this appendix, we describe in detail the %
eight main steps in the computational implementation of the offline phase of the 2L-DD-ROM, which were briefly outlined in Section~\ref{sec:offline}.
We also describe the interpolation and restriction operators.  
The 2L-DD-ROM's offline implementation is summarized in Algorithm~\ref{alg:offline}.

\paragraph{Step 1: Generate global snapshots.}
For the training parameters $\{\mu_m\}_{m=1}^{M}$, we solve the linear system~\eqref{eqn:linear-system}
\begin{equation}
    A_h\mathbf u_h(\mu_m)=\mathbf f_h(\mu_m),
    \qquad m=1,\ldots,M,
\end{equation}
and assemble the snapshot matrix 
\begin{equation}
    S=
    [\mathbf u_h(\mu_1),\ldots,\mathbf u_h(\mu_M)]
    \in\mathbb R^{N_h\times M}.
    \label{eqn:snapshot-matrix}
\end{equation}

\paragraph{Step 2: Construct the coarse ROM basis.}
We use the snapshot matrix $S$ in \eqref{eqn:snapshot-matrix} to compute the %
POD basis \cite{volkwein2013proper} for the coarse ROM space.
The columns of $C_C$ contain the FE coefficient vectors of the coarse ROM basis functions:  

\begin{equation}
    C_C=\operatorname{POD}(S)
    \in\mathbb R^{N_h\times r_C}.
\end{equation}

\paragraph{Step 3: Construct the local ROM bases.}
For each subdomain $\Omega_i, i=1,\ldots,N_s$, we define the local snapshot matrix, $S_i$, and the local FE stiffness matrix, $A_{h,i}$, 
\begin{equation}
    S_i=D_iS\in\mathbb R^{N_i\times M},
    \qquad
    A_{h,i}=D_iA_hD_i^\top
    \in\mathbb R^{N_i\times N_i},
    \label{eqn:local-snapshot-matrix}
\end{equation}
where $N_i$ is the number of interior mesh nodes of $\Omega_i$, $D_i\in\mathbb R^{N_i\times N_h}$ is the FE restriction matrix of subdomain $\Omega_i$, and $D_i^\top$ is the matrix of the FE extension (interpolation) by zero. %
{\it We note that the local snapshots are just restrictions of the global solution snapshots; no additional local training solves are performed.}
To explicitly define $D_i$, we first let $\mathcal N_i=\{j_1,\ldots,j_{N_i}\}$ be the global indices of the interior FEM nodes that lie strictly inside $\Omega_i$ (nodes on the artificial boundary $\partial\Omega_i\setminus\partial\Omega$ are not included).
Then, $D_i$ is defined as follows: 
\begin{equation}
    (D_i)_{kj}=
    \begin{cases}
        1, & j=j_k,\\
        0, & \text{otherwise},
    \end{cases}
    \qquad k=1,\ldots,N_i,\quad j=1,\ldots,N_h.
\end{equation}
Thus, given a vector $\mathbf v\in\mathbb R^{N_h}$, $D_i\mathbf v$ keeps the nodal values of $\mathbf v$ %
at the nodes of $\Omega_i$.
Its transpose $D_i^\top\in\mathbb R^{N_h\times N_i}$ is the corresponding FE %
extension (interpolation) matrix: $D_i^\top\mathbf v_i$ places the local nodal values $\mathbf v_i\in\mathbb R^{N_i}$ at the interior nodes of $\Omega_i$ and sets all other nodal values to zero, i.e., it extends a local FE function by zero to $\Omega$.
The matrices $D_i$ and $D_i^\top$ are the restriction and interpolation matrices $R_i$ and $R_i^\top$ of \cite[Chapter 1]{smith2004domain}, and they satisfy
\begin{equation}
    D_iD_i^\top=I_{N_i},
    \qquad
    D_i^\top D_i=\operatorname{diag}(\mathbf 1_{\mathcal N_i}),
\end{equation}
where $\mathbf 1_{\mathcal N_i}\in\mathbb R^{N_h}$ is the indicator vector of $\mathcal N_i$.
Consequently, $S_i$ contains the restrictions of the global snapshots to $\Omega_i$, and $A_{h,i}$ is the FE local stiffness matrix on $\Omega_i$ %
when homogeneous Dirichlet conditions are used on the artificial boundary.

Next, %
we use the local snapshot matrix $S_i$ in \eqref{eqn:local-snapshot-matrix} to compute the POD basis \cite{volkwein2013proper} for the local fine ROM space.
The columns of $C_{F,i}$ contain the FE coefficient vectors of the local fine ROM basis functions: 
\begin{equation}
    C_{F,i}=\operatorname{POD}(S_i)
    \in\mathbb R^{N_i\times r_i}, 
\end{equation}
where the columns of $C_{F,i}$ contain the FE coefficient vectors of the fine ROM basis functions corresponding to the local subdomain, $\Omega_i$. 
For each local POD construction, we choose the smallest rank $r$ satisfying
\begin{equation}
    \left(
    \frac{\sum_{k>r}\sigma_k^2}
         {\sum_k\sigma_k^2}
    \right)^{1/2}
    \leq \varepsilon,
    \label{eqn:pod-tolerance}
\end{equation}
where $\sigma_k$ are the singular values of the corresponding snapshot matrices, and $\varepsilon$ is chosen as follows: 
$\varepsilon = \varepsilon_C$ for the coarse ROM basis, and $\varepsilon = \varepsilon_{F}$ for each of the local ROM bases. 

\paragraph{Step 4: Extend the local bases and assemble the fine ROM basis.}
We choose vectors of nonnegative nodal partition-of-unity weights, $\boldsymbol\chi_i$, supported on their corresponding subdomains and tapering to zero at artificial boundaries, such that
\begin{equation}
    \sum_{i=1}^{N_s}\boldsymbol\chi_i=\mathbf1.
\end{equation}
Such partition-of-unity weights are standard in domain decomposition methods (see, e.g., \cite{dolean2015introduction,dolean2024multilevel}).
In 1D, $\boldsymbol\chi_i$ is the normalized tent function of $\Omega_i$ evaluated at the nodes; in 2D, it is the product of the 1D weights in $x$ and $y$.
We define
\begin{equation}
    E_i=\operatorname{diag}(\boldsymbol\chi_i)\,D_i^\top
    \in\mathbb R^{N_h\times N_i},
\end{equation}
where $N_h$ is the number of FE degrees of freedom (i.e., the number of interior mesh nodes of $\Omega$), and $N_i$ is the number of interior mesh nodes of $\Omega_i$ (see Step~3).
The matrix $E_i$ is a weighted extension: for a local vector $\mathbf v_i\in\mathbb R^{N_i}$, $D_i^\top\mathbf v_i$ extends it by zero to $\Omega$, and $\operatorname{diag}(\boldsymbol\chi_i)$ then multiplies each nodal value by the weight $\boldsymbol\chi_i$.
Hence, $E_i\mathbf v_i$ is supported in $\Omega_i$, decreases smoothly to zero at the artificial boundary of $\Omega_i$, and blends with the neighboring subdomains in the overlaps.
Since $\sum_i\boldsymbol\chi_i=\mathbf 1$, the local pieces recombine exactly: $\sum_{i=1}^{N_s}E_iD_i\mathbf v=\mathbf v$ for all $\mathbf v\in\mathbb R^{N_h}$.
Next, we assemble
\begin{equation}
    C_F=[E_1C_{F,1},\ldots,E_{N_s}C_{F,N_s}]
    \in\mathbb R^{N_h\times r_F},
    \qquad
    r_F=\sum_{i=1}^{N_s}r_i .
\end{equation}
The columns of $E_iC_{F,i}$ are the vectors of FE coefficients of the fine ROM basis functions $\varphi_j^F$ associated with subdomain $\Omega_i$.
We note that the weighting is applied after the local POD (i.e., the POD in Step~3) is computed from the unweighted local snapshots $S_i=D_iS$, and only the resulting local POD basis, $C_{F,i}$, is multiplied by the weights $\boldsymbol\chi_i$ through $E_i$.

\paragraph{Step 5: Assemble the fine and local ROM operators.}
We assemble the global fine ROM stiffness matrix, the local fine ROM stiffness matrices corresponding to each subdomain, and the global fine ROM load vector.
Specifically, we compute the global fine ROM stiffness matrix as follows: 
\begin{equation}
    A_F=C_F^\top A_hC_F
    \in\mathbb R^{r_F\times r_F}.
\end{equation}
To compute the local fine ROM stiffness matrices corresponding to each subdomain, we first let $P_i\in\mathbb R^{r_i\times r_F}$ extract from the fine coefficient vector $\mathbf u_F\in\mathbb R^{r_F}$ the $r_i$ coefficients that multiply the columns $E_iC_{F,i}$ of $C_F$; $P_i^\top$ puts them back (with zeros elsewhere).
Then, we assemble
\begin{equation}
    A_i=P_iA_FP_i^\top=(E_iC_{F,i})^\top A_h(E_iC_{F,i})
    \in\mathbb R^{r_i\times r_i}.
    \label{eqn:local-stiffness-matrix}
\end{equation}
The matrices $A_i$ are the local ROM stiffness matrices, i.e., the diagonal blocks of $A_F$ associated with the subdomains $\Omega_i$.
They are symmetric positive definite, and are the matrices used in the local corrections of the Schwarz sweep (Step~2 of the online phase in Algorithm~\ref{alg:2l-dd-rom}).

For the assembly of the global fine ROM forcing term vector, we store
 \begin{equation}
     \mathbf f_F(\mu)=C_F^\top\mathbf f_h(\mu).
 \end{equation}

\paragraph{Step 6: Construct the interpolation transfer matrix.}
In~\eqref{eqn:interpolation-operator-definition-1b}, we defined 
the interpolation operator, $\mathcal{I}$, as the $L^2$ projection of the coarse ROM space, $X^C$, onto the fine ROM space, $X^F$.
This is a natural choice.
Of course, other choices could be investigated.
Furthermore, we note that, technically speaking, $\mathcal{I}$ is not an interpolation operator (since it is a projection); instead, it is an ``interpolationlike'' operator (see \cite[Section 2.8.2]{smith2004domain}).
For simplicity, however, in what follows, we will call $\mathcal{I}$ an interpolation operator.

Following \cite[bottom of page 63]{smith2004domain}, we define the {\it interpolation matrix} $R\in\mathbb R^{r_C\times r_F}$ by
\begin{equation}
    \mathcal{I}(\varphi_k^C)
    := \sum_{j=1}^{r_F} R_{k j} \, \varphi_j^F,
    \qquad k=1,\ldots,r_C,
    \label{eqn:matrix-R-definition}
\end{equation}
where $\varphi_k^C$ are the basis functions of the coarse ROM space defined in~\eqref{eqn:coarse-rom-basis}, and $\varphi_j^F$ are the basis functions of the fine ROM space defined in~\eqref{eqn:fine-rom-basis}.
That is, row $k$ of $R$ contains the fine ROM coefficients of $\mathcal I\varphi_k^C$.
As explained in \cite[top of page 64]{smith2004domain}, this definition implies that
\begin{equation}
    \mathbf u_F
    = R^{\top} \, \mathbf u_C,
    \label{eqn:matrix-R-transpose}
\end{equation}
where $\mathbf u_C$ is the vector of ROM coefficients of $u_C\in X^C$, and $\mathbf u_F$ is the vector of fine ROM coefficients of $\mathcal I u_C$.
Indeed, take any coarse function $u_C=\sum_{k=1}^{r_C}(\mathbf u_C)_k\,\varphi_k^C$ and apply $\mathcal I$.
Using \eqref{eqn:matrix-R-definition}, we obtain
\begin{equation}
    \mathcal Iu_C
    =\sum_{k=1}^{r_C}(\mathbf u_C)_k\,\mathcal I\varphi_k^C
    =\sum_{k=1}^{r_C}(\mathbf u_C)_k\sum_{j=1}^{r_F}R_{kj}\,\varphi_j^F
    =\sum_{j=1}^{r_F}\Bigl(\sum_{k=1}^{r_C}R_{kj}(\mathbf u_C)_k\Bigr)\varphi_j^F .
\end{equation}
The term in parentheses is $\sum_{k=1}^{r_C}R_{kj}(\mathbf u_C)_k=(R^\top\mathbf u_C)_j$, which proves \eqref{eqn:matrix-R-transpose}.
Thus, $R^\top$ interpolates the ROM coefficients from the coarse space to the fine space.
Below, we will see that this has a critical consequence:
It allows us to prove that the coarse space correction is the projection of the error onto the coarse space.
This, in turn, %
could be used to prove that the 2L-DD-ROM algorithm converges (see \cite[Chapter 5]{smith2004domain}).

To compute $R$, we take $u_C=\varphi_k^C$ and $v_F=\varphi_i^F$ in \eqref{eqn:interpolation-operator-definition-2b} and use \eqref{eqn:matrix-R-definition}:
\begin{equation}
\ip{
\varphi_k^C-\sum_{j=1}^{r_F}R_{kj}\varphi_j^F
}{
\varphi_i^F
}
=0,
\qquad
i=1,\ldots,r_F,\quad k=1,\ldots,r_C,
\end{equation}
or, equivalently,
\begin{equation}
\sum_{j=1}^{r_F}
\ip{\varphi_j^F}{\varphi_i^F}R_{kj}
=
\ip{\varphi_k^C}{\varphi_i^F},
\qquad
i=1,\ldots,r_F,\quad k=1,\ldots,r_C.
\label{eqn:transfer-entries}
\end{equation}
Let $M_h$ denote the mass matrix of the underlying FE basis $\{\psi_i\}$:
\begin{equation}
(M_h)_{ij}=\ip{\psi_j}{\psi_i}.
\end{equation}
The entries on the left-hand side of \eqref{eqn:transfer-entries} are
\begin{equation}
\ip{\varphi_j^F}{\varphi_i^F}
=\bigl(C_F[:,i]\bigr)^\top M_h\,C_F[:,j]
=\bigl(C_F^\top M_hC_F\bigr)_{ij},
\end{equation}
and the entries on the right-hand side of \eqref{eqn:transfer-entries} are
\begin{equation}
\ip{\varphi_k^C}{\varphi_i^F}
=\bigl(C_F[:,i]\bigr)^\top M_h\,C_C[:,k]
=\bigl(C_F^\top M_hC_C\bigr)_{ik}.
\end{equation}
Hence, %
in matrix form, \eqref{eqn:transfer-entries} can be written as  
\begin{equation}
(C_F^\top M_hC_F)\,R^\top=C_F^\top M_hC_C,
\label{eq:transfer-matrix-system}
\end{equation}
and, therefore,
\begin{equation}
R^\top
= (C_F^\top M_hC_F)^{-1}C_F^\top M_h C_C
\in\mathbb R^{r_F\times r_C}.
\end{equation}

\paragraph{Step 7: Assemble the coarse matrix and prepare the solvers.}
The coarse ROM stiffness matrix is defined as 
\begin{equation}
    \bigl( \widetilde{A}_C \bigr)_{i j}
    = a \bigl( \varphi^C_j , \varphi^C_i \bigr),
    \label{eqn:restriction-operator-2b}
\end{equation}
where $a(\cdot,\cdot)$ is the bilinear form associated with the given elliptic problem (i.e., the Poisson equation in our case).
We compute the coarse ROM stiffness matrix as follows: 
\begin{equation}
    \widetilde A_C=C_C^\top A_hC_C
    \in\mathbb R^{r_C\times r_C}. 
    \label{eqn:restriction-operator-2}
\end{equation}
We store the factorizations of $\widetilde A_C$ in \eqref{eqn:restriction-operator-2} and of the local matrices $A_i$ in \eqref{eqn:local-stiffness-matrix}.
The coarse correction matrix in Step 1 of Algorithm~\ref{alg:2l-dd-rom} (i.e., in \eqref{eqn:alg-2l-dd-rom-1}) is
\begin{equation}
    B_C
    := R^\top\widetilde A_C^{-1}R
    \in\mathbb R^{r_F\times r_F}.
    \label{eqn:coarse-space-correction-1}
\end{equation}
We note that the action of \eqref{eqn:coarse-space-correction-1} is evaluated through a coarse solve, without forming $B_C$ explicitly.
The choice of the coarse ROM space correction in \eqref{eqn:coarse-space-correction-1} is justified below, %
at the end of the presentation of Step 8.

\paragraph{Step 8: Assemble the restriction %
and coarse space correction matrices.}

\medskip 
\noindent{\it Matrix representation of the restriction operator.}
We derive the matrix representation of $\mathcal R$ (which was defined in \eqref{eqn:restriction-operator-definition-2a}) and of $\mathcal I\mathcal R$ in the fine ROM basis.
(We note that $\mathcal{I}$ is needed since all the calculations have to be interpolated onto the fine ROM space; see Algorithm~\ref{alg:2l-dd-rom}.)
Let $u_F=\sum_{l=1}^{r_F}(\mathbf u_F)_l\,\varphi_l^F$ and write the unknown coarse function as $\mathcal Ru_F=\sum_{m=1}^{r_C}c_m\,\varphi_m^C$, with $\mathbf c=(c_1,\ldots,c_{r_C})^\top$.
We take $v_C=\varphi_k^C$, $k=1,\ldots,r_C$, in \eqref{eqn:restriction-operator-definition-2a} and use $(\widetilde A_C)_{km}=a(\varphi_m^C,\varphi_k^C)$ and $(A_F)_{jl}=a(\varphi_l^F,\varphi_j^F)$.
By the linearity of $a(\cdot,\cdot)$, the left-hand side of \eqref{eqn:restriction-operator-definition-2a} is
\begin{equation}
    a\Bigl(\sum_{m=1}^{r_C}c_m\varphi_m^C,\ \varphi_k^C\Bigr)
    =\sum_{m=1}^{r_C}a(\varphi_m^C,\varphi_k^C)\,c_m
    =\sum_{m=1}^{r_C}(\widetilde A_C)_{km}\,c_m
    =(\widetilde A_C\,\mathbf c)_k .
    \label{eqn:impl-restriction-lhs}
\end{equation}
For the right-hand side, we use \eqref{eqn:matrix-R-definition}, i.e., $\mathcal I\varphi_k^C=\sum_{j=1}^{r_F}R_{kj}\varphi_j^F$:
\begin{equation}
\begin{aligned}
    a\Bigl(\sum_{l=1}^{r_F}(\mathbf u_F)_l\varphi_l^F,\ \sum_{j=1}^{r_F}R_{kj}\varphi_j^F\Bigr)
    &=\sum_{j=1}^{r_F}R_{kj}\sum_{l=1}^{r_F}(A_F)_{jl}(\mathbf u_F)_l \\
    &=\sum_{j=1}^{r_F}R_{kj}\,(A_F\mathbf u_F)_j
    =(R\,A_F\mathbf u_F)_k .
\end{aligned}
    \label{eqn:impl-restriction-rhs}
\end{equation}
Since \eqref{eqn:impl-restriction-lhs} and \eqref{eqn:impl-restriction-rhs} are equal for every $k=1,\ldots,r_C$,
\begin{equation}
    \widetilde A_C\,\mathbf c=RA_F\,\mathbf u_F ,
    \qquad\text{i.e.,}\qquad
    \mathbf c=\widetilde A_C^{-1}RA_F\,\mathbf u_F .
    \label{eqn:impl-restriction-matrix}
\end{equation}
Thus, to restrict a fine ROM function to the coarse ROM space, its coefficient vector is multiplied by $A_F$, then by $R$, and then by %
$\widetilde A_C^{-1}$. 
This shows that the matrix representation of $\mathcal R$ is $\widetilde A_C^{-1}RA_F$.
Applying $\mathcal I$, i.e., multiplying by $R^\top$ (see \eqref{eqn:matrix-R-transpose}), the fine ROM coefficient vector of $\mathcal I\mathcal R u_F$ is
\begin{equation}
    R^{\top} \, \widetilde{A}_C^{-1} \, R \, A_F \, \mathbf u_F
    = B_C A_F \, \mathbf u_F
    \qquad
    \forall \, u_F \in X^F.
    \label{eqn:restriction-operator-1}
\end{equation}

We note that the matrix $R$ %
is not the matrix representation of $\mathcal R$: $R$ acts on coefficient vectors and restricts fine residuals to the coarse space (see \eqref{eqn:alg-2l-dd-rom-1}), whereas the matrix representation of the operator $\mathcal R$ is $\widetilde A_C^{-1}RA_F$.

\medskip 
\noindent{\it Coarse space correction.}
We emphasize that the definition of $B_C$ in \eqref{eqn:coarse-space-correction-1} is not arbitrary:
It ensures that the coarse space correction is $\mathcal I\mathcal R$ applied to the error. To see this,
let $\mathbf u_F^\ast$ be the fine ROM solution, $A_F\mathbf u_F^\ast=\mathbf f_F$, and let $\mathbf e^n=\mathbf u_F^\ast-\mathbf u_F^n$ be the current error.
The residual satisfies $\mathbf f_F-A_F\mathbf u_F^n=A_F\mathbf e^n$.
Therefore, by \eqref{eqn:restriction-operator-1},
\begin{equation}
    B_C \, \underbrace{\bigl(\mathbf f_F - A_F \, \mathbf u_F^{n} \bigr)}_{\text{residual}}
    = B_CA_F\,\mathbf e^n
    = \mathcal{I} \mathcal{R} \underbrace{\mathbf e^n}_{\text{error}},
    \label{eqn:coarse-space-correction-2}
\end{equation}
where, with a slight abuse of notation, $\mathcal I\mathcal R\,\mathbf e^n$ denotes the coefficient vector of $\mathcal I\mathcal R$ applied to the fine ROM function with coefficients $\mathbf e^n$.
Thus, \eqref{eqn:coarse-space-correction-2} shows that the coarse space correction applied to the fine space residual in Step 1 of Algorithm~\ref{alg:2l-dd-rom} is the projection(like) of the error onto the coarse space (which is then interpolated to the fine space): the coarse step solves the error equation $A_F\mathbf e^n=\mathbf f_F-A_F\mathbf u_F^n$ approximately in the coarse space and interpolates the result back to the fine space.
This fact has an {\it important theoretical consequence}:
It %
could allow 
one to {\it prove the convergence of the new 2L-DD-ROM algorithm} (see \cite[Chapter 5]{smith2004domain}).

We note that, if the coarse and fine ROM spaces were nested (i.e., $X^C\subseteq X^F$), we would have $\widetilde A_C=RA_FR^\top$, and $\mathcal I\mathcal R$ would be the $a$-orthogonal projection onto $X^C$ \cite[Section 2.8.1]{smith2004domain}.
However, our spaces are non-nested (see Section~\ref{sec:2l-dd-rom-spaces}), so in general $\widetilde A_C\neq RA_FR^\top$, and $\mathcal I\mathcal R$ is only a ``projectionlike'' operator \cite[Section 2.8.2]{smith2004domain}.

We also note that the construction above corresponds to Method~1 in \cite[Section 2.8.2]{smith2004domain}.
In Method~2, the coarse matrix $\widetilde A_C$ is replaced by $RA_FR^\top$, which makes the coarse correction an exact projection onto $\mathcal I(X^C)$.
Both methods use the same matrices $R$ and $R^\top$.
In our numerical tests, the two choices gave identical iteration counts.

The offline phase of the new 2L-DD-ROM is summarized in Algorithm~\ref{alg:offline}.

\begin{algorithm}[H]
\caption{Offline phase of the 2L-DD-ROM}
\label{alg:offline}
\renewcommand{\algorithmicrequire}{\textbf{Input:}}
\renewcommand{\algorithmicensure}{\textbf{Output:}}
\begin{algorithmic}[1]
\Require $A_h,M_h$; training parameters $\{\mu_m\}_{m=1}^{M}$; $D_i,E_i$; POD tolerances $\varepsilon_C,\varepsilon_{F}$.
\For{$m=1,\ldots,M$}
  \State Solve $A_h\mathbf u_h(\mu_m)=\mathbf f_h(\mu_m)$.
\EndFor
\State Assemble $S=[\mathbf u_h(\mu_1),\ldots,\mathbf u_h(\mu_{M})]$.
\State Compute $C_C=\operatorname{POD}(S)\in\mathbb R^{N_h\times r_C}$.
\For{$i=1,\ldots,N_s$}
  \State Set $S_i=D_iS$ and $A_{h,i}=D_iA_hD_i^\top$.
  \State Compute $C_{F,i}=\operatorname{POD}(S_i)\in\mathbb R^{N_i\times r_i}$.
  \State Extend and weight: $E_iC_{F,i}$.
\EndFor
\State Assemble $C_F=[E_1C_{F,1},\ldots,E_{N_s}C_{F,N_s}]$, $r_F=\sum_i r_i$.
\State Assemble $A_F=C_F^\top A_hC_F$ and $M_F=C_F^\top M_hC_F$.
\State Define $P_i\in\mathbb R^{r_i\times r_F}$ to extract the coefficient block of $E_iC_{F,i}$.
\State Assemble $A_i=P_iA_FP_i^\top=(E_iC_{F,i})^\top A_h(E_iC_{F,i})$ for every $i$.
\State Solve $M_F R^\top=C_F^\top M_hC_C$ for $R^\top\in\mathbb R^{r_F\times r_C}$.
\State Assemble $\widetilde A_C=C_C^\top A_hC_C$.
\State Store Cholesky factorizations of $\widetilde A_C$ and every $A_i$.
\Ensure $C_F,A_F,R,\{P_i\}$ and the stored coarse and local factorizations.
\end{algorithmic}
\end{algorithm}

\section{Online phase: implementation details}
    \label{app:online}

In this appendix, we describe %
the computational implementation of the online phase of the 2L-DD-ROM, which was briefly outlined in Section~\ref{sec:online}.
The 2L-DD-ROM's online implementation is summarized in Algorithm~\ref{alg:online}.

In the online phase of the 2L-DD-ROM, for a new parameter $\mu$, we first evaluate the forcing term 
\begin{equation}
    \mathbf f_F(\mu)
    =C_F^\top\mathbf f_h(\mu)
    \in\mathbb R^{r_F}.
\end{equation}
Next, we initialize the iterative scheme \eqref{eqn:richardson-2}:
\begin{equation}
    \mathbf u_F^0=\mathbf0\in\mathbb R^{r_F}.
\end{equation}
The iterative process continues by repeating the following steps for $n=0,1,\ldots$ until convergence.
Specifically, at each iteration, we perform the following three steps:

\paragraph{Step 1: Coarse space correction %
}
We solve
\begin{equation}
    \widetilde A_C\boldsymbol\delta_C^n
    =
    R(\mathbf f_F-A_F\mathbf u_F^n),
    \qquad
    \boldsymbol\delta_C^n\in\mathbb R^{r_C},
    \label{eqn:offline-1}
\end{equation}
and update
\begin{equation}
    \mathbf u_F^{n+1/2}
    =\mathbf u_F^n+R^\top\boldsymbol\delta_C^n.
    \label{eqn:offline-2}
\end{equation}
We note that equations \eqref{eqn:offline-1} and \eqref{eqn:offline-2} can be written as 
\begin{equation}
    \mathbf u_F^{n+1/2}
    =
    \mathbf u_F^n+
    B_C(\mathbf f_F-A_F\mathbf u_F^n), 
    \label{eqn:offline-3}
\end{equation}
which is Step 1 of the 2L-DD-ROM in Algorithm \ref{alg:2l-dd-rom}.

We also note that the 1L-DD-ROM (which we %
used in the numerical investigation in Section~\ref{sec:numerical-results} for comparison purposes) can be thought of as a variant of the 2L-DD-ROM in which we omit the coarse space correction (i.e., Step 1 in Algorithm \ref{alg:2l-dd-rom}).
Thus, the 1L-DD-ROM can be implemented by simply using the %
2L-DD-ROM %
algorithm in which we set
\begin{equation}
    \mathbf u_F^{n+1/2}=\mathbf u_F^n.
\end{equation}

\paragraph{Step 2: Full multiplicative local Schwarz sweep.}
We set
\begin{equation}
    \mathbf u_F^{n,0}=\mathbf u_F^{n+1/2}.
\end{equation}
For $i=1,\ldots,N_s$, we sequentially solve
\begin{equation}
    A_i\boldsymbol\delta_i^n
    =
    P_i(\mathbf f_F-A_F\mathbf u_F^{n,i-1}),
    \qquad
    \boldsymbol\delta_i^n\in\mathbb R^{r_i},
\end{equation}
and update
\begin{equation}
    \mathbf u_F^{n,i}
    =
    \mathbf u_F^{n,i-1}+P_i^\top\boldsymbol\delta_i^n.
\end{equation}
After the full sweep, we set
\begin{equation}
    \mathbf u_F^{n+1}=\mathbf u_F^{n,N_s}.
\end{equation}
We note that each local residual uses the most recently updated vector.
We also note that this sequential sweep defines the fine correction represented by $B_F$ in Step 2 of Algorithm~\ref{alg:2l-dd-rom}:
\begin{equation}
    \mathbf u_F^{n+1}
    =
    \mathbf u_F^{n+1/2}
    +B_F(\mathbf f_F-A_F\mathbf u_F^{n+1/2}).
\end{equation}

\paragraph{Step 3: %
Use stopping criterion to check convergence.}
We stop the iterative process when the current iteration satisfies the %
criterion 
\begin{equation}
    \eta(\mathbf{u}_F^{n+1}) = \frac{
    \|\mathbf f_F-A_F\mathbf u_F^{n+1}\|_2
    }{
    \max(\|\mathbf f_F\|_2,\epsilon_{\mathrm{tiny}})
    }
    \leq\varepsilon_{\mathrm{it}},
\end{equation}
or when the maximum iteration count is reached.

\medskip
Finally, we reconstruct the FEM coefficient vector %
\begin{equation}
    \mathbf u_{h,\mathrm{ROM}}(\mu)
    =C_F\mathbf u_F^{n+1}
    \in\mathbb R^{N_h}.
\end{equation}

The online phase of the new 2L-DD-ROM (as well as the standard 1L-DD-ROM) is summarized in Algorithm~\ref{alg:online}.

\begin{algorithm}[H]
\caption{Online phase of the 2L-DD-ROM and 1L-DD-ROM}
\label{alg:online}
\renewcommand{\algorithmicrequire}{\textbf{Input:}}
\renewcommand{\algorithmicensure}{\textbf{Output:}}
\begin{algorithmic}[1]
\Require Offline data; new parameter $\mu$; stopping metric $\eta$ and tolerance $\varepsilon_{\mathrm{it}}$; 
maximum number of iterations $n_{\max}$; choice of 1L or 2L.
\State Assemble $\mathbf f_F=C_F^\top\mathbf f_h(\mu)$; 
\State Initialize $\mathbf u_F^0=\mathbf 0\in\mathbb R^{r_F}$ and $n=0$.
\While{$\eta(\mathbf u_F^n)>\varepsilon$ \textbf{and} $n<n_{\max}$}
  \If{2L is selected}
    \State Compute $\mathbf r^n=\mathbf f_F-A_F\mathbf u_F^n$.
    \State Solve $\widetilde A_C\boldsymbol\delta_C^n=R\,\mathbf r^n$ using the stored factorization.
    \State Set $\mathbf u_F^{n+1/2}=\mathbf u_F^n+R^\top\boldsymbol\delta_C^n$.
  \Else
    \State Set $\mathbf u_F^{n+1/2}=\mathbf u_F^n$.
  \EndIf
  \State Set $\mathbf u_F^{n,0}=\mathbf u_F^{n+1/2}$.
  \For{$i=1,\ldots,N_s$ \textbf{sequentially}}
    \State Compute $\mathbf r_i=P_i(\mathbf f_F-A_F\mathbf u_F^{n,i-1})$ using the latest iterate.
    \State Solve $A_i\boldsymbol\delta_i^n=\mathbf r_i$ using the stored factorization.
    \State Update $\mathbf u_F^{n,i}=\mathbf u_F^{n,i-1}+P_i^\top\boldsymbol\delta_i^n$.
  \EndFor
  \State Set $\mathbf u_F^{n+1}=\mathbf u_F^{n,N_s}$; increment $n\gets n+1$; evaluate $\eta(\mathbf u_F^n)$.
\EndWhile
\Ensure Final coefficient $\mathbf{u}_{F}^{n}$, final solution $\mathbf u_{h,\rm ROM}$, complete sweep count $n$, and final metric $\eta(\mathbf{u}_{F}^{n})$
\end{algorithmic}
\end{algorithm}

\section{Verification: convergence with respect to the mesh size}
    \label{app:verification}

To verify the implementation, we compute the errors of the FE solution and of the DD-ROMs with respect to an FE reference solution, $u_{\mathrm{ref}}$, on a much finer nested mesh, of mesh size $h_{\mathrm{ref}}$.
Writing $u_{h}$ for the FE function on the mesh $h$ (FE solution or DD-ROM approximation), we define the relative error
\begin{equation}
    e=\frac{\|u_{h}-u_{\mathrm{ref}}\|_{L^2(\Omega)}}{\|u_{\mathrm{ref}}\|_{L^2(\Omega)}},
    \label{eq:gaussian-errors}
\end{equation}
where $u_h$ is evaluated on the reference mesh (exactly, since the meshes are nested and the finite elements are piecewise linear).
The DD-ROMs are iterated until the relative residual in the fine ROM space is below $10^{-8}$ (at most $20{,}000$ iterations).

\subsection{1D Poisson equation}
\label{sec:1d-gaussian-order}

\begin{figure}[H]
    \centering
    \includegraphics[width=0.8\linewidth]{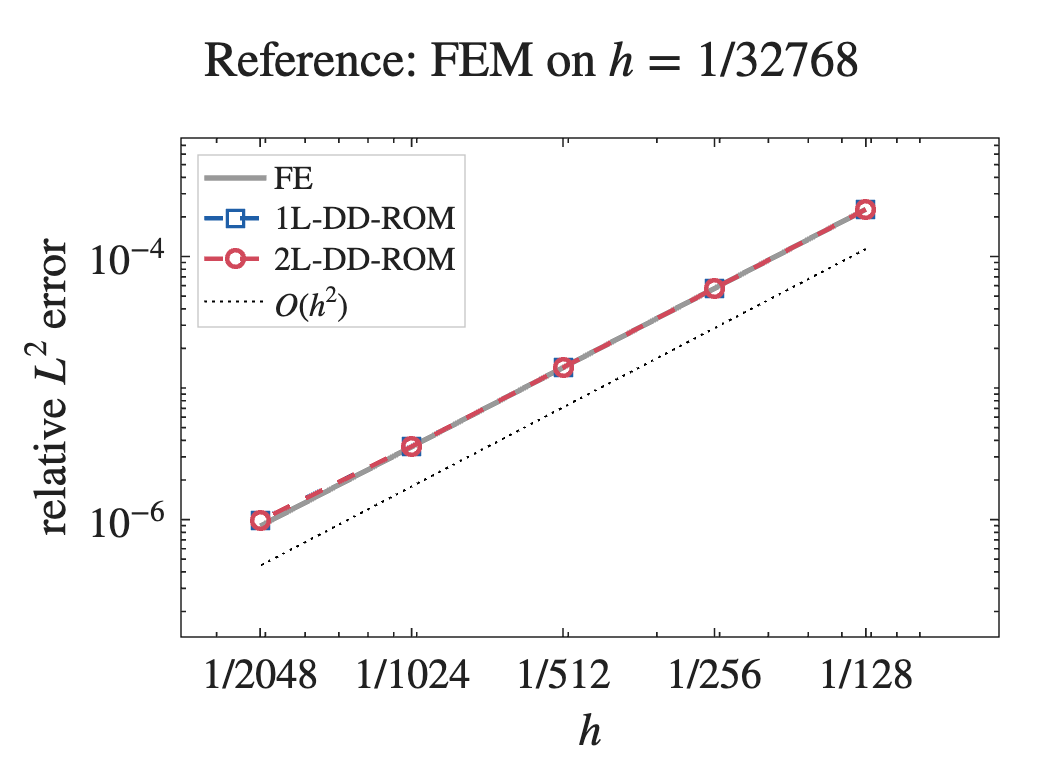}
    \caption{1D Poisson equation, $\mu_2=(0.646,0.034)$, $8$ subdomains, $\varepsilon_F=10^{-6}$: DD-ROM relative $L^2$ error with respect to the FE reference solution ($h_{\mathrm{ref}}=1/32768$) versus the mesh size $h$.}
    \label{fig:1d-gaussian-order}
\end{figure}

We verify the implementation %
for $\mu_2=(0.646,\allowbreak 0.034)$ on the meshes $h=1/128$, \ldots, $1/2048$, with $8$ subdomains, $\delta=0.3$, $r_C=11$, and $\varepsilon_F=10^{-6}$, and with the reference mesh $h_{\mathrm{ref}}=1/32768$.
Table~\ref{tab:1d-gaussian-mesh-order} and Figure~\ref{fig:1d-gaussian-order} show that both DD-ROMs have essentially the same error as the FE solution and recover its second-order convergence rate up to $h=1/1024$.
On the finest mesh, their errors are about $10\%$ larger than the FE error since the difference between the DD-ROM and FE solutions, which is determined by the local POD tolerance $\varepsilon_F=10^{-6}$, becomes comparable to the FE error.

\begin{table}[H]
    \centering
    \caption{1D Poisson equation, $\mu_2=(0.646,0.034)$, $8$ subdomains, $\varepsilon_F=10^{-6}$: FE and DD-ROM relative $L^2$ error with respect to the FE reference solution ($h_{\mathrm{ref}}=1/32768$), and convergence rate. \\[-0.1cm]}
    \label{tab:1d-gaussian-mesh-order}
    \small\setlength{\tabcolsep}{4pt}
    \begin{tabular}{l cc cc cc}
        \hline
        & \multicolumn{2}{c}{FE} & \multicolumn{2}{c}{1L-DD-ROM} & \multicolumn{2}{c}{2L-DD-ROM} \\
        $h$ & error & rate & error & rate & error & rate \\
        \hline
        $1/128$  & $2.286\times10^{-4}$ & --   & $2.286\times10^{-4}$ & --   & $2.286\times10^{-4}$ & --   \\
       $1/256$  & $5.723\times10^{-5}$ & 2.00 & $5.723\times10^{-5}$ & 2.00 & $5.723\times10^{-5}$ & 2.00 \\
       $1/512$  & $1.431\times10^{-5}$ & 2.00 & $1.432\times10^{-5}$ & 2.00 & $1.432\times10^{-5}$ & 2.00 \\
       $1/1024$ & $3.575\times10^{-6}$ & 2.00 & $3.603\times10^{-6}$ & 1.99 & $3.600\times10^{-6}$ & 1.99 \\
       $1/2048$ & $8.913\times10^{-7}$ & 2.00 & $9.858\times10^{-7}$ & 1.87 & $9.826\times10^{-7}$ & 1.87 \\
        \hline
    \end{tabular}
\end{table}

\subsection{2D Poisson equation}
\label{sec:numerical-2d-verification}

\begin{figure}[H]
    \centering
    \includegraphics[width=0.8\linewidth]{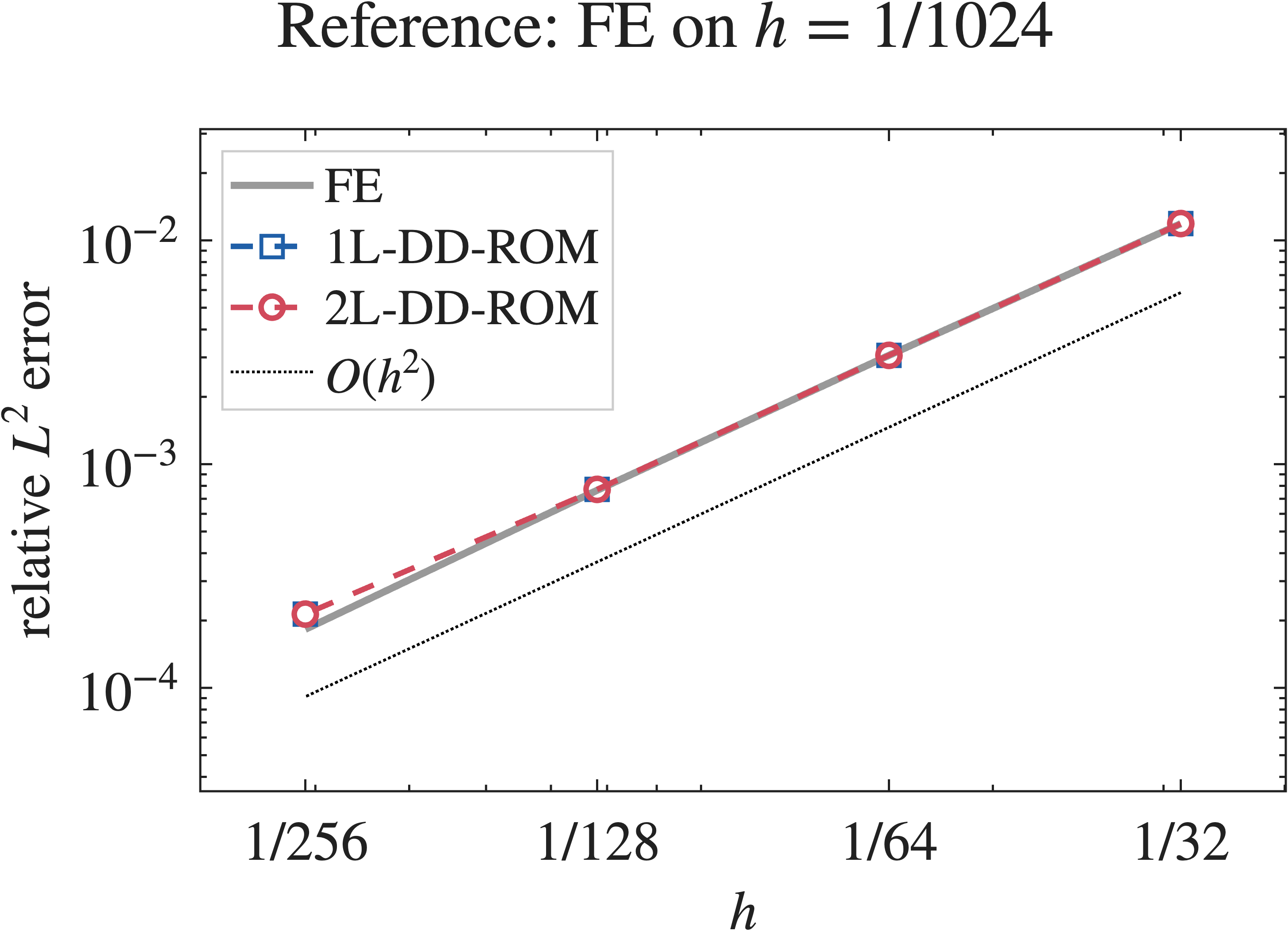}
    \caption{2D Poisson equation, $\mu_1=(0.37,0.62)$, $4\times4$ subdomains, $\varepsilon_F=10^{-3}$: DD-ROM relative $L^2$ error with respect to the FE reference solution ($h_{\mathrm{ref}}=1/1024$) versus the mesh size $h$.}
    \label{fig:2d-verification}
\end{figure}

We verify the implementation %
for $\mu_1=(0.37,\allowbreak 0.62)$ on the meshes $h=1/32$, \ldots, $1/256$, with $4\times4$ subdomains, $\delta=0.3$, $\varepsilon_C=0.1$, and $\varepsilon_F=10^{-3}$.
As in 1D, the DD-ROMs are iterated until the relative residual is below $10^{-8}$ (the maximum of $20{,}000$ iterations is reached only for $h=1/32$), and the errors \eqref{eq:gaussian-errors} are computed with respect to the FE solution on the finer mesh with mesh size $h_{\mathrm{ref}}=1/1024$.
Table~\ref{tab:2d-verification} and Figure~\ref{fig:2d-verification} show that both DD-ROMs have essentially the same error as the FE solution and recover its second-order convergence rate up to $h=1/128$.
On the finest mesh, their errors are about $17\%$ larger than the FE error since the difference between the DD-ROM and FE solutions (about $10^{-4}$) becomes comparable to the FE error.

\begin{table}[H]
    \centering
    \caption{2D Poisson equation, $\mu_1=(0.37,0.62)$, $4\times4$ subdomains, $\varepsilon_F=10^{-3}$: FE and DD-ROM relative $L^2$ error with respect to the FE reference solution ($h_{\mathrm{ref}}=1/1024$), and convergence rate. \\[-0.1cm]}
    \label{tab:2d-verification}
    \small\setlength{\tabcolsep}{4pt}
    \begin{tabular}{l cc cc cc}
        \hline
        & \multicolumn{2}{c}{FE} & \multicolumn{2}{c}{1L-DD-ROM} & \multicolumn{2}{c}{2L-DD-ROM} \\
        $h$ & error & rate & error & rate & error & rate \\
        \hline
        $1/32$  & $1.187\times10^{-2}$ & --   & $1.187\times10^{-2}$ & --   & $1.187\times10^{-2}$ & --   \\
        $1/64$  & $3.064\times10^{-3}$ & 1.95 & $3.066\times10^{-3}$ & 1.95 & $3.066\times10^{-3}$ & 1.95 \\
        $1/128$ & $7.641\times10^{-4}$ & 2.00 & $7.706\times10^{-4}$ & 1.99 & $7.706\times10^{-4}$ & 1.99 \\
        $1/256$ & $1.827\times10^{-4}$ & 2.06 & $2.138\times10^{-4}$ & 1.85 & $2.138\times10^{-4}$ & 1.85 \\
        \hline
    \end{tabular}
\end{table}

\bibliographystyle{plain}

\bibliography{traian}

\end{document}

%% file: notation.tex
\newcommand{\EX}{{\Bbb{E}}}
\newcommand{\PX}{{\Bbb{P}}}

\newcommand{\lp}{\left(}
\newcommand{\rp}{\right)}
\newcommand{\lb}{\left[}
\newcommand{\rb}{\right]}
\newcommand{\lbr}{\left\{}
\newcommand{\rbr}{\right\}}
\newcommand{\lnorm}{\left\|}
\newcommand{\rnorm}{\right\|}

\newtheorem{remark}{Remark}[section]
\newtheorem{lemma}{Lemma}[section]
\newtheorem{theorem}{Theorem}[section]
\newtheorem{corollary}{Corollary}[section]
\newtheorem{proposition}{Proposition}[section]
\newtheorem{definition}{Definition}[section]
\newtheorem{assumption}{Assumption}[section]

\def\PP{{{\rm l}\kern - .15em {\rm P} }}
\def\PN2{{\PP_{N}-\PP_{N-2}}}

\newcommand{\erf}[1]{\mbox{erf}\left(#1\right)}

\newcommand{\D}{\mathbbm{D}}
\newcommand{\I}{\mathbbm{I}}
\newcommand{\N}{\mathbbm{N}}
\newcommand{\R}{\mathbbm{R}}
\newcommand{\Z}{\mathbbm{Z}}

\newcommand{\cD}{\mathcal{D}}
\newcommand{\cE}{\mathcal{E}}
\newcommand{\cF}{\mathcal{F}}
\newcommand{\cH}{\mathcal{H}}
\newcommand{\cO}{\mathcal{O}}
\newcommand{\cP}{\mathcal{P}}

\newcommand{\bfeta}{\boldsymbol{\eta}}
\newcommand{\bLambdar}{\boldsymbol{\Lambda}_r}
\newcommand{\bLambdarL}{\boldsymbol{\Lambda}_r^{L^2}}
\newcommand{\bLambdarH}{\boldsymbol{\Lambda}_r^{H^1}}
\newcommand{\bmu}{\boldsymbol{\mu}}
\newcommand{\bPhi}{\boldsymbol{\Phi}}
\newcommand{\bPhir}{\boldsymbol{\Phi}_r}
\newcommand{\bphi}{\boldsymbol{\varphi}}
\newcommand{\bphir}{\boldsymbol{\varphi}_r}
\newcommand{\bPsi}{\boldsymbol{\Psi}}
\newcommand{\btau}{\boldsymbol{\tau}}

\newcommand{\ba}{\boldsymbol{a}}
\newcommand{\bas}{{\boldsymbol a}^{snap}}
\newcommand{\bA}{\boldsymbol{A}}
\newcommand{\bb}{\boldsymbol{b}}
\newcommand{\bB}{\boldsymbol{B}}
\newcommand{\bc}{\boldsymbol{c}}
\newcommand{\bd}{\boldsymbol{d}}
\newcommand{\be}{\boldsymbol{e}}
\newcommand{\bff}{\boldsymbol{f}}
\newcommand{\bFF}{{\boldsymbol F}}
\newcommand{\bG}{{\boldsymbol G}}
\newcommand{\bGs}{{\boldsymbol G}^{snap}}
\newcommand{\bh}{\boldsymbol{h}}
\newcommand{\bH}{\boldsymbol{H}}
\newcommand{\bL}{\boldsymbol{L}}
\newcommand{\bM}{\boldsymbol{M}}
\newcommand{\bq}{{\boldsymbol q}}
\newcommand{\bqs}{{\boldsymbol q}^{snap}}
\newcommand{\br}{\boldsymbol{r}}
\newcommand{\bS}{\boldsymbol{S}}
\newcommand{\bu}{\boldsymbol{u}}
\newcommand{\bU}{\boldsymbol{U}}
\newcommand{\bur}{{\boldsymbol{u}}_r}
\newcommand{\bUr}{{\boldsymbol{U}}_r}
\newcommand{\bv}{\boldsymbol{v}}
\newcommand{\bV}{\boldsymbol{V}}
\newcommand{\bvr}{{\boldsymbol{v}}_r}
\newcommand{\bw}{\boldsymbol{w}}
\newcommand{\bW}{\boldsymbol{W}}
\newcommand{\bwr}{{\boldsymbol{w}}_r}
\newcommand{\bWr}{{\boldsymbol{W}}_r}
\newcommand{\bx}{\boldsymbol{x}}
\newcommand{\bX}{\boldsymbol{X}}
\newcommand{\bXh}{{\bf X}^h}
\newcommand{\bXr}{{\bf X}^r}
\newcommand{\bY}{\boldsymbol{Y}}
\newcommand{\bz}{\boldsymbol{z}}

\newcommand{\tA}{\tilde{A}}
\newcommand{\tB}{\widetilde{B}}
\newcommand{\tC}{\widetilde{C}}

\newcommand{\oa}{\overline{a}}
\newcommand{\oA}{\overline{A}}
\newcommand{\oc}{\overline{c}}
\newcommand{\obc}{\overline{\boldsymbol c}}
\newcommand{\op}{\overline{p}}
\newcommand{\oU}{\overline{U}}
\newcommand{\obu}{\overline{\boldsymbol u}}
\newcommand{\obU}{\overline{\boldsymbol U}}
\newcommand{\obur}{\overline{\boldsymbol{u}_r}}
\newcommand{\obUr}{\overline{\boldsymbol{U}_r}}
\newcommand{\obv}{\overline{\boldsymbol v}}
\newcommand{\obx}{\overline{\boldsymbol x}}
\newcommand{\ob}[1]{\overline{\boldsymbol{#1}}}
\newcommand{\orr}[1]{\overline{#1}^r}
\newcommand{\obr}[1]{\overline{\boldsymbol{#1}}^r}
\newcommand{\oh}[1]{\overline{#1}^h}
\newcommand{\obh}[1]{\overline{\boldsymbol{#1}}^h}

\newcommand{\as}{a^{snap}}
\newcommand{\CinvNabla}{C_{inv}^{\nabla}(r)}
\newcommand{\CinvDelta}{C_{inv}^{\Delta}(r)}
\newcommand{\Deltar}{\Delta_r}
\newcommand{\Gs}{G^{snap}}
\newcommand{\ct}{\bu_h^{avg}}

\newcommand{\bus}{{\bf u}^*}
\newcommand{\By}{\mathcal B(\by)}
\newcommand{\eci}[1]{\mathcal E_{#1}}
\newcommand{\dpyi}[1]{\delta_{#1}^+(\by)}
\newcommand{\dmyi}[1]{\delta_{#1}^-(\by)}
\newcommand{\cA}{{\mathcal A(\by)}}
\newcommand{\dyi}[1]{\delta_{#1}(\by)}
\newcommand{\cG}{{\mathcal G(\bx,\by)}}
\newcommand{\cGi}[1]{{\mathcal G_{#1}(\bx,\by)}}
\newcommand{\pti}{\partial_i}
\newcommand{\ptii}[1]{\partial_{#1}}
\newcommand{\vertiii}[1]{{|\!|\!| #1 |\!|\!|}}

\newcommand{\half}{\frac{1}{2}}

\newcommand{\red}[1]{{\color{red}#1}}
\newcommand{\blue}[1]{{\color{blue}#1}}
\definecolor{vargreen}{rgb}{0.0, 0.5, 0.0}
\newcommand{\green}[1]{{\color{vargreen} #1}}

\newcommand{\todo}[1]{{\color{red}#1}}
\newcommand{\inserted}[1]{\blue{#1}}
\newcommand{\deleted}[1]{{}}%

\newcommand{\ti}[1]{{\color{blue}TI: #1}}
\newcommand{\DRW}[1]{{\color{vargreen}DRW: #1}}
\newcommand{\ZW}[1]{{\color{red}ZW: #1}}
\newcommand{\XX}[1]{{\color{brown}XX: #1}}
\newcommand{\CM}[1]{{\color{purple}CM: #1}}

%% file: main.bbl
\begin{thebibliography}{10}

\bibitem{ahmed2021closures}
S.~E. Ahmed, S.~Pawar, O.~San, A.~Rasheed, T.~Iliescu, and B.~R. Noack.
\newblock On closures for reduced order models $-$ a spectrum of
  first-principle to machine-learned avenues.
\newblock {\em Phys. Fluids}, 33(9):091301, 2021.

\bibitem{arbes2025kolmogorov}
F.~Arbes, C.~Greif, and K.~Urban.
\newblock {The Kolmogorov N-width for linear transport: exact representation
  and the influence of the data}.
\newblock {\em Adv. Comput. Math.}, 51(2):13, 2025.

\bibitem{baiges2013domain}
J.~Baiges, R.~Codina, and S.~Idelsohn.
\newblock A domain decomposition strategy for reduced order models.
  {A}pplication to the incompressible {N}avier--{S}tokes equations.
\newblock {\em Comput. Methods Appl. Mech. Engrg.}, 267:23--42, 2013.

\bibitem{ballarin2027galerkin}
F.~Ballarin, C.~Mou, O.~San, and T.~Iliescu.
\newblock {\em Galerkin Reduced Order Models for Incompressible Flows}.
\newblock 2027.

\bibitem{bao2026learning}
C.~Bao, C.~Cui, and R.~Li.
\newblock Learning coarse spaces for two-grid methods from smoothed errors with
  applications to high-contrast porous media flow.
\newblock {\em arXiv preprint, \url{http://arxiv.org/abs/2611.05837}}, 2026.

\bibitem{barnett2022schwarz}
J.~Barnett, I.~Tezaur, and A.~Mota.
\newblock {The Schwarz alternating method for the seamless coupling of
  nonlinear reduced order models and full order models}.
\newblock {\em arXiv preprint, \url{http://arxiv.org/abs/2210.12551}}, 2022.

\bibitem{bauweraerts2020study}
P.~Bauweraerts and J.~Meyers.
\newblock Study of the energy convergence of the {K}arhunen--{L}o\`{e}ve
  decomposition applied to the large-eddy simulation of a
  high-{R}eynolds-number pressure-driven boundary layer.
\newblock {\em Phys. Rev. Fluids}, 5:114603, 2020.

\bibitem{berger2014effects}
Z.~P. Berger.
\newblock {\em The effects of active flow control on high-speed jet flow
  physics and noise}.
\newblock PhD thesis, Syracuse University, 2014.

\bibitem{bhouri2021two}
M.~A. Bhouri and A.~T. Patera.
\newblock A two-level parameterized model-order reduction approach for
  time-domain elastodynamics.
\newblock {\em Comput. Methods Appl. Mech. Engrg.}, 385:114004, 2021.

\bibitem{mizan2026reduced}
M.~R. Bin~Mizan, I.~Timofeyev, and M.~Olshanskii.
\newblock Reduced-order modeling of parameterized visco-plastic shallow flows.
\newblock {\em Int. J. Numer. Methods Fluids}, 2026.

\bibitem{blomeling2012multi}
F.~Bl{\"o}meling.
\newblock Multi-level substructuring combined with model order reduction
  methods.
\newblock {\em Linear Algebra Appl.}, 436:3864--3882, 2012.

\bibitem{brunton2019data}
S.~L. Brunton and J.~N. Kutz.
\newblock {\em Data-driven science and engineering: Machine learning, dynamical
  systems, and control}.
\newblock Cambridge University Press, 2019.

\bibitem{buffoni2009iterative}
M.~Buffoni, H.~Telib, and A.~Iollo.
\newblock Iterative methods for model reduction by domain decomposition.
\newblock {\em Comput. Fluids}, 38(6):1160--1167, 2009.

\bibitem{carlberg2013gnat}
K.~Carlberg, C.~Farhat, J.~Cortial, and D.~Amsallem.
\newblock The {GNAT} method for nonlinear model reduction: effective
  implementation and application to computational fluid dynamics and turbulent
  flows.
\newblock {\em J. Comput. Phys.}, 242:623--647, 2013.

\bibitem{carter2021data}
D.~W. Carter, F.~De~Voogt, R.~Soares, and B.~Ganapathisubramani.
\newblock Data-driven sparse reconstruction of flow over a stalled aerofoil
  using experimental data.
\newblock {\em Data-Centric Eng.}, 2:e5, 2021.

\bibitem{de2023explicit}
A.~de~Castro, P.~Bochev, P.~Kuberry, and I.~Tezaur.
\newblock Explicit synchronous partitioned scheme for coupled reduced order
  models based on composite reduced bases.
\newblock {\em Comput. Methods Appl. Mech. Engrg.}, 417:116398, 2023.

\bibitem{dolean2024multilevel}
V.~Dolean, A.~Heinlein, S.~Mishra, and B.~Moseley.
\newblock Multilevel domain decomposition-based architectures for
  physics-informed neural networks.
\newblock {\em Comput. Methods Appl. Mech. Engrg.}, 429:117116, 2024.

\bibitem{dolean2015introduction}
V.~Dolean, P.~Jolivet, and F.~Nataf.
\newblock {\em An Introduction to Domain Decomposition Methods}.
\newblock Society for Industrial and Applied Mathematics, Philadelphia, PA,
  2015.

\bibitem{duan2023feasibility}
G.~Duan, S.~Li, and M.~Sakai.
\newblock Feasibility analysis of a {POD}-based reduced order model with
  application in {E}ulerian--{L}agrangian simulations.
\newblock {\em Ind. Eng. Chem. Res.}, 63(1):780--796, 2024.

\bibitem{elman2005finite}
H.~C. Elman, D.~J. Silvester, and A.~J. Wathen.
\newblock {\em Finite elements and fast iterative solvers: with applications in
  incompressible fluid dynamics}.
\newblock Oxford University Press, 2005.

\bibitem{fan2026additive}
X.~Fan, Q.~Hu, and S.~Zhang.
\newblock Additive reduced basis preconditioners for large-scale parametrized
  {PDEs}.
\newblock {\em arXiv preprint, \url{http://arxiv.org/abs/2609.11097}}, 2026.

\bibitem{farcas2024domain}
I.-G. Farca{\c{s}}, R.~P. Gundevia, R.~Munipalli, and K.~E. Willcox.
\newblock Domain decomposition for data-driven reduced modeling of large-scale
  systems.
\newblock {\em AIAA J.}, 62(11):4071--4086, 2024.

\bibitem{he2026domain}
X.~He, X.~Shen, and L.~Zhang.
\newblock A domain-decomposition reduced-order model for two-phase {CO}$_2$
  sequestration with moving wells.
\newblock {\em arXiv preprint, \url{http://arxiv.org/abs/2610.32340}}, 2026.

\bibitem{hesthaven2015certified}
J.~S. Hesthaven, G.~Rozza, and B.~Stamm.
\newblock {\em Certified Reduced Basis Methods for Parametrized Partial
  Differential Equations}.
\newblock Springer, 2015.

\bibitem{holmes2012turbulence}
P.~Holmes, J.~L. Lumley, G.~Berkooz, and C.~W. Rowley.
\newblock {\em Turbulence, Coherent Structures, Dynamical Systems and
  Symmetry}.
\newblock Cambridge, second edition, 2012.

\bibitem{huynh2013static}
D.~B.~P. Huynh, D.~J. Knezevic, and A.~T. Patera.
\newblock A static condensation reduced basis element method: approximation and
  a posteriori error estimation.
\newblock {\em ESAIM Math. Model. Numer. Anal.}, 47(01):213--251, 2013.

\bibitem{iapichino2016reduced}
L.~Iapichino, A.~Quarteroni, and G.~Rozza.
\newblock Reduced basis method and domain decomposition for elliptic problems
  in networks and complex parametrized geometries.
\newblock {\em Comput. Math. Appl.}, 71(1):408--430, 2016.

\bibitem{iollo2023one}
A.~Iollo, G.~Sambataro, and T.~Taddei.
\newblock {A one-shot overlapping Schwarz method for component-based model
  reduction: application to nonlinear elasticity}.
\newblock {\em Comput. Methods Appl. Mech. Engrg.}, 404:115786, 2023.

\bibitem{johnson2012numerical}
C.~Johnson.
\newblock {\em Numerical solution of partial differential equations by the
  finite element method}.
\newblock Dover Publications, 2012.

\bibitem{juttijudata2005proper}
V.~Juttijudata, J.~L. Lumley, and D.~Rempfer.
\newblock Proper orthogonal decomposition in squire's coordinate system for
  dynamical models of channel turbulence.
\newblock {\em J. Fluid Mech.}, 534:195--225, 2005.

\bibitem{khamlich2026multi}
M.~Khamlich, N.~Tonicello, F.~Pichi, and G.~Rozza.
\newblock A multi-fidelity parametric framework for reduced-order modeling
  using optimal transport-based interpolation: Applications to
  diffused-interface two-phase flows.
\newblock {\em arXiv preprint, \url{http://arxiv.org/abs/2603.04232}}, 2026.

\bibitem{klawonn2024machine}
A.~Klawonn, M.~Lanser, and J.~Weber.
\newblock Machine learning and domain decomposition methods - a survey.
\newblock {\em Comput. Sci. Eng.}, 1(1):2, 2024.

\bibitem{lee2017interpolation}
J.~Lee and M.~Cho.
\newblock An interpolation-based parametric reduced order model combined with
  component mode synthesis.
\newblock {\em Comput. Methods Appl. Mech. Engrg.}, 319:258--286, 2017.

\bibitem{li2025multilevel}
M.~Li, F.~Feng, K.~Liu, J.~Xue, Y.~Zhong, S.~Liu, W.~Liu, K.~Ma, and Q.-J.
  Zhang.
\newblock Multilevel reduced-order coarse-model development technique for
  accelerating space mapping optimization of microwave filters.
\newblock {\em IEEE Trans. Microw. Theory Tech.}, 73(12):9867--9885, 2025.

\bibitem{maday2002reduced}
Y.~Maday and E.~M. R{\o}nquist.
\newblock A reduced-basis element method.
\newblock {\em J. Sci. Comput.}, 17(1):447--459, 2002.

\bibitem{makwana2013damped}
K.~D. Makwana.
\newblock {\em Damped modes in plasma microturbulence: saturation, regulation,
  and energy partition}.
\newblock PhD thesis, University of Wisconsin--Madison, 2013.

\bibitem{moore2024domain}
I.~Moore, C.~Wentland, A.~Gruber, and I.~Tezaur.
\newblock Domain decomposition-based coupling of operator inference reduced
  order models via the {S}chwarz alternating method.
\newblock {\em arXiv preprint, \url{http://arxiv.org/abs/2409.01433}}, 2024.

\bibitem{ohlberger2015error}
M.~Ohlberger and F.~Schindler.
\newblock Error control for the localized reduced basis multiscale method with
  adaptive on-line enrichment.
\newblock {\em SIAM J. Sci. Comput.}, 37(6):A2865--A2895, 2015.

\bibitem{osth2014need}
J.~{\"O}sth, B.~R. Noack, S.~Krajnovi{\'c}, D.~Barros, and J.~Bor{\'e}e.
\newblock On the need for a nonlinear subscale turbulence term in {POD} models
  as exemplified for a high-{R}eynolds-number flow over an {A}hmed body.
\newblock {\em J. Fluid Mech.}, 747:518--544, 2014.

\bibitem{pandey2023domain}
N.~Pandey, R.~Tembhare, N.~Singh, and A.~Sinha.
\newblock Domain-decomposed reduced-order modelling of steady aerodynamics for
  2d store separation analysis.
\newblock In {\em AIAA SCITECH 2023 Forum}, 2023.

\bibitem{park2026two}
D.~Park, C.~Mou, H.~Liu, A.~Sandu, and T.~Iliescu.
\newblock {A two-level Galerkin reduced order model for nonlinear problems}.
\newblock {\em Numer. Methods Partial Differential Equations}, 42(6):e70148,
  2026.

\bibitem{prusak2023optimisation}
I.~Prusak, M.~Nonino, D.~Torlo, F.~Ballarin, and G.~Rozza.
\newblock {An optimisation--based domain--decomposition reduced order model for
  the incompressible Navier-Stokes equations}.
\newblock {\em Comput. Math. Appl.}, 151:172--189, 2023.

\bibitem{prusak2024optimisation}
I.~Prusak, D.~Torlo, M.~Nonino, and G.~Rozza.
\newblock {An optimisation–based domain–decomposition reduced order model
  for parameter–dependent non–stationary fluid dynamics problems}.
\newblock {\em Comput. Math. Appl.}, 166:253--268, 2024.

\bibitem{quarteroni2015reduced}
A.~Quarteroni, A.~Manzoni, and F.~Negri.
\newblock {\em Reduced Basis Methods for Partial Differential Equations: An
  Introduction}, volume~92.
\newblock Springer, 2015.

\bibitem{quarteroni1999domain}
A.~Quarteroni and A.~Valli.
\newblock {\em {Domain decomposition methods for partial differential
  equations}}.
\newblock Oxford University Press, USA, 1999.

\bibitem{romor2025rom}
F.~Romor, F.~Pichi, G.~Stabile, G.~Rozza, and C.~Schwab.
\newblock {ROM} for viscous, incompressible flow in polygons--exponential
  $n$-width bounds and convergence rate.
\newblock {\em arXiv preprint, \url{http://arxiv.org/abs/2512.22567}}, 2025.

\bibitem{ronnberg2021heat}
K.~R{\"o}nnberg and C.~Duwig.
\newblock Heat transfer and associated coherent structures of a single
  impinging jet from a round nozzle.
\newblock {\em Int. J. Heat Mass Transf.}, 173:121197, 2021.

\bibitem{ruan2026introduction}
S.~Ruan, A.~G. Class, and G.~Rozza.
\newblock Introduction to the combination of reduced order models and domain
  decomposition: State of the art and perspectives.
\newblock {\em arXiv preprint, \url{http://arxiv.org/abs/2601.09623}}, 2026.

\bibitem{ruan2026structured}
S.~Ruan, A.~G. Class, and G.~Rozza.
\newblock A structured review of reduced order modeling for domain
  decomposition problems: State of the art and perspectives.
\newblock {\em Arch. Comput. Methods Eng.}, 2026.

\bibitem{schlegel2009reduced}
M.~Schlegel, B.~R. Noack, P.~Comte, D.~Kolomenskiy, K.~Schneider, M.~Farge,
  D.~M. Luchtenburg, J.~E. Scouten, and G.~Tadmor.
\newblock Reduced-order modelling of turbulent jets for noise control.
\newblock In R.~King, editor, {\em Active Flow Control {II}}, volume 108 of
  {\em Notes on Numerical Fluid Mechanics and Multidisciplinary Design}, pages
  3--27. Springer, Berlin, 2010.

\bibitem{shah2014very}
S.~Shah and E.~Bou-Zeid.
\newblock Very-large-scale motions in the atmospheric boundary layer educed by
  snapshot proper orthogonal decomposition.
\newblock {\em Bound.-Layer Meteorol.}, 153(3):355--387, 2014.

\bibitem{smetana2016optimal}
K.~Smetana and A.~T. Patera.
\newblock Optimal local approximation spaces for component-based static
  condensation procedures.
\newblock {\em SIAM J. Sci. Comput.}, 38(5):A3318--A3356, 2016.

\bibitem{smith2004domain}
B.~F. Smith, P.~Bjorstad, and W.~Gropp.
\newblock {\em {Domain decomposition: parallel multilevel methods for elliptic
  partial differential equations}}.
\newblock Cambridge University Press, 2004.

\bibitem{smith2005low}
T.~R. Smith, J.~Moehlis, and P.~Holmes.
\newblock Low-dimensional models for turbulent plane couette flow in a minimal
  flow unit.
\newblock {\em J. Fluid Mech.}, 538:71--110, 2005.

\bibitem{snyder2023numerical}
W.~Snyder, A.~S. Anaya, J.~Krometis, T.~Iliescu, and R.~De~Vita.
\newblock {A numerical comparison of simplified Galerkin and machine learning
  reduced order models for vaginal deformations}.
\newblock {\em Comput. Math. Appl.}, 152:168--180, 2023.

\bibitem{snyder2023data}
W.~Snyder, J.~A. McGuire, C.~Mou, D.~A. Dillard, T.~Iliescu, and R.~De~Vita.
\newblock Data-driven variational multiscale reduced order modeling of vaginal
  tissue.
\newblock {\em Int. J. Num. Meth. Biomed. Eng.}, 39(1):e3660, 2023.

\bibitem{snyder2023domain}
W.~Snyder, I.~Tezaur, and C.~Wentland.
\newblock {Domain decomposition-based coupling of physics-informed neural
  networks via the Schwarz alternating method}.
\newblock {\em arXiv preprint, \url{http://arxiv.org/abs/2311.00224}}, 2023.

\bibitem{snyder2025deep}
W.~Snyder, M.~Zakeri, J.~Krometis, R.~Batra, T.~Iliescu, and R.~De~Vita.
\newblock Deep learning reduced order models of vaginal tear propagation.
\newblock {\em J. Mech. Behav. Biomed. Mater.}, 170:107074, 2025.

\bibitem{toselli2005domain}
A.~Toselli and O.~B. Widlund.
\newblock {\em {Domain decomposition methods--algorithms and theory}}.
\newblock Springer Verlag, 2005.

\bibitem{tsai2023accelerating}
P.-H. Tsai, P.~Fischer, and E.~Solomonik.
\newblock Accelerating {G}alerkin reduced-order models for incompressible
  turbulent flows with tensor decomposition.
\newblock {\em SIAM J. Sci. Comput.}, 48(6):B1123--B1162, 2026.

\bibitem{verhulst2014large}
C.~VerHulst and C.~Meneveau.
\newblock Large eddy simulation study of the kinetic energy entrainment by
  energetic turbulent flow structures in large wind farms.
\newblock {\em Phys. Fluids}, 26:025113, 2014.

\bibitem{volkwein2013proper}
S.~Volkwein.
\newblock Proper orthogonal decomposition: Theory and reduced-order modelling.
\newblock {\em Lecture Notes, University of Konstanz}, 2013.
\newblock
  \url{http://www.math.uni-konstanz.de/numerik/personen/volkwein/teaching/POD-Book.pdf}.

\bibitem{wang2021effects}
Y.~Wang, L.~Wang, R.~Hu, L.~Kong, and J.~Cheng.
\newblock Effects of sampling frequency on the proper orthogonal decomposition
  based reconstruction of a wind turbine wake.
\newblock {\em IET Renew. Power Gener.}, 15(13):2956--2970, 2021.

\bibitem{wentland2025role}
C.~R. Wentland, F.~Rizzi, J.~L. Barnett, and I.~Tezaur.
\newblock {The role of interface boundary conditions and sampling strategies
  for Schwarz-based coupling of projection-based reduced order models}.
\newblock {\em J. Comput. Appl. Math.}, 465:116584, 2025.

\bibitem{zahr2017multilevel}
M.~J. Zahr, P.~Avery, and C.~Farhat.
\newblock A multilevel projection-based model order reduction framework for
  nonlinear dynamic multiscale problems in structural and solid mechanics.
\newblock {\em Int. J. Numer. Methods Engrg.}, 112(8):855--881, 2017.

\bibitem{zhang2019characterizing}
M.~Zhang and R.~J. A.~M. Stevens.
\newblock Characterizing the coherent structures within and above large wind
  farms.
\newblock {\em Bound.-Layer Meteorol.}, 174:61--80, 2020.

\end{thebibliography}
